\documentclass[a4paper,10pt]{article}

\usepackage{amssymb,amsmath,mathrsfs,amsthm}
\usepackage[margin=2.5cm]{geometry}
\usepackage[colorlinks,linkcolor=blue,anchorcolor=red,citecolor=blue,urlcolor=blue]{hyperref}
\hypersetup{pdftitle={Sharp mass threshold for scattering in the focusing Calogero--Moser derivative nonlinear Schr\"odinger equation},pdfauthor={Ruoci Sun}}
\numberwithin{equation}{section}
\theoremstyle{plain}
\newtheorem{theorem}{Theorem}[section]

\newtheorem{Mainthm}{Theorem}
\newtheorem{prop}[theorem]{Proposition}
\newtheorem{cor}[theorem]{Corollary}
\newtheorem{lem}[theorem]{Lemma}
\theoremstyle{definition}
\newtheorem{defi}[theorem]{Definition}
\theoremstyle{remark}
\newtheorem{rem}[theorem]{Remark}
\newtheorem*{remstar}{Remark}
\allowdisplaybreaks[2]
\newcommand{\R}{\mathbb{R}}
\newcommand{\C}{\mathbb{C}}
\newcommand{\Rp}{\mathbb{R}_+^*}
\newcommand{\Sch}{\mathscr{S}}
\newcommand{\F}{\mathscr{F}}
\newcommand{\G}{\mathbf{G}}
\newcommand{\T}{\mathbf{T}}
\newcommand{\Lax}{\mathbf{L}}
\newcommand{\Iplus}{\mathbf{I}_+}
\newcommand{\Pz}{\mathbf{P}_z}
\newcommand{\K}{\mathbf{K}}
\newcommand{\VolP}{\mathsf{P}}
\newcommand{\Jprim}{\mathsf{J}_{\infty}}
\newcommand{\modelv}{\mathbf{v}}
\newcommand{\modele}{\mathbf{e}}
\newcommand{\Id}{\mathrm{id}}
\DeclareMathOperator{\Dom}{Dom}
\DeclareMathOperator{\Ran}{Ran}
\newcommand{\pp}{\mathrm{pp}}
\newcommand{\HS}{\mathrm{HS}}
\newcommand{\dd}{\,\mathrm{d}}
\newcommand{\ind}{\mathbf{1}}
\newcommand{\norm}[1]{\left\|#1\right\|}
\newcommand{\ip}[2]{\left\langle #1,#2\right\rangle}
\newcommand{\op}{\mathrm{op}}
\newcommand{\arxiv}[1]{\href{https://arxiv.org/abs/#1}{\mbox{arXiv:#1}}}
\newcommand{\proofanchor}[1]{\raisebox{1em}[0pt][0pt]{\hypertarget{proof.#1}{}}}
\newcommand{\step}[1]{\par\smallskip\noindent\textbf{Step \romannumeral #1}. }
\begin{document}

\title{Sharp mass threshold for scattering in the focusing Calogero--Moser derivative nonlinear Schr\"odinger equation}
\author{Ruoci Sun}
\date{}
\maketitle
\vspace{-1.2\baselineskip}
\textbf{Institution:} School of Mathematical Sciences, Laboratory of Mathematics and Complex Systems,
MOE, Beijing Normal University, 100875 Beijing, China.

\smallskip
\textbf{Corresponding author:} Ruoci Sun

\smallskip
\textbf{Email:} \texttt{ruoci.sun16@bnu.edu.cn}

\smallskip
\textbf{ORCID:} 0000-0002-4542-7169

\smallskip
\begin{abstract}
We prove that $2\pi$ is the sharp mass threshold for scattering in the Hardy
space $L^2_+$ for the focusing Calogero--Moser derivative nonlinear Schr\"odinger
equation on the real line.

For every initial datum below this threshold, the solution scatters in both time directions.
The incoming and outgoing scattering maps are real analytic diffeomorphisms
of the open ball of radius $\sqrt{2\pi}$ onto itself. On compact time intervals
the flow extends continuously to the closed ball. Both maps extend to locally
bi-Lipschitz homeomorphisms from the complement of the solitary wave data
in the closed ball onto the whole ball. The scattering operator multiplies the Fourier
transform of the incoming state by $e^{i\vartheta(\xi)}$, where $\vartheta(\xi)$ is
the Fourier mass of this state on $[0,\xi]$ for $\xi>0$.

At mass $2\pi$, if the initial Lax operator has an eigenvalue, the solution
must be a traveling solitary wave, possibly stationary. Otherwise, the solution scatters
in both time directions with orthogonal scattering states. For data of mass
at most $2\pi$ with finite second moment, the $L^2$ scattering error is
$\mathcal O(|t|^{-1})$ as $|t|\to+\infty$.

For each $m>2\pi$, we construct two smooth global solutions of mass $m$.
In both time directions, one scatters and the other approaches the same
stationary solitary wave plus free radiation of mass $m-2\pi$.
Their initial Lax operators have, respectively, no eigenvalues and a single
simple eigenvalue at zero.

We use the linearization formula for the generator of the left shift semigroup.
Below the threshold, one projected Volterra estimate suffices for the Jost
equations and reconstruction from either scattering state.
\end{abstract}

\smallskip
\textbf{Keywords}\enspace {\small focusing Calogero--Moser derivative nonlinear Schr\"odinger equation, scattering mass threshold, Hardy space, asymptotic completeness, traveling solitary waves\par}

\smallskip
\textbf{Mathematics Subject Classification (2020):} \quad 35Q55, 35P25, 37K15, 37K40, 47B35

\begingroup
\small
\tableofcontents
\endgroup
\clearpage

\setlength{\abovedisplayskip}{8pt plus 2pt minus 3pt}
\setlength{\belowdisplayskip}{8pt plus 2pt minus 3pt}

\section{Introduction}\label{Intro}
In this paper, we study the large-time behavior of solutions of the focusing
Calogero--Moser derivative nonlinear Schr\"odinger (CMdNLS) equation on the real line
\begin{equation}\label{CMdNLSfocu}
 i\partial_tu+\partial_x^2u=u(i-\mathbb H)\partial_x(|u|^2),
 \qquad (t,x)\in\R\times\R,
\end{equation}
where $\mathbb H$ is the Hilbert transform with symbol $-i\,\mathrm{sgn}(\xi)$.
For every Schwartz function $f$, we have
\[
 (\mathbb H f)(x)
 =\frac1\pi\left[\left(\operatorname{P.V.}\frac1x\right)\ast f\right](x)
 =\frac1\pi\lim_{\varepsilon\to0^+}
 \int_{|x-y|>\varepsilon}\frac{f(y)}{x-y}\dd y,\qquad x\in\R .
\]
For every $f\in L^1(\R;\C)$, we set
$\widehat f(\xi)=(\F f)(\xi)=\int_\R e^{-ix\xi}f(x)\dd x$.
We write $\F_0=(2\pi)^{-1/2}\F$ for the unitary Fourier transform on $L^2(\R;\C)$.
Let $\Id$ denote the identity and let $\Pi=\frac12(\Id+i\mathbb H)$ be the orthogonal projection
onto the nonnegative Fourier frequencies.
Equation \eqref{CMdNLSfocu} arises in the hydrodynamic description of the thermodynamic limit of the Calogero--Sutherland model
studied by Abanov, Bettelheim and Wiegmann~\cite{AbanovBW2009}.

\smallskip
We write $L^p=L^p(\R;\C)$ for $p\in[1,+\infty]$ and put $\R_+=[0,+\infty)$.
Let $\Sch=\Sch(\R;\C)$ denote the Schwartz space. For every $u\in\Sch$ such that $\operatorname{supp}(\widehat u)\subset\R_+$,
we have $\operatorname{supp}\bigl(\widehat{u\Pi\partial_x(|u|^2)}\bigr)\subset\R_+$.
Indeed, the Fourier transform of $\Pi\partial_x(|u|^2)$ vanishes on $(-\infty,0)$.
If $\widehat u$ also vanishes there, then so does the convolution of these two Fourier
transforms. We are thus led to consider the Hardy space
\begin{equation}\label{HardyIntro}
 L^2_+:=\{f\in L^2:\operatorname{supp}\widehat f\subset\R_+\}=\Pi\bigl(L^2(\R;\C)\bigr).
\end{equation}
We put $\Sch_{\ge0}:=\Sch\cap L^2_+$. For every $s\in\R$, we denote by $H^s_+$ the
Hardy--Sobolev space
\begin{equation}\label{HardySobolevIntro}
 H^s_+:=\{f\in H^s(\R;\C):\operatorname{supp}\widehat f\subset\R_+\},\qquad
 \norm f_{H^s}^2:=\frac1{2\pi}\int_\R(1+\xi^2)^s|\widehat f(\xi)|^2\dd\xi,
\end{equation}
where the Fourier transform is understood in the sense of tempered distributions.
We impose the zero-background condition by requiring $u(t)\in L^2_+$.
If $u(t)\in H^s_+$ for some $s>\frac12$, its continuous representative
tends to zero as $|x|\to+\infty$.

\smallskip
Let $u_0:=u(0)$ denote the initial datum of \eqref{CMdNLSfocu}.
For every $f\in L^2$, we define its mass by
\begin{equation}\label{MassDef}
 M(f):=\int_\R |f(x)|^2\dd x=\norm f_{L^2(\R;\C)}^2 .
\end{equation}
For every $b>0$, the scaling $u(t,x)\mapsto b^{1/2}u(b^2t,bx)$ preserves both
\eqref{CMdNLSfocu} and the mass \eqref{MassDef}. Of particular interest is the mass of the stationary
solitary wave
\begin{equation}\label{StationaryQ}
 Q(x)=\frac{\sqrt2}{x+i},\qquad M(Q)=\int_\R\frac{2}{1+x^2}\dd x=2\pi .
\end{equation}
G\'erard and Lenzmann~\cite[Theorems~1.1 and~1.2]{GerLenz22CPAM} established global
well-posedness in $H^1_+$ for $M(u_0)\le M(Q)$ and classified the traveling solitary
waves in this space. Killip, Laurens and Vi\c{s}an~\cite[Theorems~1.4 and~1.6]{KillLV2311}
constructed the global flow of \eqref{CMdNLSfocu} in $L^2_+$ for $M(u_0)<M(Q)$.

\smallskip
The free Schr\"odinger group acts on $L^2$ by
$\widehat{e^{it\partial_x^2}(f)}(\xi)=e^{-it\xi^2}\widehat f(\xi)$.
We identify the signs $-$ and $+$ with $-1$ and $1$, respectively. For a fixed $\sigma\in\{-1,1\}$,
we say that $u$ scatters as $\sigma t\to+\infty$ if it exists for all $\sigma t\ge0$ and
$\norm{u(t)-e^{it \partial_x^2}(v_\sigma)}_{L^2(\R;\C)}\to0$ as $\sigma t\to+\infty$ for some $v_\sigma\in L^2$.
We call $v_-$ and $v_+$ the incoming and outgoing scattering states, respectively.

\smallskip
Since $Q$ is a stationary solution of \eqref{CMdNLSfocu}, it scatters in neither
time direction. It is then natural to ask the following two questions.
If a solution of mass $M(Q)$ fails to scatter in at least one time direction,
is it necessarily a traveling solitary wave? If we prescribe $Q$
as the incoming scattering state, does there exist a solution of \eqref{CMdNLSfocu}
with this asymptotic behavior as $t\to-\infty$?

\smallskip
One of the main purposes of the present paper is to give affirmative answers to
both questions for the flow of \eqref{CMdNLSfocu} obtained by continuous extension
from smaller masses. More precisely, for $M(u_0)=2\pi$, the existence of an
eigenvalue of the Lax operator associated with $u_0$ forces the solution to be
a traveling solitary wave. In the absence of eigenvalues, the solution scatters
in both time directions. Moreover, any function in $L^2_+$ of mass $2\pi$ can be
prescribed as the incoming or outgoing scattering state and determines the initial
datum uniquely. In particular, prescribing $Q$ as the incoming state gives an initial
datum $u_0\ne Q$ and an outgoing state orthogonal to $Q$.

\smallskip
For any given $m>2\pi$, we construct two global smooth solutions of
\eqref{CMdNLSfocu} with mass $m$. One scatters in both time directions, whereas the
other is asymptotic in both time directions to the same stationary solitary wave
$Q$ plus free radiation of mass $m-2\pi$.

\subsection{Main Results}\label{IntroMainResults}
For $R\ge0$, we define the closed ball $\mathcal B_R^+$ of radius $R$ centered at the origin in $L^2_+$ by
\[
 \mathcal B_R^+:=\{f\in L^2_+:\norm f_{L^2(\R;\C)}\le R\}
 =\{f\in L^2_+:M(f)\le R^2\}.
\]
Our first result concerns the flow of \eqref{CMdNLSfocu} constructed by Killip, Laurens
and Vi\c{s}an below the mass of $Q$. Chen~\cite[Remark~1.7]{ChenScattering} observed that
his argument for the defocusing equation can be adapted to prove scattering in this
mass range for the focusing CMdNLS equation~\eqref{CMdNLSfocu}.
We show that either scattering state can be prescribed arbitrarily below this mass
and determines the initial datum uniquely. On every closed subcritical ball,
both the direct and inverse maps are Lipschitz.
To state the estimates in both directions, fix $0\le m<2\pi$.
Let $d_m$ be the unique positive solution of the first equation below and define
$C_m$ and $L_m$ by
\begin{equation}\label{deltaMDef}
 d+\frac{(\sqrt m+\sqrt{2d})^2}{2\pi}=1 ,
 \qquad C_m:=d_m^{-1},\qquad
 L_m:=1+\frac{3}{\sqrt2}\,mC_m+m^2C_m^2.
\end{equation}
Indeed, for fixed $m$ the left-hand side of the first equation in \eqref{deltaMDef}
increases strictly from $m/(2\pi)$ to $+\infty$ as $d$ ranges from $0$ to $+\infty$.
The constant $C_m$ comes from the inverse bound for projected Volterra operators in
Lemma~\ref{VolterraLem}. The example following the proof shows that $C_m$ is asymptotically
optimal as $m\to2\pi^-$ among bounds uniform in the orthogonal projection $\VolP$,
the sign $\varsigma\in\{-1,1\}$ and the direction $\kappa\in\{<,>\}$ of integration.

\begin{Mainthm}[Scattering and wave operators below mass $2\pi$]\label{MainThmScat}
Let $u_0\in L^2_+$ satisfy $M(u_0)<2\pi$. Denote by $u\in\mathcal C(\R;L^2_+)$ the solution of
\eqref{CMdNLSfocu} constructed in~\cite[Theorem~1.6]{KillLV2311}. There exists a unique pair $(v_-,v_+)\in
L^2_+\times L^2_+$ such that
\begin{equation}\label{BothLimits}
 \lim_{t\to-\infty}\norm{u(t)-e^{it \partial_x^2}(v_-)}_{L^2(\R;\C)}
 =\lim_{t\to+\infty}\norm{u(t)-e^{it \partial_x^2}(v_+)}_{L^2(\R;\C)}=0 .
\end{equation}
In particular, $M(v_-)=M(v_+)=M(u_0)$.
For each $\sigma\in\{-1,1\}$, the map $\mathcal S_\sigma:u_0\mapsto v_\sigma$ is a
real analytic diffeomorphism of the open ball $\{f\in L^2_+:M(f)<2\pi\}$ onto itself.
For every $0\le m<2\pi$, it maps $\mathcal B_{\sqrt m}^+$ onto itself and, for all
$f,g\in\mathcal B_{\sqrt m}^+$, we have
\begin{equation}\label{BilipStates}
 L_m^{-1}\norm{f-g}_{L^2(\R;\C)}\le
 \norm{\mathcal S_\sigma(f)-\mathcal S_\sigma(g)}_{L^2(\R;\C)}
 \le L_m\norm{f-g}_{L^2(\R;\C)}.
\end{equation}
We call the inverse maps $\mathcal S_\pm^{-1}:v_\pm\mapsto u_0$ the wave operators.
The scattering operator $\mathcal S_+\circ\mathcal S_-^{-1}:v_-\mapsto v_+$ is given by
\begin{equation}\label{ScatOperatorMain}
 \widehat{v_+}(\xi)=
 \exp\left(\frac{i}{2\pi}\int_0^\xi|\widehat{v_-}(\eta)|^2\dd\eta\right)
 \widehat{v_-}(\xi),\qquad\text{for a.e. }\xi>0 .
\end{equation}
Fix $0\le m<2\pi$. For every $q\in\mathcal B_{\sqrt m}^+$, let $u_q$ be the solution
of \eqref{CMdNLSfocu} with initial datum $q$. Then for all $f,g\in\mathcal B_{\sqrt m}^+$, we have
\begin{equation}\label{UniformFlowIntro}
 \sup_{t\in\R}\norm{u_f(t)-u_g(t)}_{L^2(\R;\C)}
 \le L_m^2\norm{f-g}_{L^2(\R;\C)} .
\end{equation}
\end{Mainthm}

Formula~\eqref{ScatOperatorMain} determines $v_+$ from $v_-$. To express each of
these two states in terms of $u_0$, we use the Lax operator introduced by
G\'erard and Lenzmann~\cite{GerLenz22CPAM}. Let $D=-i\partial_x$ on $L^2$ with domain
$H^1$. For $q\in L^2_+$, the self-adjoint Lax operator $\Lax_q$ on $L^2_+$ is given by
\begin{equation}\label{LaxGen}
 \Lax_q f=Df-q\Pi(\bar q f),\qquad \Dom(\Lax_q)=H^1_+ .
\end{equation}
We justify this expression in Subsection~\ref{SubJost}. Write $\sigma_{\pp}(\Lax_q)$ for the
point spectrum of $\Lax_q$. Assume that $\sigma_{\pp}(\Lax_q)=\varnothing$, as is the case
when $M(q)<2\pi$ by \eqref{EigenMass}. For every $\lambda>0$ and $\sigma\in\{-1,1\}$, we denote
by $\Psi_\lambda^{-\sigma}=\Psi_\lambda^{-\sigma}(\cdot;q)$ the bounded homogeneous Jost solution of
\begin{equation}\label{JostInIntro}
 (D-\lambda)\Psi_\lambda^{-\sigma}=q\Pi(\bar q\Psi_\lambda^{-\sigma}),\qquad
 \lim_{\sigma x\to+\infty}\big(\Psi_\lambda^{-\sigma}(x;q)-e^{i\lambda x}\big)=0 .
\end{equation}
We understand the equation in \eqref{JostInIntro} in the sense of distributions.
Since $q\Pi(\bar q\Psi_\lambda^{-\sigma})\in L^1$, we have
$\partial_x(e^{-i\lambda x}\Psi_\lambda^{-\sigma})\in L^1$. Thus we may use the
continuous representative of $\Psi_\lambda^{-\sigma}$ in the boundary condition.
As in Sun and Zhao~\cite[(9.4)]{SunZhao2026}, we normalize $\Psi_\lambda^+$ at $-\infty$
and $\Psi_\lambda^-$ at $+\infty$.

\smallskip
For $f\in L^1\cap L^2_+$, we define the distorted Fourier transforms by
\begin{equation}\label{DistFDef}
 (\F_q^{-\sigma} f)(\lambda):=\frac1{\sqrt{2\pi}}\int_\R
 f(x)\overline{\Psi_\lambda^{-\sigma}(x;q)}\dd x,\qquad
 \lambda>0,\quad \sigma\in\{-1,1\}.
\end{equation}
By Proposition~\ref{UnitaryJost}, each $\F_q^{-\sigma}$ extends to a unitary
operator from $L^2_+$ onto $L^2(0,+\infty)$. For $u_0$ as in
Theorem~\ref{MainThmScat}, the scattering states are given by
\begin{equation}\label{JostToStatesIntro}
 \F_0 v_\sigma=\F_{u_0}^{-\sigma}u_0
 \quad\text{in }L^2(0,+\infty),\qquad \sigma\in\{-1,1\}.
\end{equation}
In evaluating $\F_{u_0}^{-\sigma}u_0$, we keep the potential $u_0$ fixed and
approximate only the argument in $L^2_+$,
as explained after \eqref{DistDiag}. If $u_0\in L^1$, both integrals below converge
absolutely and, for almost every $\lambda>0$, we have
\[
 \widehat{v_-}(\lambda)=\int_\R u_0(x)\overline{\Psi_\lambda^+(x;u_0)}\dd x,\qquad
 \widehat{v_+}(\lambda)=\int_\R u_0(x)\overline{\Psi_\lambda^-(x;u_0)}\dd x .
\]

\smallskip
The constants $C_m$ and $L_m$ in \eqref{deltaMDef} tend to infinity as $m\to2\pi^-$.
Can we still extend the flow of \eqref{CMdNLSfocu} to every $u_0\in L^2_+$ of mass $2\pi$?
By \eqref{HardySobolevIntro} with $s=-2$, we have $\partial_x^2u\in H^{-2}_+$ for every $u\in L^2_+$.
For $f,g,h\in\Sch_{\ge0}$, put $\mathcal N(f,g,h):=2f\Pi\partial_x(g\bar h)$, so that the right-hand
side of \eqref{CMdNLSfocu} is $i\mathcal N(u,u,u)$ for $u\in\Sch_{\ge0}$.
By Lemma~\ref{HardyTrilinear}, $\mathcal N$ extends uniquely by continuity from $(\Sch_{\ge0})^3$ to
$(L^2_+)^3$ with values in $H^{-2}_+$. In particular, if $u_n\in\Sch_{\ge0}$ and $u_n\to u$ in $L^2_+$, we have
\[
 2u_n\Pi\partial_x(|u_n|^2)\longrightarrow\mathcal N(u,u,u)\quad\text{in }H^{-2}_+ .
\]

\begin{defi}[Weak solutions]\label{WeakSolution}
Let $I\subset\R$ be an open interval containing $0$ and let $u_0\in L^2_+$.
We say that $u\in\mathcal C(I;L^2_+)$ is a weak solution of the focusing CMdNLS
equation~\eqref{CMdNLSfocu} on $I$ with initial datum $u_0$ if $u(0)=u_0$ and,
for every $\varphi\in\mathcal C_c^\infty(I)$, we have
\[
 -\int_I\varphi'(t)u(t)\dd t
 =\int_I\varphi(t)\bigl(i\partial_x^2u(t)+\mathcal N(u(t),u(t),u(t))\bigr)\dd t
 \quad\text{in }H^{-2}_+ .
\]
Both integrals over $I$ are Bochner integrals in $H^{-2}_+$, since the two integrands
belong to $\mathcal C_c(I;H^{-2}_+)$.
\end{defi}

Since $t\mapsto i\partial_x^2u(t)+\mathcal N(u(t),u(t),u(t))$ is continuous from
$I$ into $H^{-2}_+$, the preceding identity is equivalent, for $u(0)=u_0$, to
\[
 u(t)=u_0+\int_0^t\bigl(i\partial_x^2u(s)+\mathcal N(u(s),u(s),u(s))\bigr)\dd s
 \quad\text{in }H^{-2}_+,\qquad t\in I .
\]
In particular, every such weak solution belongs to $\mathcal C^1(I;H^{-2}_+)$.
For every $u_0\in L^2_+$ with $M(u_0)<2\pi$, the flow of \eqref{CMdNLSfocu}
constructed by Killip, Laurens and Vi\c{s}an~\cite[Theorem~1.6]{KillLV2311} assigns
to $u_0$ a global weak solution in the sense of Definition~\ref{WeakSolution},
as we verify in Section~\ref{PrelimSect2}.

\smallskip
Our second main result extends the flow to mass $2\pi$. At this mass the point spectrum
of $\Lax_{u_0}$ determines whether the solution scatters or is a traveling solitary wave.
For either time direction, every prescribed scattering state in $L^2_+$ of mass $2\pi$
arises from a unique initial datum of the extended flow.

\begin{Mainthm}[Scattering and rigidity at mass $2\pi$]\label{MainThmCritical}
For every $T>0$, the flow of the focusing CMdNLS equation~\eqref{CMdNLSfocu} in
Theorem~\ref{MainThmScat} admits a unique continuous extension from
$\{f\in L^2_+:M(f)<2\pi\}$ to $\mathcal B_{\sqrt{2\pi}}^+$ with values in
$\mathcal C([-T,T];L^2_+)$.
The extended flow preserves mass, satisfies the group property and agrees on
$\mathcal B_{\sqrt{2\pi}}^+\cap H^1_+$ with the flow of G\'erard and Lenzmann~\cite{GerLenz22CPAM}.
Every trajectory is a global weak solution of \eqref{CMdNLSfocu} in the sense of Definition~\ref{WeakSolution}.

Let $u$ be the trajectory with initial datum $u_0\in L^2_+$ of mass $2\pi$.
Then precisely one of the following alternatives holds.

\smallskip
$(\mathbf a).$ The operator $\Lax_{u_0}$ has no eigenvalues. The solution $u$ scatters
in both time directions. The limits in \eqref{BothLimits}, formula~\eqref{ScatOperatorMain} and
the representations in \eqref{JostToStatesIntro} hold.

\smallskip
$(\mathbf b).$ The operator $\Lax_{u_0}$ has a single simple eigenvalue $\nu\ge0$.
There exist $a,\theta\in\R$ and $b>0$ such that
\begin{equation}\label{TravellingCritical}
 u_0(x)=\frac{\sqrt{2b}\,e^{i\theta+i\nu x}}{x-a+ib},\qquad
 u(t,x)=\frac{\sqrt{2b}\,e^{i\theta+i\nu x-it\nu^2}}{x-a-2\nu t+ib}.
\end{equation}
No solution of the form \eqref{TravellingCritical} scatters in either time direction.

We denote the set of all initial data in \eqref{TravellingCritical} by
\[
 \mathcal Q:=\left\{x\mapsto\frac{\sqrt{2b}\,e^{i\theta+i\nu x}}{x-a+ib}
 \;:\; a,\theta\in\R,\quad b>0,\quad \nu\ge0\right\}.
\]
For each $\sigma\in\{-1,1\}$, the mapping
\[
 \mathcal S_\sigma:\mathcal B_{\sqrt{2\pi}}^+\setminus\mathcal Q\longrightarrow
 \mathcal B_{\sqrt{2\pi}}^+,\qquad u_0\longmapsto v_\sigma ,
\]
is a mass-preserving homeomorphism. Both $\mathcal S_\sigma$ and its inverse are locally Lipschitz.
Moreover, at each $q\in\mathcal B_{\sqrt{2\pi}}^+\setminus\mathcal Q$ of mass $2\pi$,
the maps $\mathcal S_\sigma$ and $\mathcal S_\sigma^{-1}$ admit mutually inverse
real analytic extensions to open neighborhoods of $q$ and $\mathcal S_\sigma(q)$
in $L^2_+$, respectively.
\end{Mainthm}

Thus $2\pi$ is the sharp mass threshold for scattering in $L^2_+$.
The flow of \eqref{CMdNLSfocu} extends to the whole closed ball
$\mathcal B_{\sqrt{2\pi}}^+$, whereas the domain of
each scattering map excludes precisely $\mathcal Q$. Its range still contains $\mathcal Q$.
Although \eqref{BilipStates} holds on every smaller closed ball, neither $\mathcal S_\sigma$
nor its inverse is uniformly continuous on the open ball of radius $\sqrt{2\pi}$ in $L^2_+$
(Corollary~\ref{Concentration}).

\smallskip
Uniqueness in Theorem~\ref{MainThmCritical} concerns the continuous extension from smaller masses.
We do not claim uniqueness among all weak solutions in the sense of Definition~\ref{WeakSolution}.

\smallskip
Assume $u_0\in L^2_+$ and $M(u_0)\le 2\pi$. If $u_0\in H^1_+$ and $\Lax_{u_0}$ has no eigenvalues, both
scattering limits hold in $H^1_+$. Under the separate assumption $xu_0\in L^2$, scattering
is automatic since $xq\notin L^2$ for every $q\in\mathcal Q$. In this case the $L^2$ scattering
error is $\mathcal O(|t|^{-1})$, with an explicit bound below the threshold.

\begin{cor}\label{CorRateIntro}
Let $u_0\in L^2_+$ with $M(u_0)\le2\pi$ and let $u$ be the corresponding solution
of \eqref{CMdNLSfocu} given by Theorem~\ref{MainThmCritical}.
\par\nopagebreak[4]\smallskip
$\mathbf{(i)}$ Assume that $u_0\in H^1_+$ and $\sigma_{\pp}(\Lax_{u_0})=\varnothing$.
Then the scattering states $v_-,v_+$ belong to $H^1_+$ and the limits in
\eqref{BothLimits} hold in $H^1_+$.

\smallskip
$\mathbf{(ii)}$ Assume that $xu_0\in L^2$. Then $\sigma_{\pp}(\Lax_{u_0})=\varnothing$
by \eqref{EigenMass} and \eqref{TravellingCritical}. Let $v_-,v_+$ be the scattering
states of $u$. For $M(u_0)\le m<2\pi$, put $A_m=1+mC_m$ and $B_m=1+mC_m A_m$.
Then for each $\sigma\in\{-1,1\}$ and every $t$ with $\sigma t>0$, we have
\begin{align}
 \norm{u(t)}_{L^\infty(\R;\C)}^2&\le
 \frac{A_m^2}{2|t|}\norm{u_0}_{L^2(\R;\C)}\norm{xu_0}_{L^2(\R;\C)},\label{DispersiveIntro}\\
 \norm{u(t)-e^{it \partial_x^2}(v_\sigma)}_{L^2(\R;\C)}
 &\le\frac{A_m^2 B_m}{|t|}
 \norm{u_0}_{L^2(\R;\C)}\norm{xu_0}_{L^2(\R;\C)}^2.\label{RateIntro}
\end{align}
If $M(u_0)=2\pi$, there exists $C(u_0)>0$ such that, for
$\sigma\in\{-1,1\}$ and $\sigma t>0$, we have
\[
 \norm{u(t)}_{L^\infty(\R;\C)}^2+
 \norm{u(t)-e^{it\partial_x^2}(v_\sigma)}_{L^2(\R;\C)}
 \le\frac{C(u_0)}{|t|}.
\]
\end{cor}

We now turn to masses larger than $2\pi$. For every $\varepsilon>0$, Kim, Kim and
Kwon~\cite{KimKimKwonBlowup2024} constructed smooth initial data in $L^2_+$ with mass in
$(2\pi,2\pi+\varepsilon)$ whose solutions blow up in finite time.
We ask two questions about global solutions. At a prescribed mass $m>2\pi$,
can all the mass disperse? At the same mass, can a solitary wave retain exactly
$2\pi$ while the remainder disperses? Our third result gives both types of solutions.

\begin{Mainthm}[Scattering and a solitary wave with radiation at each mass above $2\pi$]\label{MainThmAbove}
For every $m>2\pi$ there exist two global solutions $u^{(0)},u^{(1)}$ of \eqref{CMdNLSfocu} in
$\bigcap_{k\ge0}\mathcal C^1(\R;H^k_+)$, both of mass $m$, such that, for every $t\in\R$, we have
\[
 \sigma_{\pp}(\Lax_{u^{(0)}(t)})=\varnothing,\qquad
 \sigma_{\pp}(\Lax_{u^{(1)}(t)})=\{0\}.
\]
The eigenvalue $0$ is simple. Let $Q$ be defined in \eqref{StationaryQ}.
For each $j\in\{0,1\}$ and
$\sigma\in\{-1,1\}$ there exists a radiation state $v_\sigma^{(j)}\in\Sch_{\ge0}$ such that
\begin{equation}\label{AboveIntroLimit}
 \lim_{\sigma t\to+\infty}
 \norm{u^{(j)}(t)-jQ-e^{it \partial_x^2}\bigl(v_\sigma^{(j)}\bigr)}_{L^2(\R;\C)}=0,\qquad
 M(v_\sigma^{(j)})=m-2\pi j .
\end{equation}
For every $k\ge0$ there exists a constant $C_{\rm rad}^{(k)}$ depending on the two solutions
such that, for $j\in\{0,1\}$, $\sigma\in\{-1,1\}$ and $\sigma t>0$, we have
\[
 \norm{u^{(j)}(t)-jQ-e^{it\partial_x^2}\bigl(v_\sigma^{(j)}\bigr)}_{H^k}
 \le\frac{C_{\rm rad}^{(k)}}{|t|}.
\]
In particular, for every $k\ge0$, both solutions are uniformly bounded in $H^k_+$ for $t\in\R$.
For each $j\in\{0,1\}$, formula~\eqref{ScatOperatorMain} holds with $v_\pm$ replaced
by the radiation states $v_\pm^{(j)}$. The solution $u^{(0)}$ scatters in both time
directions and $u^{(1)}$ scatters in neither.
\end{Mainthm}

In \eqref{AboveIntroLimit}, $Q$ has the same position, scale and phase in both time directions.
Theorem~\ref{MainThmAbove} neither classifies all global solutions of mass $m$ nor
determines the lifespan of arbitrary data of that mass.

\smallskip
We take the inner product $\ip f g_{L^2}=\int_\R f(x)\overline{g(x)}\dd x$ to be linear in the first
variable. The phase in \eqref{ScatOperatorMain} determines the inner product of the two states.
\begin{cor}\label{CorAngle}
Let $v_\pm$ be the scattering states in Theorem~\ref{MainThmScat} or in
alternative $(\mathbf a)$ of Theorem~\ref{MainThmCritical}, or put $v_\pm=v_\pm^{(j)}$ for $j\in\{0,1\}$ in
Theorem~\ref{MainThmAbove}. Set $r=M(v_-)$, so that $r=M(u_0)$ in the first two
theorems and $r=m-2\pi j$ in the third. Then we have
\begin{equation}\label{RadAngle}
 |\widehat{v_+}|=|\widehat{v_-}|\quad\text{a.e.},\qquad
 \ip{v_+}{v_-}_{L^2}=\frac{e^{ir}-1}{i},\qquad
 \norm{v_+-v_-}_{L^2(\R;\C)}^2=2(r-\sin r).
\end{equation}
Thus $v_+\perp v_-$ in $L^2$ if and only if $r\in2\pi\mathbb Z$. In particular,
the two states are orthogonal in alternative $(\mathbf a)$ of Theorem~\ref{MainThmCritical}.
\end{cor}

Taking $u_0=Q$ gives the stationary solution. Prescribing $v_-=Q$ in
Theorem~\ref{MainThmCritical} gives a scattering solution with $v_+\perp Q$.
Since $\widehat Q(\xi)=-2\pi i\sqrt2\,e^{-\xi}$ for $\xi>0$, formula~\eqref{ScatOperatorMain} gives
\[
 \widehat{v_+}(\xi)=e^{2\pi i(1-e^{-2\xi})}\widehat Q(\xi),\qquad\text{for a.e. }\xi>0 .
\]

\subsection{Strategy of the Proof}\label{SubStrategy}
We first explain how to determine the two scattering states in
Theorem~\ref{MainThmScat} from the initial datum $q=u_0$.
Since $M(q)<2\pi$, the eigenvector identity \eqref{EigenMass} excludes
the existence of eigenvalues of $\Lax_q$. Frank and
Read~\cite[Corollary~5.2 and Theorem~5.3]{FrankRead2025} obtained the unitary
spectral representation of $\Lax_q$ associated with $\Psi_\lambda^-$.
The other normalization in \eqref{JostInIntro} is obtained by means of the
transmission coefficient $\Gamma_q$ defined in \eqref{JostJump}. Indeed, we have
\[
 \Psi_\lambda^+(\cdot;q)=\Gamma_q(\lambda)\Psi_\lambda^-(\cdot;q),\qquad
 \F_q^+ f=\overline{\Gamma_q}\,\F_q^- f,\quad f\in L^2_+,
\]
where the conjugation follows from \eqref{DistFDef}.
In Subsection~\ref{SubJost} we derive both representations directly from the
Jost equations. We first compute the jump of the resolvent in scalar products
and then use translates of a single Hardy function to prove surjectivity.

\smallskip
To recover the solution from either scattering state, we use the generator
$-i\G$ of the Lax--Beurling left shift semigroup on $L^2_+$ (see
Section~\ref{PrelimSect2}). For regular solutions, the linearization formula of
Sun~\cite[Theorem~4.12]{SunHZ2026}, recalled in Lemma~\ref{ShiftLinearization},
gives a unitary operator $U(t)$ such that $U(t)q=u(t)$ and
\[
 U(t)^*\G U(t)f=(\G+2t\Lax_q)f,\qquad f\in\Dom(\G)\cap H^2_+ .
\]
The idea of the semigroup method is to compute the commutators of the bounded
left shifts with the Toeplitz operators and then pass to the generator by
difference quotients. In this way one obtains both the invariance of
$\Dom(\G)\cap H^2_+$ under $U(t)$ and the preceding identity without interchanging
$\G$ with the time derivative or assuming that $xq\in L^2$.

\smallskip
Since $\Lax_q$ acts as multiplication by $\lambda$ in both spectral representations,
it remains to determine the action of $\G$. For $q\in\Sch_{\ge0}$ with $M(q)<2\pi$,
Tian and Zhang~\cite[Proposition~A.9]{TianZhang2026} obtained the formula associated
with $\Psi_\lambda^-$. In Proposition~\ref{ActGProp} we first compare the Jost solutions
at two frequencies to determine the transmission phase. We then prove the formula for
$\Psi_\lambda^-$ directly and use the phase to obtain the one for $\Psi_\lambda^+$.
The two formulas involve complementary Szeg\H{o} projections in the spectral variable.

\smallskip
For fixed $t$, the explicit formula determines the Poisson integral of $u(t)$ at each point
$z$ of the upper half-plane. We pass to the real axis in an integral equation for the
correction to the free evolution. To estimate the inverse of the resulting operator,
we regard the primitive of a product $ah$ of two $L^2$ functions as a plane curve.
For $a,h\in L^2_+$, the integral of $ah$ over $\R$ vanishes and the curve is closed.
For a related isoperimetric estimate in this case, see Killip, Marsden and
Vi\c{s}an~\cite[Lemma~3.3 and Corollary~3.4, (3.14)]{KMV2026}.
In Lemma~\ref{VolterraLem} the endpoints need not coincide. We join them by a segment
and apply the periodic Wirtinger inequality to the resulting closed curve.
This gives the constant $2\pi$ in the mass restriction and, below this mass,
an inverse bound uniform in the orthogonal projection.

\smallskip
To see how time enters the argument, fix $\sigma\in\{-1,1\}$ and take $v_\sigma$ as in
\eqref{JostToStatesIntro}. Since $v_\sigma\in L^2_+$, its Fourier transform $w=\F_0 v_\sigma$
vanishes almost everywhere on $(-\infty,0)$. Put $b_t(\lambda)=e^{-it\lambda^2}w(\lambda)$.
In the formula for the difference from the free solution, Plancherel's identity in
$\operatorname{Re}z$ leads to the products
\[
 \overline{b_t(\lambda)}b_t(\lambda+r)
 =e^{-itr^2-2itr\lambda}\overline{w(\lambda)}w(\lambda+r),\qquad r>0.
\]
For almost every $r>0$, the function
$\lambda\mapsto\overline{w(\lambda)}w(\lambda+r)$ belongs to $L^2(\R_\lambda)$.
For each such $r$, let $\eta$ be the Fourier variable dual to $\lambda$.
The factor $e^{-2itr\lambda}$ translates the Fourier transform of this product by $-2tr$.
Thus in \eqref{TailIdentity} the projection in the spectral variable retains the part of
the original transform for which $\sigma(\eta-2tr)>0$, i.e. $\eta>2tr$ for $\sigma=1$
and $\eta<2tr$ for $\sigma=-1$. The $L^2$ norm of this tail of the unitary Fourier
transform tends to zero as $\sigma t\to+\infty$. Its square is bounded by
$\norm{\bar w(\cdot)w(\cdot+r)}_{L^2(\R;\C)}^2$, which is integrable in $r>0$ by
\eqref{dbNorm}. Dominated convergence in \eqref{dbProjection} then gives the decay of
the error in \eqref{DifferenceFree}.

\smallskip
We next explain how to prescribe either scattering state.
Fix $0\le m<2\pi$ and $v\in\mathcal B_{\sqrt m}^+$. For $t<0$, we solve
\eqref{CMdNLSfocu} from time $t$ to time zero with datum $e^{it\partial_x^2}(v)$
at time $t$. Denote by $p_t$ the value of this solution at time zero.
By conservation of mass, $p_t\in\mathcal B_{\sqrt m}^+$. Formulas
\eqref{TimeEvolution} and \eqref{ApproxFree} yield
$\mathcal S_-(p_t)\to v$ in $L^2_+$ as $t\to-\infty$.
Thus $\mathcal S_-(\mathcal B_{\sqrt m}^+)$ is dense in $\mathcal B_{\sqrt m}^+$.
By \eqref{BilipStates} this range is closed. Hence the incoming map is onto
and $p_t\to\mathcal S_-^{-1}(v)$ in $L^2_+$ as $t\to-\infty$.
The phase rotation in \eqref{ScatOperatorMain} preserves the modulus of the Fourier
transform and is therefore inverted by changing the sign of the phase.
This proves the surjectivity of $\mathcal S_+$ as well.

\smallskip
At mass $2\pi$ the argument separates into two cases. If $\Lax_{u_0}$ has an eigenvalue,
formula~\eqref{EigenMass} forces equality in the Cauchy--Schwarz inequality. Hence $u_0$ is itself
an eigenvector. Removing a plane wave reduces the eigenvalue equation to the ground
state equation of G\'erard and Lenzmann~\cite[Lemma~4.1]{GerLenz22CPAM}.

\smallskip
In the absence of eigenvalues the distorted Fourier transforms are still unitary,
but the bound in \eqref{VolBound} degenerates. For each fixed $w\in L^2(0,+\infty)$
of squared norm $2\pi$, Lemma~\ref{EndpointInverse} gives a bound for the inverse
uniform in $x$ and $t$. On compact sets this follows from continuity of the inverse
in operator norm. To treat unbounded parameters, we first pass to the whole space
$L^2(\R_\lambda)$ and then conjugate the integral equation by multiplication by
$e^{ix\lambda-it\lambda^2}$. This multiplier need not preserve the range of the
projection. After conjugation the Volterra operator is fixed
and only the projection depends on $(x,t)$. From any sequence with $x_j^2+t_j^2\to+\infty$
we can extract a subsequence along which the projections converge strongly to a multiplication
operator. Composition on the right with the compact Volterra operator gives convergence
in operator norm. Since the limiting Volterra equation is uniquely solvable, the inverse
norms remain bounded along this subsequence.
The uniform bound persists in a neighborhood of $w$ and yields \eqref{LocalInverseLip}.
We first apply this estimate to the distorted Fourier transform
of the initial datum. Conversely, given any $v\in L^2_+$ of mass $2\pi$, we may take
$w=\widehat v/\sqrt{2\pi}$ in \eqref{LocalInverseLip} before knowing whether $v$
belongs to the range of $\mathcal S_\sigma$. In either case approximation by data of
smaller mass gives convergence in $L^2$ uniformly for $t\in\R$. For a solitary wave,
we prove continuity on compact time intervals by means of the explicit formula
\eqref{PhysicalEF}. We apply the resolvent in physical space to the initial datum and
take the right trace at zero of the Fourier transform of the resulting function.

\smallskip
Above the threshold we reverse the construction. We prescribe a smooth spectral
function supported on finitely many disjoint intervals and adjoin a scalar component
for $u^{(1)}$. In Lemma~\ref{AboveWeightLem} we first choose the number of intervals,
then their separation and finally the distance of the first interval from the origin.
Splitting the mass among the intervals controls the diagonal blocks.
Separating the intervals limits their interaction, and moving them away from zero
weakens the coupling to the scalar component.
The resulting weighted estimate makes the boundary trace $\mathcal J_t$ of the
semigroup an isometry into $L^2(0,+\infty)$. Applying $\F_0^{-1}$, we obtain an isometry
$\mathcal V_t=\F_0^{-1}\mathcal J_t$ into $L^2_+$ whose range contains the solution.
We recover the equation by differentiating the trace with respect to $t$ and using
the commutator with multiplication by the spectral variable. The same commutator
gives the intertwining identity of Proposition~\ref{AboveIntertwining}.
By \eqref{EigenMass}, no eigenvector of the Lax operator can be orthogonal to
$\Ran\mathcal V_t$. Thus the intertwining identity determines the entire point
spectrum in both models. For $u^{(1)}$, the scalar component accounts for the
simple eigenvalue at zero and contributes exactly $2\pi$ to the mass.

\subsection{Previous Results and Contributions of the Present Paper}\label{PreviousResults}
\textit{Scattering below the mass of $Q$.}
Write $H^{1,1}=\{f\in H^1:xf\in L^2\}$. For $u_0\in H^{1,1}\cap L^2_+$ with $M(u_0)<2\pi$,
G\'erard and Lenzmann~\cite[Theorem~1.1 and Lemma~C.1]{GerLenz22CPAM} constructed a global
$H^1_+$ solution with $xu(t)\in L^2$ on every compact time interval. The soliton resolution
theorem of Kim and Kwon~\cite[Theorem~1.1 and p.~7]{SoliReso2024KimKwon} then gives
forward scattering, since each soliton carries mass $2\pi$.
For $u_0\in L^1\cap L^2_+$ in the same mass range, Corollary~A.15 of Tian and
Zhang~\cite{TianZhang2026} shows that $u_0$ is analyzable in their sense.
The global solution in Theorem~\ref{MainThmScat} preserves mass and is a limit of
smooth solutions in $\mathcal C([0,T];L^2_+)$ for every $T>0$, as recalled in
Section~\ref{PrelimSect2}. Hence it is flow--Lax admissible in the sense of
\cite[Definition~1.3]{TianZhang2026}. Since $\sigma_{\pp}(\Lax_{u_0})=\varnothing$,
their Condition~5.1 is vacuous and the soliton sum in their formula~(1.8) is empty.
Thus their Theorem~1.4 gives the outgoing state in terms of the distorted Fourier
transform. In both cases, backward scattering follows by applying the respective
result to $\overline{u(-t,-x)}$. This symmetry of \eqref{CMdNLSfocu} preserves the
mass, the spaces $L^2_+$, $H^{1,1}$ and $L^1$, and approximation by smooth
solutions on compact time intervals.

\smallskip
Chen~\cite[Theorem~1.5 and Remark~1.7]{ChenScattering} proved scattering for all $L^2_+$ data
in the defocusing case and observed that his argument can be adapted to the focusing case
below mass $2\pi$. We follow his approach to the large-time asymptotics of the explicit formula.
For the focusing equation the estimate needed in both the direct and the inverse problems is
the bound \eqref{VolBound} for projected Volterra operators. For fixed $0\le m<2\pi$,
it is uniform over all orthogonal projections $\VolP$ and all $a\in L^2$ with
$\norm a_{L^2(\R;\C)}^2\le m$. No spatial decay assumption is needed.

\smallskip
\textit{Prescribing the scattering states.}
For fixed $q\in L^2_+$ with $\sigma_{\pp}(\Lax_q)=\varnothing$,
Proposition~\ref{UnitaryJost} gives two unitary transforms $\F_q^\pm$.
In \eqref{JostToStatesIntro} the initial datum determines both the function to which
the transform is applied and the transform itself. Fix $0\le m<2\pi$. By \eqref{TimeEvolution}, we have
\[
 u_q(t)=\mathcal S_\sigma^{-1}\bigl(e^{it\partial_x^2}(\mathcal S_\sigma(q))\bigr),
 \qquad q\in\mathcal B_{\sqrt m}^+,\quad t\in\R .
\]
The lower bound in \eqref{BilipStates} shows that $\mathcal S_\sigma^{-1}$ is
$L_m$-Lipschitz on $\mathcal B_{\sqrt m}^+$. Once the wave operators have been
constructed, combining this fact with the upper bound and the unitarity of the
free group recovers \eqref{UniformFlowIntro} with the factor $L_m^2$.
Theorem~\ref{MainThmCritical} allows us to prescribe either scattering state even at mass $2\pi$.
The local real analytic extensions in that theorem are obtained in
Proposition~\ref{RealAnalyticMaps} by inverting the same two families of operators
as below the threshold.

\smallskip
For $q\in\mathcal B_{\sqrt{2\pi}}^+\setminus\mathcal Q$, prescribing the outgoing
state $v_+=\mathcal S_+(q)$ is equivalent to prescribing the reflection coefficient
$\beta_q$. Indeed, with the normalization of Frank and
Read~\cite[(6.5) and Remark~6.2]{FrankRead2025}, we deduce from
\eqref{JostToStatesIntro} and Plancherel's identity that
\[
 \beta_q=i\sqrt{2\pi}\,\F_q^-q=i\widehat{v_+}\quad\text{in }L^2(0,+\infty),\qquad
 \norm{\beta_q}_{L^2((0,+\infty);\C)}^2=2\pi M(q).
\]
Thus $q\mapsto\beta_q$ is a locally bi-Lipschitz homeomorphism of
$\mathcal B_{\sqrt{2\pi}}^+\setminus\mathcal Q$ onto the closed ball of radius $2\pi$
centered at the origin in $L^2(0,+\infty)$. Given $b$ in this ball, extend it by zero
to the negative half-line. The unique $q\in\mathcal B_{\sqrt{2\pi}}^+\setminus\mathcal Q$
satisfying $\beta_q=b$ is $\mathcal S_+^{-1}\bigl(\F_0^{-1}(-ib/\sqrt{2\pi})\bigr)$.

\smallskip
Let us point out the different roles played by $Q$ as a scattering state and as
an initial datum. The wave operator $\mathcal S_\sigma^{-1}$ is locally Lipschitz
at every prescribed scattering state, including $Q$. On the other hand, as the
initial datum $u_0\in\mathcal B_{\sqrt{2\pi}}^+\setminus\mathcal Q$ tends to a
solitary wave datum with Lax eigenvalue $\nu$, the Fourier mass of each scattering
state concentrates at $\nu$, whereas the state itself converges weakly to zero
(Corollary~\ref{Concentration}).

\smallskip
\textit{Dynamics at the threshold.}
G\'erard and Lenzmann~\cite[Theorems~1.1 and~1.2]{GerLenz22CPAM} proved global
well-posedness at mass $2\pi$ in $H^1_+$ and classified the traveling solitary waves.
Theorem~\ref{MainThmCritical} extends the subthreshold $L^2_+$ flow of \eqref{CMdNLSfocu}
constructed in~\cite[Theorems~1.4 and~1.6]{KillLV2311} continuously to $\mathcal B_{\sqrt{2\pi}}^+$ on every
compact time interval. The restriction to nonnegative frequencies allows us to pass to
the limit in \eqref{CMdNLSfocu} in $H^{-2}_+$ by Lemma~\ref{HardyTrilinear}.
The waves in \eqref{TravellingCritical} exhaust the nonscattering trajectories
of this extended flow on the boundary of the ball.

\smallskip
For $u_0\in L^1\cap L^2_+$ with $\sigma_{\pp}(\Lax_{u_0})=\varnothing$,
the second assertion of \cite[Corollary~A.15]{TianZhang2026} gives analyzability
at any mass. For such data, \cite[Theorem~1.4]{TianZhang2026} gives forward scattering
for every global flow--Lax admissible solution.
At mass $2\pi$, Theorem~\ref{MainThmCritical} constructs the global solution and
determines both scattering states for every $u_0\in L^2_+$ with
$\sigma_{\pp}(\Lax_{u_0})=\varnothing$, without any spatial decay assumption.

\smallskip
For an initial datum of mass $2\pi$ outside $H^{1/2}\cup L^1$ whose solution scatters,
take $\widehat{u_0}(\xi)=2\pi/(1+\xi)$ for $\xi>0$ and zero otherwise.
By Plancherel's identity, $M(u_0)=2\pi$. The $1/\xi$ decay of $\widehat{u_0}$ as $\xi\to+\infty$ implies
$u_0\notin H^{1/2}$, and its jump at zero implies $u_0\notin L^1$.
Since all the solitary waves in \eqref{TravellingCritical} belong to $H^1_+$,
this datum gives a scattering solution with $\ip{v_+}{v_-}_{L^2}=0$.

\smallskip
We equip the space $\mathcal C_b(\R;X)$ of bounded continuous functions into a Banach
space $X$ with the uniform norm. By Corollary~\ref{OrbitCont}, the map
$q\mapsto u_q$ from $\mathcal B_{\sqrt{2\pi}}^+$ to $\mathcal C_b(\R;L^2_+)$ is locally Lipschitz
off $\mathcal Q$ and discontinuous at each point of $\mathcal Q$. The limits in \eqref{OrbitJump}
explain the restriction to compact time intervals at a solitary wave.
For every scattering trajectory of mass $2\pi$, formula~\eqref{DistanceToSolitaryWaves}
shows that its squared $L^2$ distance to the whole family $\mathcal Q$ tends to
$4\pi$ in both time directions.

\smallskip
\textit{Mass above $2\pi$.}
The $n$-solitons of G\'erard and Lenzmann~\cite[Proposition~5.2 and the discussion
following it]{GerLenz22CPAM} have mass $2\pi n$. At each mass $2\pi+\varepsilon$ with
$\varepsilon>0$ sufficiently small, Hogan and Kowalski~\cite[Theorem~1.1]{HoganKowalski2024}
constructed a smooth solution for which every positive Sobolev norm tends to infinity
at the end of the maximal forward lifespan, which may be finite or infinite.
If $M(q)=m$ and $\Lax_q$ has $N_{\pp}$ eigenvalues, the component of $q$ orthogonal to the
eigenvectors has mass $m-2\pi N_{\pp}$. This follows from \eqref{EigenMass}, in agreement
with the trace formula of Frank and Read~\cite[Theorem~9.1]{FrankRead2025}.
For analyzable initial data and a flow--Lax admissible solution on $[0,+\infty)$,
Tian and Zhang~\cite[Theorem~1.4]{TianZhang2026} prove that the forward decomposition
in~\cite[(1.7)--(1.11)]{TianZhang2026} is equivalent to sequential rigidity of the
discrete components in the sense of~\cite[Condition~5.1]{TianZhang2026}.

\smallskip
In Theorem~\ref{MainThmAbove} we prescribe the mass $m>2\pi$ and construct a global
smooth solution for each of the two cases $N_{\pp}=0$ and $N_{\pp}=1$. Both solutions are bounded in
every $H^k_+$, $k\ge0$. For $N_{\pp}=1$, after subtracting the free radiation in each time
direction, we recover the same stationary wave $Q$ with an error of order $|t|^{-1}$
in every $H^k$. We return to the role of spatial decay
\hyperlink{WeightedComparison}{after the proof of Theorem~\ref*{MainThmAbove}}.

\smallskip
\textit{Rates of convergence and the extension to $L^2(\R;\C)$.}
For $u_0\in L^2_+$ of sufficiently small mass, Killip, Laurens, Murphy and
Vi\c{s}an~\cite[Theorem~1.5]{KLMV2609DisDecay} proved pointwise decay of order
$|t|^{-1/2}$ for almost every $t$ if $u_0\in L^1$. If $xu_0\in L^2$, they also obtained
an $L^2$ scattering error of order $|t|^{-1}$. Under the latter assumption, we obtain
both rates for $M(u_0)\le2\pi$. Below mass $2\pi$, we combine their Galilean conservation
law with Lemma~\ref{CoerciveLem} to prove \eqref{DispersiveIntro} and \eqref{RateIntro}.
At mass $2\pi$, the constants depend on the datum. We apply the uniform-in-time
Lipschitz estimate of Corollary~\ref{OrbitCont} to smooth approximations of $u_0$
and their positive frequency shifts. By Galilean invariance, this gives an $L^2$ bound
for the difference quotients of the solution after multiplication by $e^{-ix^2/(4t)}$.
\par\smallskip\noindent
Hadama~\cite[Theorem~1.3]{Hadama26INLS} proved small-data scattering in $L^2(\R;\C)$
without a Fourier support restriction. For $0\le m<2\pi$, Galilean invariance
allows us to extend the flow on $\mathcal B_{\sqrt m}^+$ to a continuous
one-parameter group on the closed ball of radius $\sqrt m$ in $L^2(\R;\C)$.
For general $L^2$ data in this ball, we define the trajectories by continuity
from initial data whose Fourier supports are bounded below. Both scattering maps
are onto the ball and satisfy \eqref{BilipStates} with the same constant $L_m$.
For $H^1$ data, we also verify that the resulting trajectory satisfies
\eqref{CMdNLSfocu} in the sense of distributions
(see Proposition~\ref{FullLineProp} and Remark~\ref{FullLineObstruction}).

\subsection{Nonlinear Scattering in Time and Related Equations}\label{SubTimeComp}
The Jost solutions in \eqref{JostInIntro} describe scattering in the space variable
for a fixed potential. Frank and Read~\cite[(11.5)--(11.6)]{FrankRead2025} gave a formal
derivation of the evolution of the scattering coefficients.
Under the weighted regularity assumptions of~\cite[Theorem~1.5]{SWZ26DirScaCMdNLSfoc},
Sun, Wang and Zhao state in~\cite[(1.33)]{SWZ26DirScaCMdNLSfoc} that for every
$\lambda>0$ outside $\sigma_{\pp}(\Lax_{u_0})$ the transmission coefficient is constant
in time and the reflection coefficient acquires the factor $e^{-it\lambda^2}$ throughout
the interval of existence.

\smallskip
For smooth, rapidly decreasing initial data below the threshold, we first derive
the transmission phase of Frank and Read~\cite[(4.12) and (6.8)]{FrankRead2025}
for the fixed initial potential. We use this phase to pass from one spectral
representation to the other and extend the phase formula by approximation in
Corollary~\ref{PhaseCor}. The reconstruction formula \eqref{BoundarySolution} and
the Fourier tail identity \eqref{TailIdentity} then give scattering in time with the
states in \eqref{JostToStatesIntro}, without assuming either evolution law.

\smallskip
For scattering trajectories of mass at most $2\pi$, we can now deduce the
corresponding evolution laws from Theorems~\ref{MainThmScat} and~\ref{MainThmCritical}.
Indeed, let $q\in\mathcal B_{\sqrt{2\pi}}^+\setminus\mathcal Q$ and $t\in\R$.
By the group property, the solution with initial datum $u_q(t)$ is the time
translate $u_q(t+\cdot)$. It scatters in both time directions, so $u_q(t)\notin\mathcal Q$.
By uniqueness of the scattering states and the identity
$\beta_q=i\widehat{\mathcal S_+(q)}$, we obtain
\[
 \begin{aligned}
 \mathcal S_\sigma(u_q(t))&=e^{it\partial_x^2}(\mathcal S_\sigma(q))
     &&\text{in }L^2_+,\qquad \sigma\in\{-1,1\},\\
 \beta_{u_q(t)}&=e^{-it\lambda^2}\beta_q
     &&\text{in }L^2(0,+\infty).
 \end{aligned}
\]
In particular, the modulus of $\F_0(\mathcal S_-(q))$ is preserved under the
flow. It follows from \eqref{GammaPhase} that
$\Gamma_{u_q(t)}(\lambda)=\Gamma_q(\lambda)$ for every $\lambda>0$.

\smallskip
For the derivative nonlinear Schr\"odinger equation
$i\partial_t u+\partial_x^2u=-i\partial_x(|u|^2u)$, a logarithmic phase appears along
rays of fixed $x/t$ for small localized data (Byars~\cite[Theorem~1.2]{ByarsDNLS}).
For \eqref{CMdNLSfocu}, the limits in \eqref{BothLimits} require no time-dependent
phase correction. At frequency $\xi>0$, the rotation angle in \eqref{ScatOperatorMain}
is the Fourier mass of the incoming state on $[0,\xi]$. Notice that $\Pi\partial_x$ acts on the density in
\eqref{CMdNLSfocu} and its multiplier $ik\ind_{\{k>0\}}$ vanishes at $k=0$.
Here $\ind_E$ denotes the indicator function of $E$.

\smallskip
\textit{Can the incoming and outgoing states coincide?}
For the defocusing Davey--Stewartson II equation, Nachman, Regev and
Tataru~\cite[Theorems~1.2 and~1.6]{NachmanRegevTataru2020} proved that the maps
from the initial datum to the two scattering states are norm-preserving
diffeomorphisms of $L^2(\R^2;\C)$ and coincide.
For \eqref{CMdNLSfocu}, the only fixed point of $\mathcal S_+\circ\mathcal S_-^{-1}$
on $\mathcal B_{\sqrt{2\pi}}^+$ is zero. Indeed, for $r=M(v_-)>0$,
formula~\eqref{RadAngle} gives $\norm{v_+-v_-}_{L^2(\R;\C)}^2=2(r-\sin r)>0$.

\smallskip
\textit{Can a solution at the threshold scatter in only one time direction?}
For the focusing energy-critical nonlinear Schr\"odinger equation in dimensions
$3,4,5$, Duyckaerts and Merle~\cite[Theorem~1]{DuyMerle} constructed a global
radial solution $W^-$ at the energy of the ground state $W$ which scatters as
$t\to-\infty$ and converges to $W$ in $\dot H^1$ as $t\to+\infty$.
For the extended flow of \eqref{CMdNLSfocu} at mass $2\pi$, scattering in either
direction rules out a Lax eigenvalue and hence implies scattering in both directions.

\smallskip
For the focusing mass-critical nonlinear Schr\"odinger equation, Dodson~\cite{Dodson2015}
proved global well-posedness and scattering below the mass of the ground state.
At the ground state mass, it follows from~\cite{DodsonHigher,DodsonQuintic}
that in dimensions $1\le d\le15$ every global solution either scatters in both
time directions or is a solitary wave up to symmetries.
For the self-dual Chern--Simons--Schr\"odinger equation with equivariance index
$m=0$, Li and Liu~\cite[Theorem~1.3]{LiLiuCSS} proved that every radial $H^1$ solution at the
threshold mass is static up to symmetries or scatters in both time directions.
For \eqref{CMdNLSfocu} the Hardy space restriction excludes the pseudo-conformal
transform of $Q$~\cite[Remark~1.1(4)]{GerLenz22CPAM}. At mass $2\pi$, the point spectrum
of $\Lax_{u_0}$ distinguishes the two alternatives in Theorem~\ref{MainThmCritical}.

\smallskip
Above the threshold, a solitary wave may coexist with free radiation in both time
directions. For the focusing cubic nonlinear Schr\"odinger equation on the line,
Koch and Tataru~\cite[Proposition~5.6, (5.3)]{KochTataru2024} express the
mass increment under B\"acklund transformations in terms of the imaginary
parts of the added eigenvalues.
In the proof of Theorem~\ref{MainThmAbove} we adjoin a scalar component to the
continuous spectral data. By \eqref{AboveDomain} and \eqref{AboveIso}, this component
contributes exactly $2\pi$ to the mass. It gives the same solitary wave $Q$
in both time directions.

\subsection{Organization of the Paper}
In Section~\ref{PrelimSect2} we explain why the solution in Theorem~\ref{MainThmScat} satisfies
Definition~\ref{WeakSolution}, recall some properties of the shift semigroup and prove the
estimates for the projected Volterra operators and the nonlinearity.
In Section~\ref{SectSpectral} we study the dependence of the distorted Fourier transforms
on the potential and use the linearization formula for the generator of the left
shift semigroup to reconstruct the solution from either scattering state.
We prove Theorem~\hyperlink{proof.MainThmScat}{\ref*{MainThmScat}} in Subsection~\ref{SubBelow}.
In Subsection~\ref{SubCritical} we prove Theorem~\hyperlink{proof.MainThmCritical}{\ref*{MainThmCritical}}.
We show that the Fourier mass of each scattering state concentrates at the Lax eigenvalue
as the initial datum approaches a solitary wave. We also prove that the scattering maps
admit local real analytic extensions at mass $2\pi$ away from $\mathcal Q$.
In Subsection~\ref{SubFurther} we prove Corollary~\hyperlink{proof.CorRateIntro}{\ref*{CorRateIntro}}
and extend the trajectories prescribed by \eqref{GalileanExtension} to all data in
$L^2(\R;\C)$ of mass less than $2\pi$.
In Section~\ref{SectAbove} we give a necessary condition for scattering in terms of the
momentum and prove Theorem~\hyperlink{proof.MainThmAbove}{\ref*{MainThmAbove}} and Corollary~\hyperlink{proof.CorAngle}{\ref*{CorAngle}}.

\section{Notation and Preliminaries}\label{PrelimSect2}
\setlength{\abovedisplayskip}{5pt plus 2pt minus 3pt}
\setlength{\belowdisplayskip}{5pt plus 2pt minus 3pt}

We first verify that the solution in Theorem~\ref{MainThmScat} satisfies
Definition~\ref{WeakSolution}. Since $i\,\Id-\mathbb H=2i\Pi$, the focusing CMdNLS
equation~\eqref{CMdNLSfocu} takes the form
\begin{equation}\label{CMdNLSProj}
 \partial_tu=i\partial_x^2u+2u\Pi\partial_x(|u|^2).
\end{equation}
By density of $\Sch_{\ge0}$ in $H^1_+$, the extension of $\mathcal N$ in Lemma~\ref{HardyTrilinear}
satisfies
\[
 \mathcal N(f,g,h)=2f\Pi\partial_x(g\bar h),\qquad \forall (f,g,h)\in(H^1_+)^3.
\]
Indeed, the right-hand side depends continuously on $(f,g,h)\in(H^1_+)^3$ with values in $L^2$,
since $H^1$ is an algebra continuously embedded in $L^\infty$.

\smallskip
Let $u_0\in L^2_+$ with $M(u_0)<2\pi$ and take any
sequence $q_n\in\Sch_{\ge0}$ such that $q_n\to u_0$ in $L^2_+$ and $\sup_n M(q_n)<2\pi$.
Let $u_n$ be the smooth solution of \eqref{CMdNLSfocu} with $u_n(0)=q_n$.
Killip, Laurens and Vi\c{s}an~\cite[Theorems~1.4, 1.6 and~5.3]{KillLV2311} proved that
$u_n\to u$ in $\mathcal C([-T,T];L^2_+)$ for every $T>0$, where the limit $u$ depends
only on $u_0$. Lemma~\ref{HardyTrilinear} implies that
\[
 i\partial_x^2u_n+\mathcal N(u_n,u_n,u_n)
 \longrightarrow i\partial_x^2u+\mathcal N(u,u,u)
 \quad\text{in }\mathcal C([-T,T];H^{-2}_+).
\]
Passing to the limit gives $u(0)=u_0$ and the integral identity following
Definition~\ref{WeakSolution}. Thus $u$ is a weak solution of \eqref{CMdNLSfocu}.
In Definition~\ref{WeakSolution}, approximation at each fixed time defines the nonlinearity
$\mathcal N(u(t),u(t),u(t))$. In~\cite{KillLV2311}, approximation of the initial datum determines the entire trajectory
of the flow of \eqref{CMdNLSfocu} uniquely. We do not assert that every weak solution
with initial datum $u_0$ coincides with $u$. When $M(u_0)=2\pi$, we prove in
Subsection~\ref{SubCritical} that the same convergence holds for $q_n\in\Sch_{\ge0}$ tending
to $u_0$ in $L^2_+$ with $M(q_n)<2\pi$ for each $n$.

\smallskip
We write $\C_\pm=\{z\in\C:\pm\operatorname{Im}z>0\}$ and extend $\F$ to the space $\Sch'$
of tempered distributions. With the normalization of Section~\ref{Intro}, Plancherel's identity reads
\begin{equation}\label{InProdPlancherel}
 \ip f g_{L^2}=\int_\R f(x)\overline{g(x)}\dd x
 =\frac1{2\pi}\int_\R\widehat f(\xi)\overline{\widehat g(\xi)}\dd\xi .
\end{equation}
We put $\Rp=(0,+\infty)$ and distinguish $L^2(\Rp)$ in the spectral variable
from $L^2_+$ in the physical variable.
Whenever we regard a function on $\Rp$ as a function on $\R$, we extend it by zero.
For every $f\in L^2_+$, we identify $\F_0 f$ with its restriction to $\Rp$.

\smallskip
When both frequency projections occur, we write
\[
 \Pi_{\geq 0}:=\Pi,\qquad \Pi_{<0}:=\Id-\Pi,\qquad
 L^2_-:=\Pi_{<0}\bigl(L^2(\R;\C)\bigr).
\]
Thus $L^2=L^2_+\oplus L^2_-$, and the Fourier multipliers of $\Pi_{\geq 0}$ and
$\Pi_{<0}$ are $\ind_{\{\xi\geq 0\}}$ and $\ind_{\{\xi<0\}}$, respectively.

\smallskip
For a bounded linear operator $A:X\to X$ on a Hilbert space $X$, we write
$\|A\|_{\op}:=\sup_{\|f\|_X\le1}\|Af\|_X$ for its operator norm.
We denote the Hilbert--Schmidt norm on $X$ by $\|\cdot\|_{\HS(X)}$.
For two operators $A$ and $B$ we write $[A,B]=AB-BA$ on $\Dom(AB)\cap\Dom(BA)$.

\begin{defi}\label{PoissonDefinition}
For every $f\in L^2+L^\infty$, its Poisson integral $\underline{f}:\C_+\to\C$ is defined by
\begin{equation}\label{PoiIntDefSect2}
 \underline{f}(z)=\Pz(f):=\frac{\operatorname{Im}z}{\pi}
 \int_\R\frac{f(r)}{|r-z|^2}\dd r,\qquad z\in\C_+ .
\end{equation}
In particular, for every fixed $t\in\R$ we distinguish the solution $u(t)$ from its Poisson integral
$\underline{u(t)}$ by writing
\[
 u(t):\R\to\C,\quad x\mapsto u(t,x),\qquad
 \underline{u(t)}:\C_+\to\C,\quad z\mapsto\underline{u}(t,z):=\Pz(u(t)).
\]
For $u(t)\in L^2_+$ the first mapping is understood up to equality almost everywhere.
\end{defi}

For $f\in L^2_+$ and $z\in\C_+$, we recall from~\cite[(6.2)--(6.3)]{SunZhao2026} that
\begin{equation}\label{PoissonFourier}
 \Pz(f)=\frac1{2\pi}\int_0^\infty e^{iz\xi}\widehat f(\xi)\dd\xi,\qquad
 |\Pz(f)|\le\frac{\norm f_{L^2(\R;\C)}}{\sqrt{4\pi\operatorname{Im}z}} .
\end{equation}
Hence $\underline{f}$ is holomorphic, and we have
\begin{equation}\label{BdryPoisson}
 \norm{\underline{f}(\cdot+iy)-f}_{L^2(\R;\C)}^2=
 \frac1{2\pi}\int_0^\infty(1-e^{-y\xi})^2|\widehat f(\xi)|^2\dd\xi
 \longrightarrow0\quad\text{as }y\to0^+ .
\end{equation}
All boundary values of Poisson integrals of $L^2_+$ functions below are taken in this sense.

\smallskip
For $a\in L^\infty$ the Toeplitz operator $\T_a:L^2_+\to L^2_+$ is given by $\T_a f=\Pi(af)$.
Following~\cite[Subsection~2.4]{SunHZ2026}, for $\eta\ge0$ we denote by
$\mathbf S(\eta)$ the right shift on $L^2_+$ and by $\mathbf S(\eta)^*$ its adjoint,
the left shift. For every $f\in L^2_+$, we have
\[
 \mathbf S(\eta)f=\T_{e^{i\eta x}}f=e^{i\eta x}f,\qquad
 \mathbf S(\eta)^*f=\T_{e^{-i\eta x}}f=\Pi(e^{-i\eta x}f).
\]
In the Fourier variable, for almost every $\xi>0$ we obtain
\[
 \widehat{\mathbf S(\eta)f}(\xi)=\widehat f(\xi-\eta),\qquad
 \widehat{\mathbf S(\eta)^*f}(\xi)=\widehat f(\xi+\eta).
\]
Thus the two Lax--Beurling shift semigroups are strongly continuous semigroups of
contractions. We write $\mathbf S(\eta)^*=e^{-i\eta\G}$, where $-i\G$ is the
infinitesimal generator of the left shift semigroup. More precisely, we have
\[
 \Dom(\G)=\{f\in L^2_+:\widehat f|_{\Rp}\in H^1(\Rp)\},\qquad
 \widehat{\G f}(\xi)=
 \begin{cases}
 i\partial_\xi\widehat f(\xi),&\xi>0,\\
 0,&\xi<0 .
 \end{cases}
\]
We take the derivative on the open half-line before extending it by zero.
The trace $\widehat f(0^+)$ need not vanish.
By~\cite[Proposition~2.61]{SunHZ2026}, we have
\begin{equation}\label{DefG}
 \lim_{\eta\to0^+}\norm{\frac{\mathbf{S}(\eta)^*f-f}{\eta}+i\G f}_{L^2(\R;\C)}=0,
 \qquad f\in\Dom(\G).
\end{equation}
Conversely, if the difference quotient in \eqref{DefG} converges in $L^2_+$,
its Fourier transform converges in distributions on $\Rp$ to
$\partial_\xi\widehat f$. Thus $\widehat f|_{\Rp}\in H^1(\Rp)$ and $f\in\Dom(\G)$.

\smallskip
Write $\Iplus(f)=\widehat f(0^+)$ whenever the Fourier transform admits this right trace.
For $f\in\Dom(\G)$, put $\phi=\widehat f|_{\Rp}$. By Plancherel's identity and integration by parts, we have
\[
 4\pi\operatorname{Im}\ip{\G f}f_{L^2}
 =2\operatorname{Re}\int_0^\infty\phi'(\xi)\overline{\phi(\xi)}\dd\xi
 =-|\phi(0^+)|^2 .
\]
We thus recover the trace identity of~\cite[Lemma~2.64, (2.202) with $s=0$]{SunHZ2026}
and obtain by Cauchy--Schwarz
\begin{equation}\label{GTrace}
 -4\pi\operatorname{Im}\ip{\G f}f_{L^2}=
 |\Iplus(f)|^2\le4\pi\norm{\G f}_{L^2(\R;\C)}\norm f_{L^2(\R;\C)} .
\end{equation}
Thus $\Iplus$ is continuous on $\Dom(\G)$ endowed with the graph norm.
On the other hand, differentiating the zero extension of $\phi$ gives
\[
 i\partial_\xi\widehat f=\widehat{\G f}+i\,\Iplus(f)\delta_0
 \quad\text{in }\Sch'(\R).
\]
Taking the inverse Fourier transform, we recover the identity
$\G f=xf-\frac i{2\pi}\Iplus(f)$ of~\cite[Lemma~2.44]{SunHZ2026}.
Consequently, for $f\in\Dom(\G)$, we have $xf\in L^2$ if and only if
$\Iplus(f)=0$, in which case $\G f=xf$.
For $z\in\C_+$, we use the resolvent formulas of G\'erard~\cite[Section~3]{BOExp2022} and
Killip, Laurens and Vi\c{s}an~\cite[(4.8)--(4.9)]{KillLV2311}. With the normalization
of~\cite[Lemma~6.1, (6.6)]{SunZhao2026}, we have
\begin{equation}\label{Newton}
 \Pz(f)=\frac1{2\pi i}\Iplus\big((\G-z)^{-1}f\big),\qquad
 [(\G-z)^{-1}f](x)=\frac{f(x)-\underline{f}(z)}{x-z},\qquad f\in L^2_+ .
\end{equation}
Indeed, solving $(i\partial_\xi-z)\widehat h=\widehat f$ on $\Rp$, we obtain
\[
 \widehat h(\xi)=i\int_\xi^\infty e^{iz(\eta-\xi)}\widehat f(\eta)\dd\eta,
 \qquad \xi>0 .
\]
By Young's inequality, $\widehat h\in L^2(\Rp)$, and the equation gives
$\widehat h\in H^1(\Rp)$. Since $e^{-iz\xi}\notin L^2(\Rp)$, the solution is unique.
Extending $\widehat h$ by zero to the negative half-line gives $h=(\G-z)^{-1}f$.
Taking the right trace at zero and using \eqref{PoissonFourier}, we find
$\Iplus(h)=2\pi i\Pz(f)$. Substitution in $\G h=xh-i\Iplus(h)/(2\pi)$ gives
the second identity in \eqref{Newton}.

\smallskip
We now prove an estimate for projected Volterra operators which we shall use both to solve
the Jost equations and to recover the solution from its scattering states.
For $a\in L^2$ we define two Volterra operators on $L^2$ by
\begin{equation}\label{TwoK}
 (\K_a^{<}h)(x)=i\overline{a(x)}\int_{-\infty}^x a(y)h(y)\dd y,\qquad
 (\K_a^{>}h)(x)=i\overline{a(x)}\int_x^\infty a(y)h(y)\dd y .
\end{equation}

\begin{lem}\label{HSVolterraLem}
For every $\kappa\in\{<,>\}$ and $a,b\in L^2$, the operators $\K_a^\kappa$ and
$\K_b^\kappa$ in \eqref{TwoK} are Hilbert--Schmidt and satisfy
\begin{equation}\label{HSDiff}
 \begin{aligned}
 \norm{\K_a^\kappa}_{\HS(L^2(\R;\C))}^2
 &=\frac12\norm a_{L^2(\R;\C)}^4,\\
 \norm{\K_a^\kappa-\K_b^\kappa}_{\HS(L^2(\R;\C))}
 &\le\frac1{\sqrt2}\bigl(\norm a_{L^2(\R;\C)}+\norm b_{L^2(\R;\C)}\bigr)\norm{a-b}_{L^2(\R;\C)} .
 \end{aligned}
\end{equation}
The constant $1/\sqrt2$ in the second estimate is optimal for each $\kappa\in\{<,>\}$.
\end{lem}
\begin{proof}
Put $\Omega_<:=\{(x,y)\in\R^2:y<x\}$ and $\Omega_>:=\{(x,y)\in\R^2:y>x\}$.
By \eqref{TwoK}, the kernel of $\K_a^\kappa-\K_b^\kappa$ is $i\ind_{\Omega_\kappa}\Delta_{a,b}$, where
\[
 \Delta_{a,b}(x,y):=\overline{a(x)}a(y)-\overline{b(x)}b(y).
\]
Since $\Delta_{a,b}(y,x)=\overline{\Delta_{a,b}(x,y)}$, the integral of $|\Delta_{a,b}|^2$ is the
same over $\Omega_<$ and $\Omega_>$. As the diagonal has measure zero, we have
\[
 \norm{\K_a^\kappa-\K_b^\kappa}_{\HS(L^2(\R;\C))}^2
 =\iint_{\Omega_\kappa}|\Delta_{a,b}(x,y)|^2\dd x\dd y
 =\frac12\norm{\Delta_{a,b}}_{L^2(\R^2;\C)}^2 .
\]
For $b=0$, Fubini's theorem gives $\norm{\Delta_{a,0}}_{L^2(\R^2;\C)}^2=\norm a_{L^2(\R;\C)}^4$,
which proves the first identity in \eqref{HSDiff}. For general $a,b$, we write
\[
 \Delta_{a,b}(x,y)=\overline{a(x)}(a(y)-b(y))+\overline{a(x)-b(x)}b(y).
\]
The triangle inequality and Fubini's theorem give
\[
 \norm{\Delta_{a,b}}_{L^2(\R^2;\C)}
 \le\norm a_{L^2(\R;\C)}\norm{a-b}_{L^2(\R;\C)}
 +\norm{a-b}_{L^2(\R;\C)}\norm b_{L^2(\R;\C)} .
\]
This proves the second estimate in \eqref{HSDiff}. Taking $a\ne0$ and $b=0$,
we obtain equality by the first identity. Thus the constant $1/\sqrt2$ cannot be decreased.
\end{proof}

\begin{lem}\label{VolterraLem}
Let $\VolP$ be an orthogonal projection on $L^2$, $\varsigma\in\{-1,1\}$ and $\kappa\in\{<,>\}$.
For any $m\in[0,2\pi)$, let $C_m$ be defined by \eqref{deltaMDef}.
If $a\in L^2$ satisfies $\norm a_{L^2(\R;\C)}^2\le m$, then
\begin{equation}\label{VolBound}
 \Id+\varsigma \VolP\K_a^\kappa:\Ran \VolP\longrightarrow\Ran \VolP
 \quad\text{is bijective},\qquad
 \norm{(\Id+\varsigma \VolP\K_a^\kappa)^{-1}}_{\op}\le C_m .
\end{equation}
If $\norm a_{L^2(\R;\C)}^2=2\pi$, $\operatorname{supp}a\subset\R_+$ and $\VolP\in\{\Pi_{\geq 0},\Pi_{<0}\}$,
then $\Id+\varsigma \VolP\K_a^\kappa$ is still bijective on $\Ran \VolP$.
\end{lem}
\begin{proof}
The assertion is immediate if $\VolP=0$. Otherwise, fix $h\in\Ran\VolP$
with $\norm h_{L^2(\R;\C)}=1$. Since $ah\in L^1$, we may set
\[
 c=\int_\R a(y)h(y)\dd y,\qquad
 H_{<}(x)=\int_{-\infty}^x a(y)h(y)\dd y,\qquad
 H_{>}(x)=\int_x^\infty a(y)h(y)\dd y .
\]
For each $\kappa\in\{<,>\}$, we claim that
\begin{equation}\label{RealImagCurve}
 \operatorname{Im}\ip{\K_a^\kappa h}h=\tfrac12|c|^2,\qquad
 |\operatorname{Re}\ip{\K_a^\kappa h}h|
 =\left|\operatorname{Im}\int_\R H_\kappa(x)\overline{H_\kappa'(x)}\dd x\right|.
\end{equation}

\smallskip
We first consider $\kappa={<}$. Since $H_{<}'=ah$ almost everywhere,
$H_{<}(-\infty)=0$ and $H_{<}(+\infty)=c$, formula~\eqref{TwoK} gives
\[
 \ip{\K_a^{<}h}h
 =i\int_\R H_{<}(x)\overline{a(x)h(x)}\dd x
 =i\int_\R H_{<}(x)\overline{H_{<}'(x)}\dd x .
\]
Taking the imaginary and real parts, respectively, we obtain
\[
 \begin{aligned}
 \operatorname{Im}\ip{\K_a^{<}h}h
 &=\operatorname{Re}\int_\R H_{<}(x)\overline{H_{<}'(x)}\dd x
 =\frac12\int_\R\partial_x|H_{<}(x)|^2\dd x\\
 &=\frac12\left(|H_{<}(+\infty)|^2-|H_{<}(-\infty)|^2\right)
 =\frac12|c|^2,\\
 \operatorname{Re}\ip{\K_a^{<}h}h
 &=-\operatorname{Im}\int_\R H_{<}(x)\overline{H_{<}'(x)}\dd x .
 \end{aligned}
\]

\smallskip
For $\kappa={>}$, we use $(\K_a^{<})^*=-\K_a^{>}$, which follows from \eqref{TwoK}.
Thus $\ip{\K_a^{>}h}h=-\overline{\ip{\K_a^{<}h}h}$, so the real part changes sign
and the imaginary part is unchanged. Moreover, since $H_{>}=c-H_{<}$, we have
\[
 \int_\R H_{>}\overline{H_{>}'}\dd x
 =\int_\R H_{<}\overline{H_{<}'}\dd x-|c|^2 .
\]
The two integrals have the same imaginary part, which proves \eqref{RealImagCurve}.

\step{1} Fix $\kappa\in\{<,>\}$. We first estimate the real part of $\ip{\K_a^\kappa h}h$.
To close the curve parametrized by $H_\kappa$, we join $H_\kappa(+\infty)$ to
$H_\kappa(-\infty)$ by the line segment $\gamma_\kappa$ given by
$\gamma_{<}(s)=(1-s)c$ and $\gamma_{>}(s)=sc$, $\forall s\in[0,1]$. We set
\[
 \rho(x):=\int_{-\infty}^x|H_\kappa'(y)|\dd y
 =\int_{-\infty}^x|a(y)h(y)|\dd y,\qquad L:=\rho(+\infty),\qquad \ell:=L+|c|.
\]
Let $Z:[0,\ell]\to\C$ be the arc length parametrization of this closed curve. More precisely, we define $Z$ by
\[
 Z(\rho(x))=H_\kappa(x),\quad \forall x\in\R,\qquad
 Z(L+s|c|)=\gamma_\kappa(s),\quad \forall s\in[0,1].
\]
Indeed, since $|H_\kappa(y)-H_\kappa(x)|\le\rho(y)-\rho(x)$ for any $x<y$, the first
formula defines a $1$-Lipschitz function on $[0,L]$ by continuity, even if $\rho$ is
constant on some intervals. As $\rho$ is continuous and nondecreasing with limits $0$ and $L$,
this change of parameter preserves the length of the first arc. Thus $Z(0)=Z(\ell)$ and
$\int_0^\ell|Z'(r)|\dd r=L+|c|=\ell$. Since $Z$ is $1$-Lipschitz, we have
$|Z'(r)|=1$ for almost every $r\in(0,\ell)$.

Assume that $\ell>0$ and denote by $Z_0:=\frac1\ell\int_0^\ell Z(r)\dd r$ the mean value of $Z$.
The monotone change of variables $r=\rho(x)$ is valid since $\rho$ is absolutely continuous
and $H_\kappa'=0$ almost everywhere on $\{\rho'=0\}$. Since
$\gamma_\kappa\overline{\gamma_\kappa'}$ is real-valued and
$\int_0^\ell Z'(r)\dd r=Z(\ell)-Z(0)=0$, we obtain
\[
 \operatorname{Im}\int_\R H_\kappa\overline{H_\kappa'}\dd x
 =\operatorname{Im}\int_0^\ell Z\overline{Z'}\dd r
 =\operatorname{Im}\int_0^\ell (Z-Z_0)\overline{Z'}\dd r .
\]
By formula \eqref{RealImagCurve}, the Cauchy--Schwarz inequality and the periodic Wirtinger
inequality applied to $Z-Z_0$, we have
\[
 |\operatorname{Re}\ip{\K_a^\kappa h}h|
 \le\norm{Z-Z_0}_{L^2((0,\ell);\C)}\norm{Z'}_{L^2((0,\ell);\C)}
 \le\frac{\ell}{2\pi}\norm{Z'}_{L^2((0,\ell);\C)}^2
 =\frac{\ell^2}{2\pi}.
\]
Here the factor $\ell/(2\pi)$ follows from the Fourier series of $Z-Z_0$, whose constant term
vanishes. Since $L\le\norm a_{L^2(\R;\C)}\norm{\ind_{\{a\ne0\}}h}_{L^2(\R;\C)}$, we deduce that
\begin{equation}\label{CurveRealBound}
 |\operatorname{Re}\ip{\K_a^\kappa h}h|
 \le\frac1{2\pi}\left(\norm a_{L^2(\R;\C)}\norm{\ind_{\{a\ne0\}}h}_{L^2(\R;\C)}+|c|\right)^2 .
\end{equation}
Formula \eqref{CurveRealBound} is immediate if $\ell=0$.
We retain the restriction of $h$ to $\{a\ne0\}$ because equality at mass $2\pi$ in
Step~{\romannumeral 3} will force $h$ to vanish almost everywhere on $\{a=0\}$.

\step{2} Put $d:=\norm{h+\varsigma \VolP\K_a^\kappa h}_{L^2(\R;\C)}$.
Since $\VolP^*h=h$, we have
$\ip{h+\varsigma \VolP\K_a^\kappa h}h=1+\varsigma\ip{\K_a^\kappa h}h$.
For $\norm a_{L^2(\R;\C)}^2\le m<2\pi$, taking the imaginary and real parts, respectively,
and using formulas \eqref{RealImagCurve} and \eqref{CurveRealBound}, we obtain
\[
 |c|^2\le2d,\qquad
 1\le d+\frac{(\sqrt m+\sqrt{2d})^2}{2\pi}.
\]
Hence $d\ge d_m$ by \eqref{deltaMDef}. Since $\K_a^\kappa$ is compact by
Lemma~\ref{HSVolterraLem}, the Fredholm alternative gives \eqref{VolBound}.

\step{3} Suppose $\norm a_{L^2(\R;\C)}^2=2\pi$ and $\operatorname{supp}a\subset\R_+$.
If $d=0$, then \eqref{RealImagCurve} gives $c=0$, and \eqref{CurveRealBound} yields
\[
 1=|\operatorname{Re}\ip{\K_a^\kappa h}h|
 \le\norm{\ind_{\{a\ne0\}}h}_{L^2(\R;\C)}^2\le\norm h_{L^2(\R;\C)}^2=1 .
\]
Thus $h$ vanishes almost everywhere on $\{a=0\}$, in particular on $(-\infty,0)$.
If $\VolP=\Pi_{\geq 0}$, then $h\in L^2_+$. If $\VolP=\Pi_{<0}$, then $\bar h\in L^2_+$.
In either case the boundary uniqueness theorem for Hardy functions gives $h=0$,
contrary to the normalization. The Fredholm alternative again gives bijectivity.
\end{proof}

When $a,h\in L^2_+$, Plancherel's identity gives $c=\ip h{\bar a}_{L^2}=0$.
Thus $H_{<}=\tfrac12(H_{<}-H_{>})$ is the symmetric primitive of $ah$
in~\cite[(2.8)]{KMV2026}. In this case one may compare \eqref{CurveRealBound}
with~\cite[(3.14)]{KMV2026}.

\smallskip
At mass $2\pi$, the support condition in Lemma~\ref{VolterraLem} concerns $a$ itself.
It holds in Lemma~\ref{EndpointInverse} for the zero extension of the spectral datum
multiplied by a phase. In the Jost equations~\eqref{JostFred}, the condition
$q\in L^2_+$ only gives information on the support of $\widehat q$.
For $M(q)=2\pi$, Lemma~\ref{JostKernel} gives invertibility for each $\lambda\ge0$
when $\Lax_q$ has no eigenvalues.
In Step~{\romannumeral 4} of the proof of Theorem~\ref{MainThmCritical} we bound the inverses
uniformly in $\lambda\ge0$ for each fixed such $q$.

\smallskip
We next show that the bound $C_m$ in \eqref{VolBound} is asymptotically
optimal as $m\to2\pi^-$ among bounds uniform in $\VolP$, $\varsigma$ and $\kappa$.
Let $E=(0,1)$. For $k>0$ close to $2\pi$, put
\[
 m=m(k):=\frac{k^2}{k-\sin k},\qquad
 a_k=\sqrt m\,\ind_E,\qquad h_k(x)=e^{ikx}\ind_E(x),
\]
and let $\VolP_k$ be the orthogonal projection onto $\C h_k$.
By \eqref{TwoK}, we have
\[
 \K_{a_k}^{<}h_k=\frac{m}{k}(h_k-\ind_E),\qquad
 \ip{\K_{a_k}^{<}h_k}{h_k}_{L^2}
 =\frac{m}{k^2}\bigl(k-\sin k+i(1-\cos k)\bigr).
\]
For $k=2\pi$, we obtain $(\Id-\VolP_k\K_{a_k}^{<})h_k=0$ even though
$\operatorname{supp}a_k\subset\R_+$. Since $m(2\pi)=2\pi$ and $m'(2\pi)=2$,
the map $k\mapsto m(k)$ takes a left neighborhood of $2\pi$ bijectively onto
a left neighborhood of $2\pi$. For $k$ in this interval with $k<2\pi$, the
preceding scalar product has real part one. Thus, on $\C h_k$, we have
\[
 \norm{(\Id-\VolP_k\K_{a_k}^{<})^{-1}}_{\op}
 =\frac{k-\sin k}{1-\cos k}
 \sim\frac{16\pi}{(2\pi-m)^2}\sim C_m,\qquad k\to2\pi^- .
\]
Indeed, $2\pi-m\sim2(2\pi-k)$, and \eqref{deltaMDef} gives
$2\pi-m=2(\pi+1)d_m+2\sqrt{2md_m}$.
This example determines neither the optimal bound for the Hardy projections nor
the optimal Lipschitz constant in \eqref{BilipStates}.

\begin{rem}\label{AveragedVol}
The Volterra kernels in \eqref{SpectralFred} and \eqref{ReducedCoercive} contain a
factor of the form $e^{-\tau|x-y|}$, $\tau>0$. This factor is the average of
$e^{i\eta(x-y)}$ with respect to the Cauchy distribution of scale $\tau$.
We show that the bound \eqref{VolBound} holds with the same constant $C_m$ for
either direction of integration and any probability measure.
Let $\VolP$, $\varsigma$ and $\kappa$ be as in Lemma~\ref{VolterraLem}, and let $\mu$ be a
Borel probability measure on $\R$. If $\norm a_{L^2(\R;\C)}^2\le m<2\pi$, then the operator
\[
 \Id+\varsigma \VolP\int_\R\K_{e^{-i\eta\cdot}a}^\kappa\dd\mu(\eta)
 \colon\Ran \VolP\longrightarrow\Ran \VolP
\]
is bijective and the norm of its inverse is bounded by $C_m$ defined in \eqref{deltaMDef}.
Indeed, $\eta\mapsto e^{-i\eta\cdot}a$ is continuous in $L^2$. By \eqref{HSDiff},
the integrand is continuous in Hilbert--Schmidt norm and its norm is at most
$m/\sqrt2$. Its Bochner integral is therefore Hilbert--Schmidt, hence compact.
For $h\in\Ran \VolP$ with $\norm h_{L^2(\R;\C)}=1$, set $c_\eta=\int_\R e^{-i\eta x}a(x)h(x)\dd x$.
Denoting by $d$ the $L^2$ norm of the image of $h$ under the above operator, we obtain
$\int_\R|c_\eta|^2\dd\mu(\eta)\le2d$ from the imaginary part in \eqref{RealImagCurve}.
By the triangle inequality in $L^2(\mu)$, the average of $(\sqrt m+|c_\eta|)^2$
is at most $(\sqrt m+\sqrt{2d})^2$. By \eqref{CurveRealBound} we conclude as in
Step~{\romannumeral 2} of the proof of Lemma~\ref{VolterraLem}.
\end{rem}

We conclude this section by proving the estimate used in Definition~\ref{WeakSolution}
to interpret the nonlinearity in \eqref{CMdNLSfocu} for every $u\in L^2_+$. At a fixed output frequency $\xi>0$, only frequencies
between $0$ and $\xi$ of $\partial_x(|u|^2)$ contribute to the Fourier transform of
$u\Pi\partial_x(|u|^2)$.

\begin{lem}\label{HardyTrilinear}
For $f,g,h\in\Sch_{\ge0}$, put $\mathcal N(f,g,h)=2f\Pi\partial_x(g\bar h)$.
This mapping extends uniquely by continuity to $(L^2_+)^3$ with values in $H^{-2}_+$. Its extension satisfies
\begin{equation}\label{HardyTrilinearEstimate}
 \norm{\mathcal N(f,g,h)}_{H^{-2}}\le
 \frac4{3\pi}\norm f_{L^2(\R;\C)}\norm g_{L^2(\R;\C)}\norm h_{L^2(\R;\C)} .
\end{equation}
\end{lem}
\begin{proof}
Write $a=\F_0 f$, $b=\F_0 g$ and $c=\F_0 h$. For $f,g,h\in\Sch_{\ge0}$,
the Fourier transform of $\mathcal N(f,g,h)$ vanishes on $(-\infty,0)$. For $\xi>0$,
Fourier convolution gives
\[
 \F_0\bigl(\mathcal N(f,g,h)\bigr)(\xi)
 =\frac i\pi\int_0^\xi\eta\,a(\xi-\eta)
       \int_0^\infty b(r+\eta)\overline{c(r)}\dd r\dd\eta .
\]
By Cauchy--Schwarz in $r$, the modulus of the inner integral is at most
$\norm g_{L^2(\R;\C)}\norm h_{L^2(\R;\C)}$. Setting $\eta=s\xi$ and using
$\xi^2/(1+\xi^2)\le1$, we obtain by Minkowski's inequality
\[
 \norm{\mathcal N(f,g,h)}_{H^{-2}}
 \le\frac{\norm g_{L^2(\R;\C)}\norm h_{L^2(\R;\C)}}{\pi}
       \int_0^1s\,\norm{a((1-s)\cdot)}_{L^2(\Rp;\C)}\dd s .
\]
Since $\int_0^1s(1-s)^{-1/2}\dd s=4/3$, this proves \eqref{HardyTrilinearEstimate}.
The conclusion follows by density of $\Sch_{\ge0}$ in $L^2_+$.
\end{proof}

\section{The Direct Transform and the Reconstruction of the Solution}\label{SectSpectral}

\subsection{The Jost Solutions and the Distorted Fourier Transforms}\label{SubJost}
We first give an explicit constant in the $L^\infty$ estimate used in the proof
of~\cite[Lemma~2.1]{KillLV2311}.

\begin{lem}\label{LemProdGeneralH1}
For every $q\in L^2_+$ and $f\in H^1_+$, we have
\begin{equation}\label{ProdGeneralH1}
 \norm{\Pi(\bar q f)}_{L^\infty(\R;\C)}\le
 \frac1{2\pi}\int_0^\infty|(\F_0 q)(r)|\int_r^\infty|(\F_0 f)(\eta)|\dd\eta\dd r
 \le\frac1\pi\norm q_{L^2(\R;\C)}\norm{Df}_{L^2(\R;\C)} .
\end{equation}
\end{lem}
\begin{proof}
Put $a=\F_0 q$, $b=\F_0 f$ and $B_b(r)=\int_r^\infty |b(\eta)|\dd\eta$ for $r>0$.
By Cauchy--Schwarz in $r$,
$\int_0^\infty |a(r)|B_b(r)\dd r\le\norm q_{L^2(\R;\C)}\norm{B_b}_{L^2(\Rp;\C)}$.
We next apply Cauchy--Schwarz in $\eta$ to the factors $\eta^{-3/4}$ and $\eta^{3/4}|b(\eta)|$.
Since $\int_r^\infty\eta^{-3/2}\dd\eta=2/\sqrt r$, Fubini--Tonelli on $0<r<\eta$ gives the dual Hardy inequality
\[
 \begin{aligned}
 \int_0^\infty B_b(r)^2\dd r
 &\le\int_0^\infty\frac{2}{\sqrt r}\int_r^\infty\eta^{3/2}|b(\eta)|^2\dd\eta\dd r\\
 &=\int_0^\infty\eta^{3/2}|b(\eta)|^2\left(\int_0^\eta\frac{2}{\sqrt r}\dd r\right)\dd\eta
 =4\norm{Df}_{L^2(\R;\C)}^2 .
 \end{aligned}
\]
Here the last equality follows from Plancherel's identity. This proves the second inequality
in \eqref{ProdGeneralH1}. Since $\Pi$ retains the frequencies $\eta-r\ge0$, the convolution
formula and Fourier inversion give
\[
 \Pi(\bar q f)(x)=\frac1{2\pi}\int_0^\infty\overline{a(r)}
 \int_r^\infty e^{ix(\eta-r)}b(\eta)\dd\eta\dd r .
\]
Taking absolute values in this absolutely convergent integral gives the first inequality.
\end{proof}

Fix $q\in L^2_+$. By~\cite[Proposition~2.2]{KillLV2311}, the operator $\Lax_q$ in
\eqref{LaxGen} is self-adjoint on $L^2_+$ with domain $H^1_+$. For
$q\in L^\infty\cap L^2_+$ it coincides with $D-\T_q\T_{\bar q}$.
For $p,q\in L^2_+$ and $f\in H^1_+$, we write
$(\Lax_p-\Lax_q)f=(q-p)\Pi(\bar q f)+p\Pi((\bar q-\bar p)f)$.
Applying \eqref{ProdGeneralH1} to both terms, we obtain
\begin{equation*}\tag{\theequation a}\label{LaxDiffEstimate}
 \norm{(\Lax_p-\Lax_q)f}_{L^2(\R;\C)}
 \le\frac{\norm p_{L^2(\R;\C)}+\norm q_{L^2(\R;\C)}}{\pi}
 \norm{p-q}_{L^2(\R;\C)}\norm{Df}_{L^2(\R;\C)} .
\end{equation*}

\smallskip
For any eigenvector $\varphi$ of $\Lax_q$ we have
\begin{equation}\label{EigenMass}
 |\ip{\varphi}q_{L^2}|^2=2\pi\norm{\varphi}_{L^2(\R;\C)}^2 .
\end{equation}
See G\'erard and Lenzmann~\cite[Proposition~5.1, (5.1), and Appendix~A]{GerLenz22CPAM}
and Frank and Read~\cite[Lemma~3.3, (3.6)]{FrankRead2025}.
To see this, put $a=\bar q\varphi\in L^1\cap L^2$. For $\eta>0$ the right shift
$\mathbf S(\eta)$ preserves $H^1_+$. By self-adjointness of $\Lax_q$, we have
\[
 0=\ip{[\Lax_q,\mathbf S(\eta)]\varphi}{\varphi}_{L^2}
 =\eta\ip{\mathbf S(\eta)\varphi}{\varphi}_{L^2}
 -\frac1{2\pi}\int_0^\eta\widehat a(\xi-\eta)\overline{\widehat a(\xi)}\dd\xi .
\]
Here $\Pi(e^{i\eta x}a)-e^{i\eta x}\Pi a$ has Fourier transform
$\ind_{[0,\eta)}(\xi)\widehat a(\xi-\eta)$. Dividing by $\eta$ and letting $\eta\to0^+$,
we obtain \eqref{EigenMass} by continuity of $\widehat a$ at zero.
In particular, every eigenspace is one-dimensional, since it contains no nonzero vector
orthogonal to $q$. By Bessel's inequality the number $N_{\pp}$ of eigenvalues is at most
$M(q)/(2\pi)$, and the projection of $q$ onto the orthogonal complement of the
eigenvectors has mass $M(q)-2\pi N_{\pp}$.

\smallskip
Write $e_\lambda(x)=e^{i\lambda x}$ for $\lambda\in\R$ and fix $\sigma\in\{-1,1\}$.
For $\lambda>0$, let $\Psi_\lambda^{-\sigma}$ be a bounded solution of \eqref{JostInIntro}
and put $h^{-\sigma}_{q,\lambda}=\Pi(\bar q\Psi_\lambda^{-\sigma})$.
Since $\partial_x(e_{-\lambda}\Psi_\lambda^{-\sigma})
=i e_{-\lambda}q h^{-\sigma}_{q,\lambda}\in L^1$, we may integrate from the prescribed end
of the line. Multiplying the resulting identity by $\bar q$ and applying $\Pi$, we obtain
\begin{align}
 \Psi_\lambda^{-\sigma}(x)&=e_\lambda(x)+i\lim_{\sigma a\to+\infty}\int_a^x
 e^{i\lambda(x-y)}q(y)h^{-\sigma}_{q,\lambda}(y)\dd y,\label{JostIntegral}\\
 (\Id-\Pi\K_{e_{-\lambda}q}^{<})h^+_{q,\lambda}
 &=\Pi(\bar q e_\lambda),\qquad
 (\Id+\Pi\K_{e_{-\lambda}q}^{>})h^-_{q,\lambda}
 =\Pi(\bar q e_\lambda).\label{JostFred}
\end{align}
Conversely, any solution in $L^2_+$ of either equation in \eqref{JostFred} gives
by \eqref{JostIntegral} a bounded solution of \eqref{JostInIntro}.
For $p\in L^2_+$, $\lambda\in\R$ and $\kappa\in\{<,>\}$, define on $L^2(\R;\C)$
\[
 \mathsf{B}_\lambda^\kappa(p):=\Id+\varsigma_\kappa\Pi\K_{e_{-\lambda}p}^\kappa,\qquad
 \varsigma_{<}=-1,\qquad \varsigma_{>}=1 .
\]
We shall also need the following criterion at $\lambda=0$ in the proof of Theorem~\ref{MainThmCritical}.
We give the argument based on the tail estimate of Frank and
Read~\cite[Theorem~3.1 and Corollary~4.3]{FrankRead2025}.

\begin{lem}\label{JostKernel}
For every $\lambda\in\R$ and either choice of $\kappa$, the restriction of
$\mathsf{B}_\lambda^\kappa(q)$ to $L^2_+$ is invertible if and only if $\lambda$ is not an eigenvalue of $\Lax_q$.
\end{lem}
\begin{proof}
By Lemma~\ref{HSVolterraLem} and the Fredholm alternative it suffices to determine
when the kernel is nontrivial. Let $0\ne h\in L^2_+$ satisfy $\mathsf{B}_\lambda^\kappa(q)h=0$.
Taking the imaginary part of the scalar product with $h$ and using \eqref{RealImagCurve},
we obtain $\int_\R e_{-\lambda}qh\dd x=0$. Hence we may put
\[
 \psi(x)=i e_\lambda(x)\int_{-\infty}^x e_{-\lambda}(y)q(y)h(y)\dd y
 =-i e_\lambda(x)\int_x^\infty e_{-\lambda}(y)q(y)h(y)\dd y .
\]
Then $h=\Pi(\bar q\psi)$, $(D-\lambda)\psi=qh$ and $\psi$ tends to zero at both ends.

\smallskip
We first prove that $\psi\in L^2$. For $R>0$ put
\[
 H_q(R)=\int_{|x|>R}|q(x)h(x)|\dd x,\qquad
 \eta_q(R)=\norm{\ind_{\{|x|>R\}}q}_{L^2(\R;\C)},\qquad
 A_q(R)=\int_{|x|>R}\frac{|q(x)|}{|x|}\dd x .
\]
We have $|\psi(x)|\le H_q(|x|)$ for $x\ne0$. In $\Pi(\bar q\psi)$ we split the product
at $|y|=R/2$. The projection of the outer part has $L^2$ norm at most $\eta_q(R/2)H_q(R/2)$.
For $|x|>R$, the kernel of the Hilbert transform gives
\[
 \left|\Pi\bigl(\ind_{\{|y|<R/2\}}\bar q\psi\bigr)(x)\right|
 \le\frac1{\pi|x|}\int_{|y|<R/2}|q(y)\psi(y)|\dd y .
\]
Multiplying by $|q(x)|$ and integrating over $|x|>R$, we deduce that
\[
 H_q(R)\le \eta_q(R/2)^2 H_q(R/2)+\frac{\norm q_{L^2(\R;\C)}}{\pi}
 A_q(R)\norm{\ind_{\{|x|<R/2\}}\psi}_{L^2(\R;\C)} .
\]
Writing $A_q(R)=\int_1^\infty (|q(Rs)|+|q(-Rs)|)\dd s/s$ and using Minkowski's
inequality, we obtain $\norm{A_q}_{L^2(0,\infty)}\le2\sqrt2\,\norm q_{L^2(\R;\C)}$.
For $0<L<+\infty$ put $T_q(L)=\norm{H_q}_{L^2(0,L)}$. Since $qh\in L^1$, we have $T_q(L)<+\infty$.
For $0<R_0<R<L$, the pointwise bound on $\psi$ gives
\[
 \norm{\ind_{\{|x|<R/2\}}\psi}_{L^2(\R;\C)}
 \le\sqrt2\,T_q(R/2)\le\sqrt2\,T_q(L).
\]
Since $\norm{H_q(\cdot/2)}_{L^2(R_0,L)}\le\sqrt2\,T_q(L)$, taking the $L^2$ norm
in $R$ over $(R_0,L)$ in the estimate for $H_q(R)$ yields
\[
 T_q(L)\le T_q(R_0)+\sqrt2\left(\eta_q(R_0/2)^2+
 \frac{\norm q_{L^2(\R;\C)}}{\pi}\norm{A_q}_{L^2(R_0,\infty)}\right)T_q(L).
\]
We first choose $R_0$ large enough, independently of $L$, to absorb the last term.
Letting $L\to+\infty$, we conclude that $H_q\in L^2(0,\infty)$ and hence $\psi\in L^2$.

\smallskip
We shall use the following observation several times. For $f,g\in L^2_+$,
we have $fg\in L^1$ and $\widehat{fg}(\xi)=0$ for every $\xi\le0$.
Indeed, approximating both factors in $L^2_+$ by functions in $\Sch_{\ge0}$,
we obtain convergence of the products in $L^1$ and thus uniform convergence
of their Fourier transforms. The convolution formula gives the assertion for
$\xi<0$, and continuity gives it at zero. Applying this observation to $qh$, we see that
$(\xi-\lambda)\widehat\psi=\widehat{qh}$ implies $\psi\in L^2_+$, since an $L^2$
function supported at a single point is zero.
For $f\in\Sch_{\ge0}$, we have
\[
 \ip{\psi}{Df}_{L^2}-\lambda\ip{\psi}{f}_{L^2}
 =\int_\R qh\bar f\dd x=\ip{h}{\Pi(\bar q f)}_{L^2}
 =\ip{\psi}{q\Pi(\bar q f)}_{L^2}.
\]
By \eqref{LaxDiffEstimate} with $p=0$ and density in $H^1_+$, $\Sch_{\ge0}$ is a core
for $\Lax_q$. Hence $\ip{\psi}{(\Lax_q-\lambda)f}_{L^2}=0$ for every
$f\in\Dom(\Lax_q)$. It follows that $\psi\in\Dom(\Lax_q^*)$ and
$\Lax_q^*\psi=\lambda\psi$. Since $\Lax_q$ is self-adjoint and $\psi\ne0$
by the assumption $h\ne0$, we conclude that $\psi$ is an eigenvector of $\Lax_q$.

\smallskip
Conversely, if $\psi$ is an eigenvector at $\lambda$, then $h=\Pi(\bar q\psi)\ne0$
since $D$ has no eigenvalues. As $\psi\in H^1_+$ vanishes at both ends, integration
of $(D-\lambda)\psi=qh$ gives both formulas for $\psi$ above. Hence $h$ lies in the
kernels of both operators.
\end{proof}

For the rest of this subsection suppose $\sigma_{\pp}(\Lax_q)=\varnothing$.
By Lemma~\ref{JostKernel}, formulas \eqref{JostFred} and \eqref{JostIntegral} give
the unique bounded Jost solutions $\Psi_\lambda^{-\sigma}$ for $\lambda>0$.
They coincide with $m_e(\cdot,\lambda-i\sigma0)$ in the notation of
Frank and Read~\cite[Lemmas~4.5--4.6]{FrankRead2025}.
By \eqref{HSDiff} the inverses on $L^2_+$ depend continuously on $\lambda$ in operator norm.
Since $\Pi(\bar q e_\lambda)$ is continuous in $L^2$ as a function of $\lambda$,
so is $h^{-\sigma}_{q,\lambda}$. Thus $e_{-\lambda}qh^{-\sigma}_{q,\lambda}$ depends
continuously on $\lambda$ in $L^1$ and $e_{-\lambda}\Psi_\lambda^{-\sigma}$ in $L^\infty$.

\smallskip
The limit of $e_{-\lambda}\Psi_\lambda^+$ at $+\infty$ gives the transmission
coefficient of~\cite[(4.7)--(4.9)]{FrankRead2025}. We have
\begin{equation}\label{JostJump}
 \Gamma_q(\lambda):=1+i\int_\R e^{-i\lambda x}q(x)h^+_{q,\lambda}(x)\dd x,\qquad
 |\Gamma_q(\lambda)|=1,\quad \Psi_\lambda^+=\Gamma_q(\lambda)\Psi_\lambda^- .
\end{equation}
Indeed, integrating the derivative of $|\Psi_\lambda^+|^2$ yields
$|\Gamma_q(\lambda)|^2-1=2\operatorname{Re}(i\norm{h^+_{q,\lambda}}_{L^2(\R;\C)}^2)=0$.
Uniqueness at $+\infty$ then gives the last identity.

\smallskip
Recall the distorted Fourier transforms $\F_q^{-\sigma}$ defined in \eqref{DistFDef}.
For $q=0$ both coincide with $\F_0$ on $L^1\cap L^2_+$. To prove unitarity, we first compute
the jump of the resolvent in scalar products, following Frank and
Read~\cite[Lemmas~4.4 and~5.4]{FrankRead2025}.

\begin{lem}\label{ResolventJump}
Suppose that $\sigma_{\pp}(\Lax_q)=\varnothing$. Let $f\in L^1\cap L^2_+$,
$\lambda\in\R$ and $z=\lambda-i\sigma\varepsilon$ with
$\varepsilon>0$. As $\varepsilon\downarrow0$, the function $r_z=(\Lax_q-z)^{-1}f$
converges pointwise and in pairings with $L^1\cap L^2_+$ functions to the unique
bounded solution $\mathsf{M}_{q,\lambda}^{-\sigma}[f]$ of
\[
 (D-\lambda)\mathsf{M}=f+q\Pi(\bar q \mathsf{M}),\qquad \lim_{\sigma x\to+\infty}\mathsf{M}(x)=0 .
\]
On each compact interval of $\lambda$, the $L^\infty$ norms of $r_z$ are uniformly
bounded for all sufficiently small $\varepsilon>0$. Moreover, we have
\begin{equation}\label{GeneralJump}
 \mathsf{M}_{q,\lambda}^+[f]-\mathsf{M}_{q,\lambda}^-[f]
 =\begin{cases}
 i\sqrt{2\pi}\,(\F_q^-f)(\lambda)\Psi_\lambda^- ,&\lambda>0,\\
 0,&\lambda\le0 .
 \end{cases}
\end{equation}
When $q\in L^1$, we write $\mathsf{M}_{q,\lambda}^{\pm}=\mathsf{M}_{q,\lambda}^{\pm}[q]$.
\end{lem}
\begin{proof}
Put $k_z=\Pi(\bar q r_z)$. Since $r_z\in H^1_+$, we have $qk_z\in L^1\cap L^2_+$
by \eqref{ProdGeneralH1}. Applying the free resolvent to $f+qk_z$, we obtain
\[
 r_z(x)=i\int_{\sigma\infty}^x e^{iz(x-y)}(f+qk_z)(y)\dd y,
 \qquad \norm{r_z}_{L^\infty(\R;\C)}
 \le\norm f_{L^1(\R;\C)}+\norm q_{L^2(\R;\C)}\norm{k_z}_{L^2(\R;\C)} .
\]
Multiplication by $\bar q$ followed by $\Pi$ gives an equation for $k_z$.
For $\sigma=1$ (lower half-plane) the operator on the left is obtained from
$\mathsf{B}_\lambda^>(q)$, and for $\sigma=-1$ (upper half-plane) from
$\mathsf{B}_\lambda^<(q)$, by multiplying the Volterra kernel by
$e^{-\varepsilon|x-y|}$.
By dominated convergence the kernels converge in $L^2(\R^2;\C)$, uniformly in $\lambda$.
By Lemma~\ref{JostKernel} and continuity of inversion, the inverses are uniformly bounded
on each compact $\lambda$-interval $J$ for sufficiently small $\varepsilon>0$.
For the right-hand side, before applying $\Pi$, we have
\[
 \left|i\overline{q(x)}\int_{\sigma\infty}^x e^{iz(x-y)}f(y)\dd y\right|
 \le |q(x)|\,\norm f_{L^1(\R;\C)} .
\]
For each fixed $\lambda$, the expression inside the absolute value converges
pointwise almost everywhere, hence also in $L^2$ by dominated convergence.
Consequently, $k_z$ converges in $L^2$ to a limit $k^{-\sigma}$ and
$\norm{k_z}_{L^2(\R;\C)}\le C_{q,J}\norm f_{L^1(\R;\C)}$ for $\lambda\in J$.

\smallskip
Since $qk_z\to qk^{-\sigma}$ in $L^1$, the integral formula for $r_z$ gives a
pointwise limit $\mathsf{M}_f^{-\sigma}$ with the stated boundary condition.
The uniform bound gives convergence in the indicated pairings and
$\bar q r_z\to\bar q\mathsf{M}_f^{-\sigma}$ in $L^2$. Thus
$k^{-\sigma}=\Pi(\bar q\mathsf{M}_f^{-\sigma})$ and $\mathsf{M}_f^{-\sigma}$ solves
the equation in distributions. Uniqueness follows by applying Lemma~\ref{JostKernel}
to the difference of two solutions. Hence $\mathsf{M}_f^{-\sigma}=\mathsf{M}_{q,\lambda}^{-\sigma}[f]$.

\smallskip
Since $f\in L^1\cap L^2_+$, its continuous Fourier transform vanishes on
$(-\infty,0]$. By the observation in the proof of Lemma~\ref{JostKernel},
the same holds for $qk^+$. For $\lambda\le0$ we therefore have
$\widehat{f+qk^+}(\lambda)=0$, so we may integrate from either end in the
formula for $\mathsf{M}_f^+$. Thus $\mathsf{M}_f^+$ also tends to zero at $+\infty$,
and uniqueness at that end gives $\mathsf{M}_f^+=\mathsf{M}_f^-$.

\smallskip
For $\lambda>0$, let $c$ be the limit of $e_{-\lambda}\mathsf{M}_f^+$ at $+\infty$.
By uniqueness at that end, $\mathsf{M}_f^+-\mathsf{M}_f^-=c\Psi_\lambda^-$.
Writing $h=h^-_{q,\lambda}$, we integrate the derivative
of $\mathsf{M}_f^+\overline{\Psi_\lambda^-}$ to get
\[
 -ic=-i\int_\R\partial_x(\mathsf{M}_f^+\overline{\Psi_\lambda^-})\dd x
 =\int_\R(f\overline{\Psi_\lambda^-}+qk^+\overline{\Psi_\lambda^-}-\bar q \mathsf{M}_f^+\bar h)\dd x
 =\int_\R f\overline{\Psi_\lambda^-}\dd x .
\]
Indeed, the last two products in the middle integral have the same integral
$\ip{k^+}{h}_{L^2}$ by orthogonality of $\Pi$. This proves \eqref{GeneralJump}.
\end{proof}

We now establish the spectral representation of Frank and
Read~\cite[Corollary~5.2 and Theorem~5.3]{FrankRead2025} in the absence of eigenvalues.
Let $\mathbf M_\lambda$ denote multiplication by $\lambda$ on $L^2(\Rp)$, with domain
$\{g\in L^2(\Rp):\lambda g\in L^2(\Rp)\}$.

\begin{prop}\label{UnitaryJost}
If $\sigma_{\pp}(\Lax_q)=\varnothing$, both transforms in \eqref{DistFDef}
extend to unitary maps from $L^2_+$ onto $L^2(\Rp)$. They satisfy
$\F_q^+=\overline{\Gamma_q}\F_q^-$ and
\begin{equation}\label{DistDiag}
 \begin{gathered}
 \F_q^{-\sigma}(H^1_+)=\Dom \mathbf M_\lambda,\qquad
 \F_q^{-\sigma}\Lax_q f=\mathbf M_\lambda\F_q^{-\sigma}f,\quad \forall f\in H^1_+,\\
 w_-(q):=\F_q^+q,\qquad w_+(q):=\F_q^-q,\qquad w_+(q)=\Gamma_q w_-(q).
 \end{gathered}
\end{equation}
\end{prop}
\begin{proof}
Put $\Phi=\F_q^-$ and $\VolP_J=\ind_J(\Lax_q)$ for a bounded interval $J\subset\R$.
The endpoints of $J$ carry no spectral mass. For $f\in L^1\cap L^2_+$,
Stone's formula and Lemma~\ref{ResolventJump} give
\[
 \ip{\VolP_J f}{f}_{L^2}
 =\lim_{\varepsilon\downarrow0}\int_J
 \frac{\ip{r_{\lambda+i\varepsilon}-r_{\lambda-i\varepsilon}}{f}_{L^2}}{2\pi i}\dd\lambda
 =\int_{J\cap\Rp}|(\Phi f)(\lambda)|^2\dd\lambda .
\]
Indeed, for all sufficiently small $\varepsilon>0$, the proof of
Lemma~\ref{ResolventJump} gives
$|\ip{r_{\lambda\pm i\varepsilon}}{f}_{L^2}|\le C_{q,J}\norm f_{L^1(\R;\C)}^2$
uniformly for $\lambda\in J$, which justifies the use of dominated convergence.
Letting $J$ increase to $\R$ and using density, we obtain an isometry $\Phi$
on $L^2_+$. By polarization $\Phi^*\ind_J\Phi=\VolP_J$. Expanding the squared norm
of $\Phi \VolP_J f-\ind_J\Phi f$ now gives $\Phi \VolP_J=\ind_J\Phi$.

\smallskip
It remains to prove that $\Phi$ is onto. Let $b\perp\Ran\Phi$ in $L^2(\Rp)$.
Choose $f\in\Sch_{\ge0}$ with $\widehat f(\xi)=e^{-\xi-1/\xi}$ for $\xi>0$ and
put $f_n(x)=f(x-n)$ for $n\ge1$. Since $\ind_J\Phi f_n=\Phi \VolP_J f_n$,
the integral of $(\Phi f_n)\bar b$ over every interval $J\subset\Rp$ vanishes.
Taking intervals with rational endpoints and applying the Lebesgue differentiation theorem,
we get $(\Phi f_n)(\lambda)\overline{b(\lambda)}=0$ for all $n$ on a common set of full measure.
For every $\lambda>0$, the normalization of $\Psi_\lambda^-$ at $+\infty$ and
dominated convergence give
\[
 e^{in\lambda}(\Phi f_n)(\lambda)
 =\frac1{\sqrt{2\pi}}\int_\R f(x)e^{in\lambda}\overline{\Psi_\lambda^-(x+n)}\dd x
 \longrightarrow \frac{\widehat f(\lambda)}{\sqrt{2\pi}}\ne0 .
\]
Hence $b=0$. The range of the isometry is closed, so $\Phi$ is unitary.
The spectral theorem gives the first line of \eqref{DistDiag} for $\Phi$.
By \eqref{JostJump}, $\F_q^+=\overline{\Gamma_q}\Phi$, and the unimodular multiplier
$\overline{\Gamma_q}$ commutes with $\mathbf M_\lambda$. This proves the proposition.
\end{proof}

In particular, the second line of \eqref{DistDiag} makes sense for every $q\in L^2_+$
with no Lax eigenvalues. To evaluate the right-hand side of \eqref{JostToStatesIntro},
take $f_n\in L^1\cap L^2_+$ tending to $u_0$ in $L^2_+$. By unitarity, we have
\[
 \int_\R f_n(x)\overline{\Psi_\lambda^{-\sigma}(x;u_0)}\dd x
 \longrightarrow \sqrt{2\pi}\,w_\sigma(u_0)(\lambda)
 \quad\text{in }L^2(\Rp).
\]
The Jost solutions here are those of $u_0$ for every $n$. Thus \eqref{JostToStatesIntro}
amounts to identifying $w_\sigma(u_0)$ with $\F_0v_\sigma$.

\smallskip
The subscript $\sigma$ refers to the time direction in \eqref{BothLimits}.
The projection $\Pi$ in \eqref{JostFred} acts on the variable $x$. For the spectral
representation of $\G$ in \eqref{ActGFormula}, we denote by $\Pi_\sigma$ the Fourier
multiplier on $L^2(\R_\lambda)$ with symbol $\ind_{\{\sigma\eta>0\}}$, where $\eta$
is dual to $\lambda$. Table~\ref{TabSignConventions} summarizes the two choices of signs.

\begin{table}[!htbp]
 \centering
 \caption{Sign conventions for the two scattering states}\label{TabSignConventions}
 \renewcommand{\arraystretch}{1.35}
 \begin{tabular}{@{}cccccc@{}}
 State & Jost solution & Normalization & Operator in $x$ & $w_\sigma(q)$ & Projection in $\lambda$\\
 \hline
 $v_-$ & $\Psi_\lambda^+$ & $x\to-\infty$ & $\Id-\Pi\K^{<}_{e_{-\lambda}q}$ & $\F_q^+q$ & $\Pi_-$\\
 $v_+$ & $\Psi_\lambda^-$ & $x\to+\infty$ & $\Id+\Pi\K^{>}_{e_{-\lambda}q}$ & $\F_q^-q$ & $\Pi_+$
 \end{tabular}
\end{table}

\begin{prop}\label{DirectContinuous}
Let $q_n\to q$ in $L^2_+$ and suppose $\sigma_{\pp}(\Lax_{q_n})=\sigma_{\pp}(\Lax_q)=\varnothing$ for
every $n$. For each $\sigma\in\{-1,1\}$, we have $w_\sigma(q_n)\to w_\sigma(q)$ in $L^2(\Rp)$. For $0\le m<2\pi$ and $p,q\in\mathcal B_{\sqrt m}^+$, we have
\begin{equation}\label{LipDirect}
 \norm{w_\sigma(q)-w_\sigma(p)}_{L^2(\Rp;\C)}\le L_m\norm{q-p}_{L^2(\R;\C)} .
\end{equation}
\end{prop}
\begin{proof}
\step{1} By Lemma~\ref{JostKernel} and \eqref{HSDiff}, the two operators in
\eqref{JostFred} are invertible on $L^2_+$ and their inverses depend continuously
on $\lambda>0$ in operator norm. Fix a compact interval $J\subset\Rp$.
The inverses for $q$ are bounded uniformly on $J$. By \eqref{HSDiff} the operators for
$q_n$ converge to those for $q$ in norm uniformly on $J$, and hence so do their inverses.
Uniformly for $\lambda\in J$, we deduce from \eqref{JostFred} and \eqref{JostIntegral} that
\[
 h^{-\sigma}_{q_n,\lambda}\longrightarrow h^{-\sigma}_{q,\lambda}\quad\text{in }L^2,
 \qquad \Psi_\lambda^{-\sigma}(\cdot;q_n)\longrightarrow\Psi_\lambda^{-\sigma}(\cdot;q)
 \quad\text{in }L^\infty .
\]
Fix $f\in L^1\cap L^2_+$. By \eqref{DistFDef}, $\F_{q_n}^{-\sigma}f$ converges to
$\F_q^{-\sigma}f$ uniformly on every such $J$. Testing against functions in
$\mathcal C_c^\infty(\Rp)$ and using the uniform $L^2(\Rp)$ bound, we obtain weak
convergence in $L^2(\Rp)$. Since the norms are all equal to
$\norm f_{L^2(\R;\C)}$, the convergence is strong. By density and unitarity this
holds for every $f\in L^2_+$, as in Steps~2--4 of the proof of
\cite[Proposition~2.16]{ChenScattering}. Taking $f=q$, we deduce the first assertion from
\[
 \norm{w_\sigma(q_n)-w_\sigma(q)}_{L^2(\Rp;\C)}
 \le \norm{q_n-q}_{L^2(\R;\C)}
 +\norm{(\F_{q_n}^{-\sigma}-\F_q^{-\sigma})q}_{L^2(\Rp;\C)}.
\]

\step{2} Suppose $M(q),M(p)\le m<2\pi$. Since $|e_{-\lambda}|=1$, formula~\eqref{HSDiff}
gives the following estimate for each $\kappa\in\{<,>\}$
\[
 \norm{\Pi\bigl(\K_{e_{-\lambda}q}^\kappa-\K_{e_{-\lambda}p}^\kappa\bigr)}_{\op}
 \le\sqrt{2m}\,\norm{q-p}_{L^2(\R;\C)} .
\]
We apply Lemma~\ref{VolterraLem} to \eqref{JostFred} and use \eqref{JostIntegral}. Taking differences
in \eqref{JostFred} for the last estimate, we obtain for every $\lambda>0$
\begin{align}
 \norm{h^{-\sigma}_{q,\lambda}}_{L^2(\R;\C)}&\le C_m\sqrt m,\qquad
 \norm{\Psi_\lambda^{-\sigma}(\cdot;q)}_{L^\infty(\R;\C)}\le1+mC_m,\label{JostBounds}\\
 \norm{h^{-\sigma}_{q,\lambda}-h^{-\sigma}_{p,\lambda}}_{L^2(\R;\C)}
 &\le C_m(1+\sqrt2\,mC_m)\norm{q-p}_{L^2(\R;\C)}.\label{JostDiff}
\end{align}
For this choice of $\sigma$, put $\mathfrak I_\sigma=\{r\in\R:\sigma r<0\}$.
We denote by $b_{q,\sigma}$ the Fourier transform $\F$ in the variable $r$ of
$\ind_{\mathfrak I_\sigma}(r)\overline{q(x)}q(x+r)$, with no normalization factor.
More precisely, we set
\begin{equation}\label{Defbq}
 b_{q,\sigma}(\lambda,x):=\lim_{R\to+\infty}
 \overline{q(x)}\int_{\mathfrak I_\sigma\cap(-R,R)}e^{-i\lambda r}q(x+r)\dd r
 \quad\text{in }L^2(\R_\lambda\times\R_x).
\end{equation}
Assume first that $q\in\Sch_{\ge0}$ and write $h=h^{-\sigma}_{q,\lambda}$. Inserting
\eqref{JostIntegral} into \eqref{DistFDef}, we interchange the integrals by Fubini's theorem,
since $q,qh\in L^1$. Setting $r=x-y$ in the integral in $x$, we obtain
\[
 w_\sigma(q)(\lambda)-(\F_0q)(\lambda)
 =\frac{i\sigma}{\sqrt{2\pi}}\int_\R\overline{q(y)h(y)}
 \int_{\mathfrak I_\sigma}e^{-i\lambda r}q(y+r)\dd r\dd y .
\]
Indeed, $y<x$ gives $r>0$ for $\sigma=-1$, whereas for $\sigma=1$ the integral from
$+\infty$ to $x$ gives $r<0$ with the opposite sign. Since $\Pi h=h$, formula~\eqref{Defbq} yields
\begin{equation}\label{DirectDiff}
 w_\sigma(q)(\lambda)-(\F_0 q)(\lambda)=
 \frac{i\sigma}{\sqrt{2\pi}}\ip{\Pi b_{q,\sigma}(\lambda,\cdot)}{h^{-\sigma}_{q,\lambda}}_{L^2}.
\end{equation}
For general $p,q\in\mathcal B_{\sqrt m}^+$, we claim that
\begin{align}
 \norm{b_{q,\sigma}}_{L^2(\R_\lambda\times\R_x;\C)}^2
 &=2\pi\int_{\mathfrak I_\sigma}\int_\R|q(x)q(x+r)|^2\dd x\dd r=\pi\norm q_{L^2(\R;\C)}^4,\label{bqNorm}\\
 \norm{b_{q,\sigma}-b_{p,\sigma}}_{L^2(\R_\lambda\times\R_x;\C)}
 &\le \sqrt\pi\,(\norm q_{L^2(\R;\C)}+\norm p_{L^2(\R;\C)})\norm{q-p}_{L^2(\R;\C)} .\label{bqLip}
\end{align}
In the preceding calculation for Schwartz data, we passed from $(x,y)$ in
\eqref{JostIntegral} to $(y,x)=(y,y+r)$ by interchanging the integrals.
This accounts for the reversal of $<$ and $>$ relative to Table~\ref{TabSignConventions}.
Indeed, if $k_q^\kappa$ denotes the integral kernel of $\K_q^\kappa$, then
\[
 k_q^\kappa(y,y+r)=i\ind_{\mathfrak I_\sigma}(r)\overline{q(y)}q(y+r),
 \qquad (\sigma,\kappa)\in\{(-1,{>}),(1,{<})\}.
\]
Thus $b_{q,\sigma}(\lambda,y)$ is the Fourier transform in $r$ of
$k_q^\kappa(y,y+r)/i$. By Plancherel's formula on the whole $\lambda$-axis, we obtain
\[
 \norm{b_{q,\sigma}-b_{p,\sigma}}_{L^2(\R_\lambda\times\R_x;\C)}^2
 =2\pi\norm{\K_q^\kappa-\K_p^\kappa}_{\HS(L^2(\R;\C))}^2 .
\]
Applying \eqref{HSDiff} gives \eqref{bqLip} and, for $p=0$, the identity \eqref{bqNorm}.
For $q\in\mathcal B_{\sqrt m}^+$, take $q_n\in\Sch_{\ge0}\cap\mathcal B_{\sqrt m}^+$ tending to $q$
in $L^2_+$. By Step~{\romannumeral 1} and the unitarity of $\F_0$, the left-hand side of
\eqref{DirectDiff} for $q_n$ converges in $L^2(\Rp)$. By \eqref{bqLip} and \eqref{JostDiff},
the two factors in the scalar product converge in $L^2(\Rp\times\R_x)$ and
$L^\infty(\Rp;L^2(\R_x))$, respectively. Thus the Cauchy--Schwarz inequality in $x$ gives
\eqref{DirectDiff} as an identity in $L^2(\Rp)$ for every $q\in\mathcal B_{\sqrt m}^+$.
We now subtract the two expressions for $w_\sigma(q)$ and $w_\sigma(p)$.
By unitarity of $\F_0$, the free term contributes $1$ to the Lipschitz constant.
In the difference of the scalar products in \eqref{DirectDiff}, we first vary $b_{q,\sigma}$
and then $h^{-\sigma}_{q,\lambda}$. By Cauchy--Schwarz and the estimates
\eqref{JostBounds}--\eqref{JostDiff} and \eqref{bqNorm}--\eqref{bqLip}, the resulting
Lipschitz constant is bounded by
\[
 1+\sqrt2\,mC_m+\frac{mC_m}{\sqrt2}(1+\sqrt2\,mC_m)=L_m .
\]
This proves \eqref{LipDirect}.
\end{proof}

\setlength{\abovedisplayskip}{5.25pt plus 2pt minus 3pt}
\setlength{\belowdisplayskip}{5.25pt plus 2pt minus 3pt}
\subsection{The Explicit Formula in the Spectral Representation}\label{SubSpectralFormula}

We first derive the explicit formula for the Poisson integral of the solution.
For any $q\in L^2_+\cap L^\infty$ and $t\in\R$, set
\begin{equation}\label{ClosedHt}
 \mathbf{A}_q:=\T_q\T_{\bar q},\qquad
 \boldsymbol{\Theta}_t^q:=e^{-it\partial_x^2}\G e^{it\partial_x^2}-2t\mathbf{A}_q,\qquad
 \Dom\boldsymbol{\Theta}_t^q=e^{-it\partial_x^2}(\Dom\G) .
\end{equation}
On $\mathcal D^{(1)}:=\Dom(\G)\cap H^1_+$ we have $\boldsymbol{\Theta}_t^q=\G+2t\Lax_q$
by~\cite[Lemma~3.30, (3.115)]{SunHZ2026}. By~\cite[Lemma~4.7]{KillLV2311},
$\mathcal D^{(1)}$ is a core for $e^{-it\partial_x^2}\G e^{it\partial_x^2}$.
Since $\norm{\mathbf A_q}_{\op}\le\norm q_{L^\infty(\R;\C)}^2$, the bounded perturbation
$-2t\mathbf A_q$ preserves this core.

\smallskip
For the existence of the resolvent and the first estimate below, see Killip, Laurens and
Vi\c{s}an~\cite[Proposition~4.10, (4.32)]{KillLV2311} and
Sun~\cite[Lemma~3.25, (3.98) with $\mathrm r=-t$]{SunHZ2026}.
For regular solutions, both estimates are stated in Sun and
Zhao~\cite[Lemmas~6.2--6.3, (6.14) and (6.18)]{SunZhao2026}.
We include the proof to make explicit the uniformity in $q$ and $t$.

\begin{lem}\label{TraceHt}
Let $q\in L^2_+\cap L^\infty$, $t\in\R$ and $z=x+iy\in\C_+$. The inverse
$R_t(q,z):=(\boldsymbol{\Theta}_t^q-z)^{-1}$ exists and satisfies
\begin{equation}\label{BoundTraceHt}
 \norm{R_t(q,z)}_{\op}\le\frac1y,\qquad
 |\Iplus(R_t(q,z)f)|\le\sqrt{\frac\pi y}\norm f_{L^2(\R;\C)},\qquad f\in L^2_+ .
\end{equation}
\end{lem}
\begin{proof}
For $h\in\Dom\boldsymbol{\Theta}_t^q$, put $f=(\boldsymbol{\Theta}_t^q-z)h$.
By \eqref{ClosedHt},
$e^{it\partial_x^2}h\in\Dom\G$ and $\Iplus(e^{it\partial_x^2}h)=\Iplus(h)$.
Applying \eqref{GTrace} to $e^{it\partial_x^2}h$ and using the self-adjointness of
$\mathbf A_q$, we obtain
\[
 \frac{|\Iplus(h)|^2}{4\pi}
 =-\operatorname{Im}\ip f h_{L^2}-y\norm h_{L^2(\R;\C)}^2
 \le\norm f_{L^2(\R;\C)}\norm h_{L^2(\R;\C)}-y\norm h_{L^2(\R;\C)}^2
 \le\frac{\norm f_{L^2(\R;\C)}^2}{4y}.
\]
In particular, $y\norm h_{L^2(\R;\C)}\le\norm f_{L^2(\R;\C)}$.
Choose $Y>\max\{y,2|t|\norm{\mathbf A_q}_{\op}\}$ and put $z_0=x+iY$.
Since the free part in \eqref{ClosedHt} is unitarily equivalent to $\G$ and
$\norm{(\G-z_0)^{-1}}_{\op}\le1/Y$ by the contraction property of the left shift,
a Neumann series gives invertibility at $z_0$.
By the preceding estimate,
$|z-z_0|\norm{R_t(q,z_0)}_{\op}\le(Y-y)/Y<1$.
A second Neumann series gives invertibility at $z$.
\end{proof}

We now recall the linearization formula of Sun~\cite[Theorem~4.12]{SunHZ2026}
in the zero-background case. For $v\in H^3_+$, put
\[
 \mathbf B_v:=\T_v\T_{\partial_x\bar v}-\T_{\partial_x v}\T_{\bar v}+i\mathbf A_v^2
\]
as in G\'erard and Lenzmann~\cite[(2.4)]{GerLenz22CPAM}.
If $u\in\mathcal C(I;H^3_+)$ solves \eqref{CMdNLSfocu}, then
$\partial_tu\in\mathcal C(I;H^1_+)$ by \eqref{CMdNLSProj}.
Thus $u$ satisfies the regularity assumptions of Sun and Zhao~\cite[(6.1)]{SunZhao2026}.
We may therefore apply~\cite[(6.10)--(6.12) and (6.22) with $c=0$]{SunZhao2026}
to obtain the following lemma.

\begin{lem}[Linearization by the left shift semigroup]\label{ShiftLinearization}
Let $I$ be an interval containing $0$ and let $u\in\mathcal C(I;H^3_+)$ solve
\eqref{CMdNLSfocu} with $u(0)=q$. Let $\mathbf W\in\mathcal C^1(I;\mathcal L(L^2_+))$ solve
\[
 \partial_t\mathbf W(t)=\mathbf B_{u(t)}\mathbf W(t),\qquad \mathbf W(0)=\Id .
\]
Put $U(t)=\mathbf W(t)e^{-it\Lax_q^2}$ and $\mathcal D^{(2)}=\Dom(\G)\cap H^2_+$.
For every $t\in I$, $U(t)$ is unitary on $L^2_+$ and we have
\begin{align}
 U(t)q=u(t),\qquad &\Lax_{u(t)}U(t)f=U(t)\Lax_q f,\quad f\in H^1_+,\label{UnitLax}\\
 U(t)\mathcal D^{(2)}=\mathcal D^{(2)},\qquad &
 \G U(t)f=U(t)(\G+2t\Lax_q)f,\quad f\in\mathcal D^{(2)} .\label{UnitG}
\end{align}
\end{lem}

We keep the notation and assumptions of Lemma~\ref{ShiftLinearization}.
To apply \eqref{Newton}, we first identify the closure of $\G+2t\Lax_q$ on
$\mathcal D^{(2)}$. We then compute the right trace
$\Iplus(U(t)h)=\widehat{U(t)h}(0^+)$ of the Fourier transform at zero
(see Sun and Zhao~\cite[Lemmas~6.2--6.3, (6.13) and (6.17)--(6.18)]{SunZhao2026}).
Let $\chi\in\mathcal C_c^\infty(\R)$ equal $1$ near zero. For every $f\in\Dom\G$,
$\chi(D/R)f$ belongs to $\mathcal D^{(2)}$ and converges to $f$ in the graph norm
of $\G$ as $R\to+\infty$.
Indeed, the term in which the derivative falls on $\chi(\xi/R)$ has $L^2$ norm at most
$R^{-1}\norm{\chi'}_{L^\infty(\R;\C)}\norm{\widehat f}_{L^2(\R;\C)}$.
Thus $\mathcal D^{(2)}$ is a core for $\G$. The cutoffs commute with $e^{it\partial_x^2}$,
so by \eqref{ClosedHt} and boundedness of $\mathbf A_q$, $\mathcal D^{(2)}$ is also a
core for $\boldsymbol{\Theta}_t^q$. Since $U(t)\mathcal D^{(2)}=\mathcal D^{(2)}$,
it is a core for $U(t)^*\G U(t)$ as well. Taking closures in \eqref{UnitG} gives
$\boldsymbol{\Theta}_t^q=U(t)^*\G U(t)$.

\smallskip
We next prove the trace identity of~\cite[(6.17)]{SunZhao2026}.
For $h\in\mathcal D^{(2)}$, put $v(t)=U(t)h$. By Sun~\cite[Lemma~4.9]{SunHZ2026},
we have $v\in\mathcal C(I;H^2_+)\cap\mathcal C^1(I;L^2_+)$ and
\[
 \partial_t v=-iD^2v+2iF,\qquad F=uD\Pi(\bar u v)\in\mathcal C(I;L^1\cap L^2).
\]
Both factors in $F$ belong to $L^2_+$. By the observation in the proof of
Lemma~\ref{JostKernel}, $\widehat F(t,\cdot)$ is continuous and vanishes on $(-\infty,0]$.
In Fourier variables, Duhamel's formula reads
\[
 \widehat v(t,\xi)=e^{-it\xi^2}\widehat h(\xi)
     +2i\int_0^t e^{-i(t-s)\xi^2}\widehat F(s,\xi)\dd s .
\]
By \eqref{UnitG}, both $h$ and $v(t)$ belong to $\Dom\G$. Since
$F\in\mathcal C(I;L^1)$, both sides have continuous representatives up to
$\xi=0$ from the right. Letting $\xi\to0^+$ and using dominated convergence,
we get $\Iplus(U(t)h)=\Iplus(h)$.
This equality extends to $h\in\Dom\boldsymbol{\Theta}_t^q$ by the common core property.
Indeed, the left-hand side is continuous in the graph norm of $\boldsymbol{\Theta}_t^q$
by \eqref{GTrace} and the conjugation formula. For the right-hand side, apply
\eqref{BoundTraceHt} to $(\boldsymbol{\Theta}_t^q-z)h$ with $z\in\C_+$ fixed.

\smallskip
For every $z\in\C_+$, the conjugation formula yields
$(\G-z)^{-1}U(t)=U(t)R_t(q,z)$. Taking $h=R_t(q,z)f$ in the trace identity and
applying \eqref{Newton} to $U(t)f$, we deduce from \eqref{UnitLax} that
\begin{equation}\label{PhysicalEF}
 \Pz(U(t)f)=\frac1{2\pi i}\Iplus(R_t(q,z)f),\quad f\in L^2_+,\qquad
 \underline{u}(t,z)=\frac1{2\pi i}\Iplus(R_t(q,z)q).
\end{equation}
For smooth solutions with $xq\in L^2$, the second identity is the explicit formula of
Killip, Laurens and Vi\c{s}an~\cite[Theorem~4.1]{KillLV2311}. Formula~\eqref{PhysicalEF}
also applies to the solitary waves in \eqref{TravellingCritical}, for which $xq\notin L^2$.

\smallskip
To express \eqref{PhysicalEF} in the two spectral representations of $\Lax_q$,
we determine the action of $\G$ in each of them.
For $q\in L^2_+$ with $\sigma_{\pp}(\Lax_q)=\varnothing$ and $\sigma\in\{-1,1\}$, put
$\mathcal A_\sigma=\F_q^{-\sigma}$ and $w_\sigma=w_\sigma(q)=\mathcal A_\sigma q$.
Recall that $\Pi_\sigma$ acts in the variable $\lambda$.
In the following proposition, for $q\in\Sch_{\ge0}$ and $g\in H^1(\Rp)$,
we extend $\bar w_\sigma g$ by zero to $\R$ before applying $\Pi_\sigma$
and restrict the result to $\Rp$. We write $J_0g=g(0^+)$.

The case $\sigma=1$ of the following proposition is due to Tian and
Zhang~\cite[Proposition~A.9]{TianZhang2026}. For $q\in\Sch_{\ge0}$ with $M(q)<2\pi$,
the correspondence with their notation in~\cite[(1.3), (2.3)]{TianZhang2026} is
\[
 \Phi_q=\mathcal A_+,\qquad \beta_q=i\sqrt{2\pi}\,w_+,\qquad
 C_H^+g=\frac1{2\pi}\Pi_+g\big|_{\Rp},
\]
where $g\in L^2(\Rp)$ is extended by zero. Indeed, the coefficient of $\Psi_\lambda^-$
in \eqref{GeneralJump} with $f=q$ is $i\sqrt{2\pi}\,w_+(\lambda)$, and
$(\Id+i\mathbb H)/(4\pi)=\Pi_+/(2\pi)$ in the spectral variable.
We give a direct proof and use the transmission coefficient to pass from
$\sigma=1$ to $\sigma=-1$. For the defocusing equation, see
Chen~\cite[Proposition~3.3]{ChenScattering}.

\begin{prop}\label{ActGProp}
Let $q\in\Sch_{\ge0}$ and $M(q)\le m<2\pi$. Then $\mathcal A_\sigma(\Dom\G)=H^1(\Rp)$ and, for any $g\in H^1(\Rp)$, we have
\begin{equation}\label{ActGFormula}
 \mathcal A_\sigma\G\mathcal A_\sigma^*g
 =i\partial_\lambda g+\sigma w_\sigma\Pi_\sigma(\bar w_\sigma g),
 \qquad \Iplus(\mathcal A_\sigma^*g)=\sqrt{2\pi}\,J_0g .
\end{equation}
\end{prop}
\begin{proof}
By \eqref{EigenMass}, $\Lax_q$ has no eigenvalues, and by Proposition~\ref{UnitaryJost}
its absolutely continuous subspace is all of $L^2_+$.
By \eqref{DistFDef} and \eqref{JostBounds}, both $w_+$ and $w_-$ belong to $L^\infty(\Rp)$.

\step{1} \textit{The transmission phase.}
We first derive the identity of Frank and Read~\cite[Lemma~6.3, (6.8)]{FrankRead2025}
by comparing the Jost solutions at two frequencies.
For $\lambda>0$, define $\Pi^{(\lambda)} g=e_{-\lambda}\Pi(e_\lambda g)$ on $L^2$ and
$\mathbf V_\lambda g=q\Pi^{(\lambda)}(\bar qg)$ for $g\in L^\infty$. Since $\Pi^{(\lambda)}=\ind_{[-\lambda,\infty)}(D)$,
for $\mu>\lambda$ and $g\in L^\infty$ we have
\[
 (\mathbf V_\mu-\mathbf V_\lambda)g=\frac1{2\pi}\int_\lambda^\mu
 e_{-r}q\left(\int_\R e_r(y)\overline{q(y)}g(y)\dd y\right)\dd r .
\]
Viewed as an operator from $L^\infty$ to $L^1$, the integrand is continuous in norm
since $r\mapsto e_{-r}q$ is continuous in $L^1$.

\smallskip
Set $\psi^+_\lambda=e_{-\lambda}\Psi_\lambda^+$ and $a_\lambda=\bar q \psi^+_\lambda$.
By \eqref{JostIntegral} and \eqref{JostJump}, we have
$\partial_x \psi^+_\lambda=i\mathbf V_\lambda \psi^+_\lambda$, $\psi^+_\lambda(-\infty)=1$ and
$\psi^+_\lambda(+\infty)=\Gamma_q(\lambda)$. Integrating
$\partial_x(\psi^+_\mu\overline{\psi^+_\lambda})$ and using the self-adjointness of $\Pi^{(\lambda)}$, we obtain
\[
 \Gamma_q(\mu)\overline{\Gamma_q(\lambda)}-1
 =i\ip{(\Pi^{(\mu)}-\Pi^{(\lambda)})a_\mu}{a_\lambda}_{L^2}
 =\frac{i}{2\pi}\int_{-\mu}^{-\lambda}
 \widehat{a_\mu}(\xi)\overline{\widehat{a_\lambda}(\xi)}\dd\xi .
\]
The formula also holds for $\mu<\lambda$ with the oriented integral.
By \eqref{JostFred}, $h^+_{q,\lambda}$ depends continuously on $\lambda$ in $L^2$.
Thus $e_{-\lambda}qh^+_{q,\lambda}$ is continuous in $L^1$ and, by \eqref{JostIntegral},
$\psi^+_\lambda$ is continuous in $L^\infty$. Consequently $a_\mu\to a_\lambda$ in $L^1$ as
$\mu\to\lambda$. Dividing by $\mu-\lambda$ and passing to the limit, we deduce from \eqref{DistFDef} that
\[
 \Gamma_q'(\lambda)\overline{\Gamma_q(\lambda)}
 =\frac{i}{2\pi}|\widehat{a_\lambda}(-\lambda)|^2=i|w_-(\lambda)|^2 .
\]

\smallskip
For either sign, formula~\eqref{JostFred} and Lemma~\ref{VolterraLem} give
\[
 \norm{h^\pm_{q,\lambda}}_{L^2(\R;\C)}^2
 \le C_m^2\norm{\Pi(\bar q e_\lambda)}_{L^2(\R;\C)}^2
 =C_m^2\int_0^\lambda|(\F_0 q)(r)|^2\dd r .
\]
In particular, $e_{-\lambda}\Psi_\lambda^\pm\to1$ in $L^\infty$ as $\lambda\to0^+$
by \eqref{JostIntegral}. Together with \eqref{JostJump}, this proves
\begin{equation}\label{TransmissionDerivative}
 \mathcal A_-=\overline{\Gamma_q}\mathcal A_+,\qquad
 \Gamma_q(0^+)=1,\qquad \partial_\lambda\Gamma_q=i|w_-|^2\Gamma_q .
\end{equation}

\step{2} \textit{The action of $\G$ for $\sigma=1$.}
Put $\psi^-_\lambda=e_{-\lambda}\Psi_\lambda^-$ and
$(\Jprim g)(x)=-i\int_x^\infty g(y)\dd y$ for $g\in L^1$.
By \eqref{JostIntegral}, $\psi^-_\lambda=1+\Jprim\mathbf V_\lambda \psi^-_\lambda$.
To invert $\Id-\Jprim\mathbf V_\lambda$ on $L^\infty$, write $\Jprim\mathbf V_\lambda=Y_\lambda X_\lambda$ where
\[
 X_\lambda:L^\infty\to L^2_+,\quad g\mapsto\Pi(e_\lambda\bar q g),\qquad
 Y_\lambda:L^2_+\to L^\infty,\quad h\mapsto \Jprim(e_{-\lambda}qh).
\]
Since $X_\lambda Y_\lambda=-\Pi\K^>_{e_{-\lambda}q}$, Lemma~\ref{VolterraLem} yields
$(\Id-\Jprim\mathbf V_\lambda)^{-1}=\Id+Y_\lambda(\Id-X_\lambda Y_\lambda)^{-1}X_\lambda$.
By Step~{\romannumeral 1}, $\lambda\mapsto\mathbf V_\lambda$ is of class
$\mathcal C^1$ with values in $\mathcal L(L^\infty,L^1)$. Since
$\Jprim:L^1\to L^\infty$ is bounded and inversion is smooth on the group of
invertible operators, $\lambda\mapsto(\Id-\Jprim\mathbf V_\lambda)^{-1}$ is
of class $\mathcal C^1$ in $\mathcal L(L^\infty)$. Applying the inverse to $1$,
we see that $\lambda\mapsto\psi^-_\lambda$ is of class $\mathcal C^1$ in $L^\infty$.
Differentiating the equation for $\psi^-_\lambda$ and using \eqref{DistFDef}, we obtain
\[
 (\Id-\Jprim\mathbf V_\lambda)\partial_\lambda \psi^-_\lambda
 =\Jprim(\partial_\lambda \mathbf V_\lambda)\psi^-_\lambda
 =\frac{\overline{w_+(\lambda)}}{\sqrt{2\pi}}\Jprim(e_{-\lambda}q).
\]
Lemma~\ref{ResolventJump} with $f=q$ gives
$(\Id-\Jprim\mathbf V_\lambda)(e_{-\lambda}\mathsf{M}_{q,\lambda}^-)=\Jprim(e_{-\lambda}q)$. Thus
$\partial_\lambda \psi^-_\lambda=\overline{w_+(\lambda)}e_{-\lambda}\mathsf{M}_{q,\lambda}^-/\sqrt{2\pi}$.

\smallskip
For $f\in\Sch_{\ge0}$, we have $f,xf\in L^1$. Thus $\lambda\mapsto e_{-\lambda}f$
is of class $\mathcal C^1$ in $L^1$. Differentiating the pairing of
$e_{-\lambda}f$ with $\psi_\lambda^-$ in \eqref{DistFDef}, we get
\[
 i\partial_\lambda(\mathcal A_+f)(\lambda)
 =(\mathcal A_+(xf))(\lambda)+\frac{iw_+(\lambda)}{2\pi}
 \int_\R f(x)\overline{\mathsf{M}_{q,\lambda}^-(x)}\dd x .
\]
Put $p_f=\overline{w_+}\mathcal A_+f\in L^1\cap L^2$, extended by zero to $\R$.
By Lemma~\ref{ResolventJump} and \eqref{DistDiag}, we obtain for $\lambda>0$
\[
 \frac{i}{2\pi}\int_\R f(x)\overline{\mathsf{M}_{q,\lambda}^-(x)}\dd x
 =\lim_{\varepsilon\downarrow0}\frac{i}{2\pi}\int_\R
 \frac{p_f(s)}{s-\lambda-i\varepsilon}\dd s .
\]
Here $(\Lax_q-\lambda+i\varepsilon)^{-1}$ occurs in the second argument of the
scalar product, so its spectral multiplier is conjugated. For $\varepsilon>0$,
Fubini's theorem gives
\[
 \frac{i}{2\pi}\int_\R\frac{p_f(s)}{s-\lambda-i\varepsilon}\dd s
 =-\frac1{2\pi}\int_0^\infty e^{i\lambda\eta-\varepsilon\eta}\widehat{p_f}(\eta)\dd\eta .
\]
As $\varepsilon\downarrow0$, the right-hand side converges to $-\Pi_+(p_f)$ in
$L^2(\R_\lambda)$. This limit therefore agrees almost everywhere on $\Rp$ with
the pointwise limit of the pairings above.
Since $w_+\in L^\infty(\Rp)$, we obtain
\[
 i\partial_\lambda(\mathcal A_+f)+w_+\Pi_+(p_f)=\mathcal A_+(xf)
 \quad\text{in }L^2(\Rp),\qquad f\in\Sch_{\ge0}.
\]

\step{3} \textit{The domain and the trace.}
On $L^2(\Rp)$ let $\mathfrak{T}_0=i\partial_\lambda$ with domain $H^1(\Rp)$ and put
$\mathfrak{T}=\mathfrak{T}_0+\mathfrak{B}$, where $\mathfrak{B}g=w_+\Pi_+(\overline{w_+}g)$. Since $\mathfrak{B}$ is bounded and self-adjoint,
$\mathfrak{T}^*$ has the same expression as $\mathfrak{T}$ on $H^1_0(\Rp)=\{g\in H^1(\Rp):J_0g=0\}$.
For $f\in\Sch_{\ge0}$, Step~{\romannumeral 2} gives $\mathcal A_+f\in H^1(\Rp)$.
Step~{\romannumeral 1} and \eqref{DistFDef} give
$J_0(\mathcal A_+f)=\widehat f(0)/\sqrt{2\pi}=0$. Hence
$\mathfrak{T}^*\mathcal A_+f=\mathcal A_+(xf)=\mathcal A_+\G^*f$.
Under $\F_0$, $\G^*$ corresponds to $\mathfrak{T}_0^*$ on $H^1_0(\Rp)$.
Since $\F_0(\Sch_{\ge0})$ contains $\mathcal C_c^\infty(\Rp)$,
$\Sch_{\ge0}$ is a core for $\G^*$. Taking closures and then adjoints gives
\[
 \mathcal A_+\G^*\mathcal A_+^*\subset \mathfrak{T}^*,\qquad
 \mathfrak{T}\subset\mathcal A_+\G\mathcal A_+^* .
\]
For $R>\|\mathfrak{B}\|_{\op}$, we have $\|(\mathfrak{T}_0-iR)^{-1}\|_{\op}\le1/R$ by the contraction
property of the left shift semigroup. Thus $iR$ lies in the resolvent sets of
$\mathfrak{T}$ and $\mathcal A_+\G\mathcal A_+^*$ by the Neumann series and unitary equivalence,
respectively. The last inclusion is therefore an equality.

\smallskip
The trace $\Iplus$ vanishes on $\Sch_{\ge0}$ and is continuous in the graph
norm of $\G$ by \eqref{GTrace}. Hence this core for $\G^*$ is not a core for $\G$.
To identify the trace for arbitrary $f\in\Dom\G$, we average over a short
interval to the right of zero.
In \eqref{Defbq} take $\sigma=1$ and replace only the factor $q(x+r)$ by $f(x+r)$,
denoting the resulting function by $b_{q,+}[f]$, so that $b_{q,+}[q]=b_{q,+}$. As in \eqref{DirectDiff}, we have
\[
 ((\mathcal A_+-\F_0)f)(\lambda)
 =\frac{i}{\sqrt{2\pi}}\ip{\Pi b_{q,+}[f](\lambda,\cdot)}{h^-_{q,\lambda}}_{L^2}.
\]
Indeed, the computation for $f\in\Sch_{\ge0}$ extends by density to all $f\in L^2_+$
by \eqref{JostBounds} and the Plancherel bound
$\norm{b_{q,+}[f]}_{L^2(\R^2;\C)}\le\sqrt{2\pi}\norm q_{L^2(\R;\C)}\norm f_{L^2(\R;\C)}$.
By Step~{\romannumeral 1}, $\norm{h^-_{q,\lambda}}_{L^2(\R;\C)}
\le C_m\sqrt{\lambda}\norm{\F_0 q}_{L^\infty(\R;\C)}$. Hence, for $d>0$, we obtain
\[
 \frac1d\int_0^d |((\mathcal A_+-\F_0)f)(\lambda)|\dd\lambda
 \le\frac{C_m}{2\sqrt{\pi}}\norm{\F_0 q}_{L^\infty(\R;\C)}
 \norm{b_{q,+}[f]}_{L^2((0,d)\times\R;\C)}\longrightarrow0
 \quad\text{as }d\to0^+ .
\]
Since both $\mathcal A_+f$ and $\F_0 f$ belong to $H^1(\Rp)$, their right traces
coincide. This gives $\Iplus(f)=\sqrt{2\pi}\,J_0(\mathcal A_+f)$.

\step{4} \textit{The case $\sigma=-1$.}
By \eqref{TransmissionDerivative}, multiplication by $\Gamma_q$ maps $H^1(\Rp)$
onto itself and preserves $J_0$. It follows that $\mathcal A_-(\Dom\G)=H^1(\Rp)$ and
$\Iplus(\mathcal A_-^*g)=\sqrt{2\pi}\,J_0g$. Since
$\overline{w_+}\Gamma_q=\overline{w_-}$ and $\overline{\Gamma_q}w_+=w_-$,
for every $g\in H^1(\Rp)$ we obtain
\begin{equation}\label{IncomingGenerator}
 \begin{aligned}
 \mathcal A_-\G\mathcal A_-^* g
 &=\overline{\Gamma_q}\bigl(i\partial_\lambda(\Gamma_q g)
     +w_+\Pi_+(\overline{w_+}\Gamma_q g)\bigr)\\
 &=i\partial_\lambda g-|w_-|^2g+w_-\Pi_+(\overline{w_-}g)\\
 &=i\partial_\lambda g-w_-\Pi_-(\overline{w_-}g),
 \end{aligned}
\end{equation}
since $\Pi_++\Pi_-=\Id$ on $L^2(\R_\lambda)$.
\end{proof}

\begin{cor}\label{PhaseCor}
If $q\in\mathcal B_{\sqrt{2\pi}}^+$ and $\sigma_{\pp}(\Lax_q)=\varnothing$, then we have
\begin{equation}\label{GammaPhase}
 \Gamma_q(\lambda)=\exp\left(i\int_0^\lambda|w_-(q)(s)|^2\dd s\right),\qquad \lambda>0 .
\end{equation}
\end{cor}
\begin{proof}
For $q\in\Sch_{\ge0}$ with $M(q)<2\pi$, integration of \eqref{TransmissionDerivative}
from $0$ to $\lambda$ gives \eqref{GammaPhase}.
For general $q$ as in the corollary, choose $q_n\in\Sch_{\ge0}$ of mass
less than $2\pi$ converging to $q$ in $L^2_+$. By Step~{\romannumeral 1} of the proof of
Proposition~\ref{DirectContinuous} and \eqref{JostJump}, $\Gamma_{q_n}\to\Gamma_q$ locally uniformly on
$\Rp$. On the other hand, $w_-(q_n)\to w_-(q)$ in $L^2(\Rp)$ by the same proposition.
Uniform convergence of the right-hand sides of \eqref{GammaPhase} on $\Rp$ now follows from
\begin{equation}\label{ModSq}
 \norm{|f|^2-|g|^2}_{L^1(\R;\C)}\le(\norm f_{L^2(\R;\C)}+\norm g_{L^2(\R;\C)})\norm{f-g}_{L^2(\R;\C)},\qquad f,g\in L^2 .
\end{equation}
\end{proof}

\smallskip
We now apply \eqref{ActGFormula} to the resolvent in \eqref{PhysicalEF}.
For a related resolvent representation, see Chen~\cite[Propositions~3.5--3.6 and
Lemma~A.5]{ChenScattering}. Here Lemma~\ref{VolterraLem} allows us to reconstruct the solution
on the real axis with bounds uniform on $\mathcal B_{\sqrt m}^+$ for every $0\le m<2\pi$.

\smallskip
Let $q=u_0\in\Sch_{\ge0}$ with $M(q)\le m<2\pi$. By global existence and persistence of
regularity~\cite[Theorems~1.1 and~2.1]{GerLenz22CPAM}, we may apply
\eqref{PhysicalEF} on every bounded time interval. Fix $t\in\R$ and $\sigma\in\{-1,1\}$ and put
\begin{equation}\label{DataAndPhase}
 w=w_\sigma(q),\qquad v_\sigma=\F_0^{-1}(w),\qquad b(\lambda)=e^{-it\lambda^2}w(\lambda).
\end{equation}
We first express $u_q(t)$ in terms of $v_\sigma$ defined by \eqref{DataAndPhase}.
We shall prove that $v_\sigma$ satisfies \eqref{BothLimits} in Step~{\romannumeral 1}
of the proof of Theorem~\ref{MainThmScat}.
For $a\in L^\infty(\Rp)$ we write $a\Pi_\sigma\bar a$ for the operator $g\mapsto a\Pi_\sigma(\bar a g)$ on $L^2(\Rp)$.
Let $\mathbf E_t$ denote multiplication by $e^{-it\lambda^2}$ on $L^2(\Rp)$ and put
$V_{t,\sigma}=\mathbf E_t\mathcal A_\sigma$. We verify the domain and the trace after conjugation by $V_{t,\sigma}$.
For $\sigma=1$, see also Tian and Zhang~\cite[Proposition~A.12, (A.21) with $\eta=0$, and (A.1)]{TianZhang2026}.
Formula \eqref{DistDiag} and Proposition~\ref{ActGProp} give
\[
 \mathcal A_\sigma\mathcal D^{(1)}
 =\{g\in H^1(\Rp):\lambda g\in L^2(\Rp)\}=:\mathcal D_{\rm sp} .
\]
Since $(\mathbf E_tg)'=\mathbf E_t(g'-2it\lambda g)$ for $g\in\mathcal D_{\rm sp}$, we have
$\mathbf E_t\mathcal D_{\rm sp}=\mathcal D_{\rm sp}$. Hence $V_{t,\sigma}\mathcal D^{(1)}=\mathcal D_{\rm sp}$.
On this space, formula~\eqref{ClosedHt} together with \eqref{ActGFormula} yields
\[
 V_{t,\sigma}\boldsymbol{\Theta}_t^q V_{t,\sigma}^*g
 =\mathbf E_t\big(i\partial_\lambda+2t\lambda+\sigma w\Pi_\sigma\bar w\big)\mathbf E_t^*g
 =i\partial_\lambda g+\sigma b\Pi_\sigma(\bar b g).
\]
The space $\mathcal D_{\rm sp}$ is a core for the operator on the left since $\mathcal D^{(1)}$
is a core for $\boldsymbol{\Theta}_t^q$. On the right, $b\in L^\infty(\Rp)$, so the
graph norm on $H^1(\Rp)$ is equivalent to its usual norm.
Let $\chi_0\in\mathcal C_c^\infty(\R)$ be equal to $1$ near $0$. For every $g\in H^1(\Rp)$,
the functions $\chi_0(\lambda/R)g(\lambda)$ belong to $\mathcal D_{\rm sp}$, have the same trace
$g(0^+)$ and converge to $g$ in $H^1(\Rp)$ as $R\to+\infty$. Taking closures gives
\[
 V_{t,\sigma}\Dom(\boldsymbol{\Theta}_t^q)=H^1(\Rp),\qquad
 V_{t,\sigma}\boldsymbol{\Theta}_t^q V_{t,\sigma}^*g=i\partial_\lambda g+\sigma b\Pi_\sigma(\bar b g),
 \quad g\in H^1(\Rp).
\]

\smallskip
For $g\in\mathcal D_{\rm sp}$, formula~\eqref{ActGFormula} gives
$\Iplus(V_{t,\sigma}^*g)=\sqrt{2\pi}\,J_0(\mathbf E_t^*g)=\sqrt{2\pi}\,J_0g$.
By \eqref{BoundTraceHt} with $z=i$, we obtain
\[
 |\Iplus(h)|\le\sqrt\pi\,\norm{(\boldsymbol{\Theta}_t^q-i)h}_{L^2(\R;\C)},
 \qquad h\in\Dom(\boldsymbol{\Theta}_t^q).
\]
Thus both traces are continuous in the corresponding graph norms, and the trace
identity extends to every $g\in H^1(\Rp)$. Since $V_{t,\sigma}q=b$, formula~\eqref{PhysicalEF} becomes
\begin{equation}\label{SpectralEF}
 \underline{u}(t,z)=\frac1{i\sqrt{2\pi}}J_0
 \left(i\partial_\lambda+\sigma b\Pi_\sigma\bar b-z\right)^{-1}b,\qquad z\in\C_+ .
\end{equation}

\smallskip
Extend $b$ by zero to $\R$. For $z\in\C_+$ we use the Volterra operator with integration
over $\lambda+r>\lambda$. More precisely, for $h\in L^2(\R_\lambda)$ and a.e. $\lambda\in\R$ set
\begin{align}
 (\K_{b,z}^{>}h)(\lambda)&=i\overline{b(\lambda)}
 \int_0^\infty e^{izr}b(\lambda+r)h(\lambda+r)\dd r,\label{DefKbz}\\
 d_{b,z}(\lambda)&=i\overline{b(\lambda)}
 \int_0^\infty e^{izr}b(\lambda+r)\dd r .\label{Defdbz}
\end{align}
Let $g_z\in H^1(\Rp)$ denote the resolvent in \eqref{SpectralEF} applied to $b$.
We extend the product $\bar b g_z$ by zero to $\R_\lambda$ and set
$h_z=\Pi_\sigma(\bar b g_z)\in\Ran\Pi_\sigma$. By the resolvent equation and the boundedness of $g_z$, we have
\[
 i\partial_\lambda\big(e^{iz\lambda}g_z(\lambda)\big)
 =e^{iz\lambda}b(\lambda)(1-\sigma h_z(\lambda)),\qquad
 \lim_{\lambda\to+\infty}e^{iz\lambda}g_z(\lambda)=0 .
\]
By the Newton--Leibniz formula, we have
\[
 g_z(\lambda)=i\int_0^\infty e^{izr}b(\lambda+r)(1-\sigma h_z(\lambda+r))\dd r,\qquad \lambda\ge0 .
\]
Since $b$ vanishes on $(-\infty,0)$, we obtain
$\bar b g_z=d_{b,z}-\sigma\K_{b,z}^{>}h_z$ on $\R_\lambda$.
The projected function $h_z$ need not vanish on $(-\infty,0)$. Applying $\Pi_\sigma$ to this identity gives
\begin{equation}\label{SpectralFred}
 (\Id+\sigma\Pi_\sigma\K_{b,z}^{>})h_z=\Pi_\sigma d_{b,z}.
\end{equation}
Evaluating the integral formula for $g_z$ at $\lambda=0$ and using
\eqref{PoissonFourier}, \eqref{DataAndPhase} and \eqref{SpectralEF}, we obtain
\begin{equation}\label{PoissonCorrection}
 \underline{u}(t,z)-\Pz\bigl(e^{it \partial_x^2}(v_\sigma)\bigr)
 =-\frac{\sigma}{\sqrt{2\pi}}\int_0^\infty e^{izr}b(r)h_z(r)\dd r .
\end{equation}

Now let $b\in L^2(\Rp)$ be arbitrary and extend it by zero to $\R$.
In deriving \eqref{SpectralEF} we used $b\in L^\infty(\Rp)$. For general $b$ we start
directly from \eqref{DefKbz}--\eqref{Defdbz} on the real axis.
For every $x\in\R$, formula~\eqref{DefKbz} gives $\K_{b,x}^{>}=\K_{e^{ix\cdot}b}^{>}$.
In \eqref{Defdbz} at $z=x$, we truncate the integral to $0<r<R$ and define $d_{b,x}$
by taking the limit in $L^2(\R_x\times\R_\lambda)$ as $R\to+\infty$.
This limit exists by Plancherel's identity in $r$. In particular,
$d_{b,x}\in L^2(\R_\lambda)$ for almost every $x$. More precisely, we have
\begin{align}
 \norm{d_{b,x}}_{L^2(\R_x\times\R_\lambda;\C)}^2
 &=2\pi\int_0^\infty\norm{\bar b(\cdot)b(\cdot+r)}_{L^2(\R_\lambda;\C)}^2\dd r
 =\pi\norm b_{L^2(\Rp;\C)}^4,\label{dbNorm}\\
 \norm{\Pi_\sigma d_{b,x}}_{L^2(\R_x\times\R_\lambda;\C)}^2
 &=2\pi\int_0^\infty\norm{\Pi_\sigma(\bar b(\cdot)b(\cdot+r))}_{L^2(\R_\lambda;\C)}^2\dd r .\label{dbProjection}
\end{align}
In \eqref{dbNorm}, the change of variables $s=\lambda+r$ gives the half-plane
$\lambda<s$. By symmetry the integral of $|b(\lambda)b(s)|^2$ over this half-plane
is half its integral over $\R^2$. In \eqref{dbProjection}, the projection $\Pi_\sigma$
acts in $\lambda$ and commutes with the Fourier transform in $r$.

\begin{defi}\label{InverseDef}
Let $b\in L^2(\Rp)$ and $\sigma\in\{-1,1\}$. Suppose $\Id+\sigma\Pi_\sigma\K_{b,x}^{>}$ is
invertible on $\Ran\Pi_\sigma$ for every $x\in\R$, with inverse bounded uniformly in $x$.
For a.e. $x$ set
\begin{align}
 h_{\sigma,x}(b)&=(\Id+\sigma\Pi_\sigma\K_{b,x}^{>})^{-1}\Pi_\sigma d_{b,x},\label{Defhreal}\\
 \mathcal I_\sigma(b)(x)&=(\F_0^{-1}b)(x)
 -\frac{\sigma}{\sqrt{2\pi}}\int_0^\infty e^{ixr}b(r)h_{\sigma,x}(b)(r)\dd r .\label{InverseFormula}
\end{align}
\end{defi}
The inverse in \eqref{Defhreal} depends continuously on $x$ in operator norm by \eqref{HSDiff}. Hence
$h_{\sigma,x}(b)$ is measurable in $x$ with values in $L^2(\R_\lambda)$ and belongs to $L^2(\R_x\times\R_\lambda)$ by
\eqref{dbNorm}. For almost every $x$ the integrand in \eqref{InverseFormula} has $L^1(\Rp)$ norm at most
$\norm b_{L^2(\Rp;\C)}\norm{h_{\sigma,x}(b)}_{L^2(\R_\lambda;\C)}$. Thus
\eqref{InverseFormula} defines $\mathcal I_\sigma(b)$ in $L^2(\R_x)$.
The inclusion $\mathcal I_\sigma(b)\in L^2_+$ for
$\norm b_{L^2(\Rp;\C)}^2<2\pi$ will follow from the surjectivity of $w_\sigma$
in the proof of Theorem~\ref{MainThmScat}.

\begin{prop}\label{InverseProp}
Let $0\le m<2\pi$ and $\sigma\in\{-1,1\}$. For $b,c\in L^2(\Rp)$ with
$\norm b_{L^2(\Rp;\C)}^2,\norm c_{L^2(\Rp;\C)}^2\le m$, we have
\begin{equation}\label{InverseLip}
 \norm{\mathcal I_\sigma(b)-\mathcal I_\sigma(c)}_{L^2(\R;\C)}\le L_m\norm{b-c}_{L^2(\Rp;\C)} .
\end{equation}
For $q\in\mathcal B_{\sqrt m}^+$, let $u_q$ be the solution of \eqref{CMdNLSfocu} with $u_q(0)=q$
given by~\cite[Theorems~1.4 and~1.6]{KillLV2311}. Then we have
\begin{equation}\label{BoundarySolution}
 u_q(t)=\mathcal I_\sigma(e^{-it\lambda^2}w_\sigma(q))\quad\text{in }L^2,\qquad t\in\R .
\end{equation}
The estimate \eqref{InverseLip} admits the following generalization.
Let $m\ge0$ and let $b,c\in L^2(\Rp)$ satisfy
$\norm b_{L^2(\Rp;\C)}^2,\norm c_{L^2(\Rp;\C)}^2\le m$.
If the inverses in \eqref{Defhreal} for $b$ and $c$ exist for every $x\in\R$
and their operator norms on $\Ran\Pi_\sigma$ are bounded by $N$ uniformly in $x$, then we have
\begin{equation}\label{GeneralLip}
 \norm{\mathcal I_\sigma(b)-\mathcal I_\sigma(c)}_{L^2(\R;\C)}
 \le L(m,N)\norm{b-c}_{L^2(\Rp;\C)},\qquad
 L(m,N):=1+\frac{3}{\sqrt2}\,mN+m^2N^2.
\end{equation}
\end{prop}
\begin{proof}
\step{1} We first prove \eqref{GeneralLip}. By \eqref{Defhreal} and \eqref{dbNorm},
$\norm{h_{\sigma,x}(c)}_{L^2(\R_x\times\R_\lambda;\C)}\le N\sqrt\pi\,m$.
As in the proof of \eqref{bqLip}, Plancherel's identity and \eqref{HSDiff} give
\[
 \norm{d_{b,x}-d_{c,x}}_{L^2(\R_x\times\R_\lambda;\C)}
 =\sqrt{2\pi}\,\norm{\K_b^{>}-\K_c^{>}}_{\HS(L^2(\R;\C))}
 \le 2\sqrt{\pi m}\,\norm{b-c}_{L^2(\Rp;\C)} .
\]
Since $\K_{b,x}^{>}=\K_{e^{ix\cdot}b}^{>}$, the operator norm of
$\K_{b,x}^{>}-\K_{c,x}^{>}$ is at most $\sqrt{2m}\,\norm{b-c}_{L^2(\Rp;\C)}$
uniformly in $x$. Subtracting the equations for $h_{\sigma,x}(b)$ and $h_{\sigma,x}(c)$ gives
\[
 \norm{h_{\sigma,x}(b)-h_{\sigma,x}(c)}_{L^2(\R_x\times\R_\lambda;\C)}
 \le N\bigl(2\sqrt{\pi m}+\sqrt{2m}\,N\sqrt\pi\,m\bigr)\norm{b-c}_{L^2(\Rp;\C)} .
\]
By Cauchy--Schwarz in \eqref{InverseFormula} the difference of the integrals, including
$1/\sqrt{2\pi}$, is bounded in $L^2(\R_x)$ by
\[
 \frac1{\sqrt{2\pi}}\left(\norm{b-c}_{L^2(\Rp;\C)}\norm{h_{\sigma,x}(c)}_{L^2(\R_x\times\R_\lambda;\C)}
 +\sqrt m\,\norm{h_{\sigma,x}(b)-h_{\sigma,x}(c)}_{L^2(\R_x\times\R_\lambda;\C)}\right).
\]
Combining these estimates with the unitarity of $\F_0$ gives \eqref{GeneralLip}.
Henceforth let $0\le m<2\pi$. By Lemma~\ref{VolterraLem} we may take $N=C_m$,
so \eqref{InverseLip} follows from $L(m,C_m)=L_m$.

\step{2} Let $q\in\Sch_{\ge0}\cap\mathcal B_{\sqrt m}^+$ and take $b$ as in \eqref{DataAndPhase}.
For $y>0$ let $\dd\mu_y(\eta)=\frac{y}{\pi(y^2+\eta^2)}\dd\eta$.
Since $\int_\R e^{-i\eta(s-\lambda)}\dd\mu_y(\eta)=e^{-y(s-\lambda)}$ for $s>\lambda$,
it follows from \eqref{DefKbz} that
\[
 \K_{b,x+iy}^{>}=\int_\R\K_{e^{i(x-\eta)\cdot}b}^{>}\dd\mu_y(\eta)
\]
in Hilbert--Schmidt norm. Since $\norm b_{L^2(\Rp;\C)}^2=M(q)\le m$, we may apply
Remark~\ref{AveragedVol} with $a=e^{ix\cdot}b$, $\VolP=\Pi_\sigma$, $\varsigma=\sigma$
and $\kappa={>}$. Thus the operator in \eqref{SpectralFred} is invertible on $\Ran\Pi_\sigma$
with inverse norm at most $C_m$ for every $x\in\R$ and $y>0$.
To pass to the limit in \eqref{SpectralFred}, we observe that
\[
 \sup_{x\in\R}\norm{\K_{b,x+iy}^{>}-\K_{b,x}^{>}}_{\HS(L^2(\R_\lambda;\C))}^2
 =\int_{\lambda<s}|b(\lambda)b(s)|^2(1-e^{-y(s-\lambda)})^2\dd\lambda\dd s
 \longrightarrow0\quad(y\to0^+).
\]
Recall that $b$ is extended by zero to $(-\infty,0)$. For the right-hand side
of \eqref{SpectralFred}, Plancherel's identity in $x$ gives
\[
 \norm{d_{b,\cdot+iy}-d_{b,\cdot}}_{L^2(\R_x\times\R_\lambda;\C)}^2
 =2\pi\int_0^\infty |e^{-yr}-1|^2
 \norm{\bar b(\cdot)b(\cdot+r)}_{L^2(\R_\lambda;\C)}^2\dd r
 \longrightarrow0\quad(y\to0^+),
\]
where the limit follows from \eqref{dbNorm} and dominated convergence.
Subtracting the equations for $h_{x+iy}$ and $h_{\sigma,x}(b)$, we obtain
\[
 \begin{aligned}
 &\norm{h_{x+iy}-h_{\sigma,x}(b)}_{L^2(\R_x\times\R_\lambda;\C)}\\
 &\quad\le C_m\Big(\norm{d_{b,x+iy}-d_{b,x}}_{L^2(\R_x\times\R_\lambda;\C)}\\
 &\qquad\quad +\sup_{x\in\R}\norm{\K_{b,x+iy}^{>}-\K_{b,x}^{>}}_{\HS(L^2(\R_\lambda;\C))}\norm{h_{\sigma,x}(b)}_{L^2(\R_x\times\R_\lambda;\C)}\Big)\to0 .
 \end{aligned}
\]
Since $e^{-yr}b(r)\to b(r)$ in $L^2(\Rp)$, Cauchy--Schwarz as in Step~{\romannumeral 1} gives convergence
in $L^2(\R_x)$ on the right of \eqref{PoissonCorrection}. Applying \eqref{BdryPoisson} to both terms on the
left yields \eqref{BoundarySolution}.

\step{3} We now pass to the limit in the reconstruction formula \eqref{BoundarySolution}.
Given $q\in\mathcal B_{\sqrt m}^+$, approximate $\widehat q$ in $L^2(\Rp)$ by functions
in $\mathcal C_c^\infty(\Rp)$, rescaling if necessary so that the corresponding
initial data $q_n$ belong to $\Sch_{\ge0}\cap\mathcal B_{\sqrt m}^+$.
For each fixed $t$, the left-hand side of \eqref{BoundarySolution} for $q_n$ converges
to $u_q(t)$ in $L^2_+$ by continuity of the flow~\cite[Theorems~1.4 and~1.6]{KillLV2311}.
On the right, the $L^2$ estimates \eqref{LipDirect} and \eqref{InverseLip} suffice,
since multiplication by $e^{-it\lambda^2}$ is unitary. This proves \eqref{BoundarySolution}
for $q$. Applying the same two estimates to \eqref{BoundarySolution} for
$p,q\in\mathcal B_{\sqrt m}^+$ gives \eqref{UniformFlowIntro}.
\end{proof}

\section{Scattering at and below the Mass Threshold}\label{SectScat}
In Subsection~\ref{SubBelow} we use the reconstruction formula \eqref{BoundarySolution}
to prove Theorem~\ref{MainThmScat}. The constant $C_m$ in \eqref{VolBound} tends to
infinity as $m\to2\pi^-$. To prove Theorem~\ref{MainThmCritical} in
Subsection~\ref{SubCritical}, we first obtain an estimate for the inverse which is
uniform in $x$ and $t$ for each fixed spectral datum of mass $2\pi$.
In Subsection~\ref{SubFurther} we prove Corollary~\ref{CorRateIntro} and extend the
trajectories defined by \eqref{GalileanExtension} to all data in $L^2(\R;\C)$ of mass
less than $2\pi$. For $H^1$ data, these trajectories solve \eqref{CMdNLSfocu} in distributions.

\subsection{Scattering and Wave Operators below the Threshold}\label{SubBelow}

We now prove Theorem~\ref{MainThmScat}, starting with the limits in \eqref{BothLimits}.
\par\nopagebreak[4]
\begin{proof}[\normalfont\bfseries\proofanchor{MainThmScat}Proof of Theorem~\ref{MainThmScat}]
\textbf{Step \romannumeral 1}. \textit{Scattering in both time directions.}
Fix $0\le m<2\pi$, $q=u_0\in\mathcal B_{\sqrt m}^+$ and $\sigma\in\{-1,1\}$. As in
\eqref{DataAndPhase}, put $w=w_\sigma(q)$, $v_\sigma=\F_0^{-1}(w)$ and
$b(\lambda)=e^{-it\lambda^2}w(\lambda)$. By the definition in \eqref{InverseFormula}, formula~\eqref{BoundarySolution}
and Lemma~\ref{VolterraLem}, we obtain
\begin{equation}\label{DifferenceFree}
 \norm{u_q(t)-e^{it \partial_x^2}(v_\sigma)}_{L^2(\R;\C)}
 \le\frac{C_m\norm w_{L^2(\Rp;\C)}}{\sqrt{2\pi}}\norm{\Pi_\sigma d_{b,x}}_{L^2(\R_x\times\R_\lambda;\C)}.
\end{equation}
For $r>0$ set $F_r[w](\lambda)=\overline{w(\lambda)}w(\lambda+r)$. By \eqref{dbNorm},
$\int_0^\infty\norm{F_r[w]}_{L^2(\R_\lambda;\C)}^2\dd r=\norm w_{L^2(\Rp;\C)}^4/2$. Thus $F_r[w]\in L^2(\R_\lambda)$ for almost every $r>0$. For each such $r$, Plancherel's identity gives
\begin{equation}
 \begin{aligned}
 \norm{\Pi_\sigma(\bar b(\cdot)b(\cdot+r))}_{L^2(\R_\lambda;\C)}^2
 &= \norm{\Pi_\sigma(e^{-2itr\cdot}F_r[w])}_{L^2(\R_\lambda;\C)}^2\\
 &= \int_{\sigma(\eta-2tr)>0}|(\F_0(F_r[w]))(\eta)|^2\dd\eta
 \longrightarrow0\quad(\sigma t\to+\infty).\label{TailIdentity}
 \end{aligned}
\end{equation}
Indeed, the factor $e^{-itr^2}$ has modulus one, while
$\F_0(e^{-2itr\cdot}F_r[w])(\eta)=(\F_0(F_r[w]))(\eta+2tr)$.
The integral in \eqref{TailIdentity} is bounded by $\norm{F_r[w]}_{L^2(\R_\lambda;\C)}^2$,
which is integrable in $r>0$. Dominated convergence in \eqref{dbProjection}, followed
by \eqref{DifferenceFree}, gives \eqref{BothLimits}. Unitarity of $e^{it\partial_x^2}$ gives uniqueness.
By \eqref{DistDiag}, $\F_0v_\sigma=w_\sigma(q)=\F_q^{-\sigma}q$, which proves \eqref{JostToStatesIntro}.
The relation $w_+(q)=\Gamma_q w_-(q)$ and \eqref{GammaPhase} now give \eqref{ScatOperatorMain}.

\step{2} \textit{The wave operators.}
The mappings $\mathcal S_\sigma:q\mapsto\F_0^{-1}\bigl(w_\sigma(q)\bigr)$ preserve mass. The upper bound in
\eqref{BilipStates} follows from \eqref{LipDirect}. Evaluating \eqref{BoundarySolution} at $t=0$ gives
$\mathcal I_\sigma(w_\sigma(q))=q$, so \eqref{InverseLip} gives the lower bound. In particular
$w_\sigma(\mathcal B_{\sqrt m}^+)$ is closed in $L^2(\Rp)$.

\smallskip
To identify the scattering states of $u_q(s+\cdot)$ for $s\in\R$, we first verify the group property.
Take the solutions $u_n$ of Section~\ref{PrelimSect2} with $u_n(0)\to q$ in $L^2_+$.
By~\cite[Theorem~2.1 and Lemma~C.1]{GerLenz22CPAM}, we have $u_n(s)\in\bigcap_{k\ge0}H^k_+$
and $xu_n(s)\in L^2$. Moreover, $u_n(s)\to u_q(s)$ in $L^2_+$ and
$\sup_n M(u_n(s))=\sup_n M(u_n(0))<2\pi$. By~\cite[Proposition~2.1]{GerLenz22CPAM},
the smooth solution with initial datum $u_n(s)$ is $u_n(s+\cdot)$.
Applying~\cite[(5.1) and Theorem~5.3]{KillLV2311} to these data and passing to the
limit on compact time intervals, we obtain $u_{u_q(s)}(t)=u_q(s+t)$.
By \eqref{BothLimits}, the scattering state of $u_q(s+\cdot)$ as $\sigma t\to+\infty$
is $e^{is\partial_x^2}(v_\sigma)$. Its uniqueness gives
\begin{equation}\label{TimeEvolution}
 w_\sigma(u_q(s))=e^{-is\lambda^2}w_\sigma(q)\quad\text{in }L^2(\Rp),\qquad s\in\R .
\end{equation}

\smallskip
We now prove surjectivity. By the phase relation proved in Step~{\romannumeral 1},
the transformation
\[
 f\longmapsto \left[\lambda\longmapsto
 \exp\left(i\int_0^\lambda|f(\eta)|^2\dd\eta\right)f(\lambda)\right]
\]
maps $w_-(q)$ to $w_+(q)$. It preserves the modulus of $f$, so replacing $i$ by $-i$
gives its inverse on the entire closed ball of radius $\sqrt m$ in $L^2(\Rp)$.
It suffices to show that every $f$ in this ball belongs to $w_-(\mathcal B_{\sqrt m}^+)$.
Put $v=\F_0^{-1}f$. For $t<0$ we follow the free evolution of $v$ to time $t$,
then the flow of \eqref{CMdNLSfocu} from $t$ to $0$. More precisely, put
$q_t=e^{it\partial_x^2}(v)$ and $p_t=u_{q_t}(-t)$. Both data belong to
$\mathcal B_{\sqrt m}^+$ by conservation of mass. By \eqref{TimeEvolution}, we have
\[
 w_-(p_t)-f=e^{it\lambda^2}\bigl(w_-(q_t)-\F_0 q_t\bigr).
\]
Thus, to prove that $w_-(p_t)\to f$ in $L^2(\Rp)$ as $t\to-\infty$, it suffices to show that
\begin{equation}\label{ApproxFree}
 \lim_{t\to-\infty}\norm{w_-(q_t)-\F_0 q_t}_{L^2(\Rp;\C)}=0 .
\end{equation}
For a.e. $\lambda>0$, we first apply Cauchy--Schwarz in \eqref{DirectDiff} and use
$\norm{h^+_{q_t,\lambda}}_{L^2(\R;\C)}\le C_m\sqrt m$ by \eqref{JostBounds}.
By \eqref{Defbq}, $b_{q_t,-}\in L^2(\R_\lambda\times\R_x)$. Thus, after squaring
and integrating over $\lambda>0$, we may extend the integral on the right-hand
side to the whole $\lambda$-axis. Here $\Pi$ acts on $x$ and
hence commutes with the Fourier transform in $r$. Recalling that
$\mathfrak I_-=(0,+\infty)$ and applying Plancherel's identity in $r$, we obtain
\begin{equation}\label{DirectTail}
 \begin{aligned}
 \norm{w_-(q_t)-\F_0 q_t}_{L^2(\Rp;\C)}^2
 &\le\frac{mC_m^2}{2\pi}\int_\R\norm{\Pi b_{q_t,-}(\lambda,\cdot)}_{L^2(\R;\C)}^2\dd\lambda\\
 &=mC_m^2\int_0^\infty\norm{\Pi(\overline{q_t(\cdot)}q_t(\cdot+r))}_{L^2(\R;\C)}^2\dd r .
 \end{aligned}
\end{equation}
Let $\xi$ be dual to $x$ and set $F_\xi[f](k)=\overline{f(k)}f(k+\xi)$ for
shifts of either sign. By the Fourier convolution formula, we have
\begin{align*}
 \F_0\bigl(\overline{q_t(\cdot)}q_t(\cdot+r)\bigr)(\xi)
 &=\frac1{\sqrt{2\pi}}\int_\R
 e^{ir(k+\xi)-it((k+\xi)^2-k^2)}\overline{f(k)}f(k+\xi)\dd k\\
 &=e^{ir\xi-it\xi^2}\bigl(\F_0(F_\xi[f])\bigr)(2t\xi-r).
\end{align*}
These identities hold first for $v\in\Sch_{\ge0}$. To pass to the limit in
$L^2(\R_\xi\times\R_r)$, observe that for $a,b\in L^2$ we have
\[
 \int_{\R^2}|\overline{a(k)}b(k+\xi)|^2\dd k\dd \xi
 =\norm a_{L^2(\R;\C)}^2\norm b_{L^2(\R;\C)}^2 .
\]
Applying this identity to the difference in each factor gives continuity of both
$(x,r)\mapsto\overline{q_t(x)}q_t(x+r)$ and $(k,\xi)\mapsto F_\xi[f](k)$ in their respective
$L^2$ spaces as $v$ varies in $L^2_+$. The Fourier transform $\F_0$ is unitary
in either variable $x$ or $k$, and $(\xi,r)\mapsto(\xi,2t\xi-r)$ preserves
Lebesgue measure. Thus the identities extend to all $v\in L^2_+$ by density.
Since $\Pi$ retains the nonnegative frequencies, setting $\eta=2t\xi-r$ gives
\[
 \int_0^\infty\norm{\Pi(\overline{q_t(\cdot)}q_t(\cdot+r))}_{L^2(\R;\C)}^2\dd r
 =\int_0^\infty\int_{-\infty}^{2t\xi}
 \bigl|(\F_0(F_\xi[f]))(\eta)\bigr|^2\dd\eta\dd\xi .
\]
The inner integral is precisely the one in \eqref{TailIdentity} with $r=\xi$,
$w=f$ and $\sigma=-1$. By dominated convergence, the right-hand side tends to
zero as $t\to-\infty$. In view of \eqref{DirectTail}, this proves \eqref{ApproxFree} and hence
$w_-(p_t)\to f$ in $L^2(\Rp)$.
Since $w_-(\mathcal B_{\sqrt m}^+)$ is closed, it contains $f$. By the preceding
reduction, both $\mathcal S_-$ and $\mathcal S_+$ map $\mathcal B_{\sqrt m}^+$ onto itself.
For any $b$ in the above spectral ball, choose $q\in\mathcal B_{\sqrt m}^+$
such that $w_\sigma(q)=b$. Taking $t=0$ in \eqref{BoundarySolution}, we obtain
$\mathcal I_\sigma(b)=q\in L^2_+$ and hence $w_\sigma(\mathcal I_\sigma(b))=b$.
It follows that $\mathcal S_\sigma^{-1}(v)=\mathcal I_\sigma(\F_0 v)$
for every $v\in L^2_+$ with $M(v)<2\pi$.

\smallskip
We can now write both wave operators as strong limits. For $v\in\mathcal B_{\sqrt m}^+$,
put $q=\mathcal S_\sigma^{-1}(v)$. Combining the group property with the uniform
estimate \eqref{UniformFlowIntro} established in Step~{\romannumeral 3} of the proof
of Proposition~\ref{InverseProp}, we obtain
\[
 \norm{u_{e^{it\partial_x^2}(v)}(-t)-q}_{L^2(\R;\C)}
 \le L_m^2\norm{e^{it\partial_x^2}(v)-u_q(t)}_{L^2(\R;\C)} .
\]
Thus \eqref{BothLimits} gives
\[
 \mathcal S_\sigma^{-1}(v)=\lim_{\sigma t\to+\infty}u_{e^{it\partial_x^2}(v)}(-t)
 \quad\text{in }L^2_+ .
\]
In particular, $p_t\to\mathcal S_-^{-1}(v)$ as $t\to-\infty$.

\step{3} \textit{Real analyticity.}
We regard the complex Hilbert spaces in this step as real Banach spaces.
For fixed $\sigma$, denote by $\mathsf{A}_y(a)$ the operator on the left of \eqref{JostFred}
corresponding to $h^{-\sigma}_{q,\lambda}$, or the operator inverted in \eqref{Defhreal}.
For \eqref{JostFred}, $a=q\in L^2_+$ and the parameter $y=\lambda$ ranges over
$J=(0,+\infty)$. The operators act on $H=L^2_+$. For \eqref{Defhreal}, $a=b\in L^2(\Rp)$
and $y=x$ ranges over $J=\R$. In this case $H=\Ran\Pi_\sigma$.
We equip the space $\mathcal C_b(J;\mathcal L(H))$ of bounded continuous families
of bounded operators on $H$ with the norm $\sup_{y\in J}\norm{\mathsf{A}_y}_{\op}$.
By \eqref{TwoK} and \eqref{HSDiff}, $a\mapsto(\mathsf{A}_y(a))_{y\in J}$ is a continuous
polynomial in this norm. For $a_0$ of squared norm less than $2\pi$,
formula~\eqref{VolBound} gives a uniform bound for $\mathsf{A}_y(a_0)^{-1}$. Hence, for $a$ sufficiently
close to $a_0$, we have
\[
 \sup_{y\in J}\norm{\mathsf{A}_y(a_0)^{-1}\bigl(\mathsf{A}_y(a)-\mathsf{A}_y(a_0)\bigr)}_{\op}<1 .
\]
The Neumann series in the same norm proves real analyticity of
$a\mapsto (\mathsf{A}_y(a)^{-1})_{y\in J}$. For $s=2$ or $s=\infty$, pointwise action defines
a continuous bilinear map from $\mathcal C_b(J;\mathcal L(H))\times L^s(J;H)$
to $L^s(J;H)$, since for every such family $(\mathsf{A}_y)_{y\in J}$ we have
\[
 \norm{y\mapsto\mathsf{A}_y g(y)}_{L^s(J;H)}
 \le \Bigl(\sup_{y\in J}\norm{\mathsf{A}_y}_{\op}\Bigr)\norm g_{L^s(J;H)} .
\]

\smallskip
Since $q\mapsto\Pi(\bar q e_\lambda)$ is real linear and bounded from $L^2_+$ into
$L^\infty(\Rp;L^2(\R_x))$, formula~\eqref{JostFred} gives real analyticity of
$q\mapsto h^{-\sigma}_{q,\lambda}$ with values in this space. By \eqref{Defbq} and \eqref{bqNorm},
$q\mapsto b_{q,\sigma}$ is a continuous quadratic map into $L^2(\R_\lambda\times\R_x)$.
By Cauchy--Schwarz in $x$, the pairing in \eqref{DirectDiff} is continuous from
$L^2(\Rp\times\R_x)\times L^\infty(\Rp;L^2(\R_x))$ to $L^2(\Rp)$.
Thus $w_\sigma$ and $\mathcal S_\sigma=\F_0^{-1}\circ w_\sigma$ are real analytic.

\smallskip
Similarly, $b\mapsto d_{b,x}$ is a continuous quadratic map into
$L^2(\R_x\times\R_\lambda)$ by \eqref{dbNorm}. Hence \eqref{Defhreal} gives real
analyticity of $b\mapsto h_{\sigma,x}(b)$ with values in the same space.
By Cauchy--Schwarz in $r$, the bilinear map
\[
 (b,h)\longmapsto\left(x\mapsto\int_0^\infty e^{ixr}b(r)h(x,r)\dd r\right)
\]
is continuous from $L^2(\Rp)\times L^2(\R_x\times\R_r)$ to $L^2(\R_x)$.
Taking $h(x,\cdot)=h_{\sigma,x}(b)$ in this map, we deduce from \eqref{InverseFormula}
that $\mathcal I_\sigma$ is real analytic with values in $L^2(\R_x)$.
By Step~{\romannumeral 2}, $\Pi\mathcal I_\sigma=\mathcal I_\sigma$ on the open ball of
radius $\sqrt{2\pi}$ in $L^2(\Rp)$. Since $\Pi:L^2\to L^2_+$ is bounded,
$\mathcal I_\sigma$ is real analytic with values in $L^2_+$, and so is
$\mathcal S_\sigma^{-1}=\mathcal I_\sigma\circ\F_0$.
This completes the \hyperlink{proof.MainThmScat}{proof} of Theorem~\ref{MainThmScat}.
\end{proof}

\begin{rem}\label{InhomogeneousJost}
Let $0\le m<2\pi$, $q\in L^1\cap\mathcal B_{\sqrt m}^+$ and $v_+=\mathcal S_+(q)$.
By \eqref{JostToStatesIntro} we have $\widehat{v_+}=\sqrt{2\pi}\,\F_q^-q$ on $\Rp$.
We use the continuous representative given by \eqref{DistFDef}, which is well defined
by the continuity of $e_{-\lambda}\Psi_\lambda^-$ in $L^\infty$ and dominated convergence.
The inhomogeneous Jost solutions $\mathsf{M}_{q,\lambda}^\pm$ have the normalization
of~\cite[(9.4)]{SunZhao2026} and are denoted by $m_0(\cdot,\lambda\pm i0)$
in~\cite[(6.4)]{FrankRead2025}. Their existence and uniqueness under the present
assumptions follow from Lemma~\ref{ResolventJump}. Taking $f=q$ in the proof of
\eqref{GeneralJump} gives $-ic=\widehat{v_+}(\lambda)$ for the coefficient $c$ of $\Psi_\lambda^-$.
Thus for every $\lambda>0$ we have
\begin{equation}\label{JumpOutgoing}
 \mathsf{M}_{q,\lambda}^+-\mathsf{M}_{q,\lambda}^-=i\widehat{v_+}(\lambda)\Psi_\lambda^- .
\end{equation}
\end{rem}

\subsection{Solitary Waves and Asymptotic Completeness at Mass \texorpdfstring{$2\pi$}{2π}}\label{SubCritical}

We first prove an estimate for the inverse in \eqref{Defhreal} which is uniform in
both $x$ and $t$ for each fixed spectral datum $w$ of mass $2\pi$.

\begin{lem}\label{EndpointInverse}
Fix $w\in L^2(\Rp)$ with $\norm w_{L^2(\Rp;\C)}^2=2\pi$ and $\sigma\in\{-1,1\}$.
For every $(x,t)\in\R^2$, put $b(\lambda)=e^{-it\lambda^2}w(\lambda)$. Then
$\Id+\sigma\Pi_\sigma\K_{b,x}^{>}$ is invertible on $L^2(\R_\lambda)$, and its inverse satisfies the uniform bound
\begin{equation}\label{EndpointInv}
 N_\sigma(w):=\sup_{(x,t)\in\R^2}
 \norm{(\Id+\sigma\Pi_\sigma\K_{e^{-it\lambda^2}w,x}^{>})^{-1}}_{L^2(\R_\lambda;\C)\to L^2(\R_\lambda;\C)}<\infty .
\end{equation}
\end{lem}
\begin{proof}
\step{1} Put $\VolP=\Pi_\sigma$. For $g\in L^2(\R_\lambda)$,
the equation $(\Id+\sigma \VolP\K_{b,x}^{>})h=g$ is equivalent to
\[
 (\Id-\VolP)h=(\Id-\VolP)g,\qquad
 (\Id+\sigma \VolP\K_{b,x}^{>})\VolP h=\VolP g-\sigma \VolP\K_{b,x}^{>}(\Id-\VolP)g .
\]
Since $\K_{b,x}^{>}=\K_{e^{ix\cdot}b}^{>}$ and $b$ is extended by zero to $(-\infty,0)$,
Lemma~\ref{VolterraLem} gives a unique $\VolP h\in\Ran \VolP$. The inverse on $L^2(\R_\lambda)$
depends continuously on $(x,t)$ in operator norm by \eqref{HSDiff}.

\smallskip
Suppose that \eqref{EndpointInv} fails. By continuity there exists a sequence $(x_j,t_j)$
along which the inverse norms tend to infinity and $R_j=(x_j^2+t_j^2)^{1/2}\to\infty$.
Define the unitary operator $\mathbf E_{x,t}$ on $L^2(\R_\lambda)$ by
\[
 (\mathbf E_{x,t}h)(\lambda)=e^{ix\lambda-it\lambda^2}h(\lambda).
\]
We work on the whole space since $\mathbf E_{x,t}$ need not preserve $\Ran \VolP$.
As $\K_{b,x}^{>}=\mathbf E_{x,t}^*\K_w^{>}\mathbf E_{x,t}$, it suffices to show
that, along a subsequence, $\Id+\sigma \mathbf E_{x_j,t_j}\Pi_\sigma \mathbf E_{x_j,t_j}^*\K_w^{>}$
converges in operator norm to an invertible operator.

\step{2} We first prove strong convergence of the conjugated projections.
Passing to a subsequence we may assume
$(x_j,t_j)/R_j\to(\alpha,\beta)$, $\alpha^2+\beta^2=1$. We identify each bounded measurable
function with the corresponding multiplication operator on $L^2(\R_\lambda)$. Set
$\chi(\lambda)=\ind_{\{\sigma(2\beta\lambda-\alpha)>0\}}$.
More precisely, we will show that
\begin{equation}\label{ProjectionLimit}
 \mathbf E_{x_j,t_j}\Pi_\sigma \mathbf E_{x_j,t_j}^*\longrightarrow\chi
 \quad\text{strongly on }L^2(\R_\lambda).
\end{equation}
Fix $\varphi\in\mathcal C_c^\infty(\R)$ with $2\beta\lambda-\alpha\ge\delta>0$ on its support. For
$\eta<0$ the phase $\Phi_j(\lambda)=t_j\lambda^2-(x_j+\eta)\lambda$ satisfies $\Phi_j'\ge\delta
R_j/2+|\eta|$ there for all large $j$. Set $c_\delta=\min(1,\delta/2)$.
Integrating by parts and using $|\Phi_j''|\le 2R_j$, we obtain
\[
 \left|\F_0\bigl(\mathbf E_{x_j,t_j}^*\varphi\bigr)(\eta)\right|
 \le\frac{c_\delta^{-1}\norm{\varphi'}_{L^1(\R_\lambda;\C)}+2c_\delta^{-2}\norm{\varphi}_{L^1(\R_\lambda;\C)}}
 {\sqrt{2\pi}(R_j+|\eta|)} .
\]
Since $\int_{-\infty}^0(R_j+|\eta|)^{-2}\dd\eta=R_j^{-1}$ and $\mathbf E_{x_j,t_j}$ is unitary, we obtain
\[
 \mathbf E_{x_j,t_j}\Pi_-\mathbf E_{x_j,t_j}^*\varphi\longrightarrow0,\qquad
 \mathbf E_{x_j,t_j}\Pi_+\mathbf E_{x_j,t_j}^*\varphi\longrightarrow\varphi\qquad\text{in }L^2(\R_\lambda).
\]
If $2\beta\lambda-\alpha\le-\delta$ on the support of $\varphi$, the estimate for
$\eta>0$ with $-\Phi_j'$ in place of $\Phi_j'$ gives the same conclusions with
$\Pi_+$ and $\Pi_-$ interchanged.
As $\delta>0$ varies, these test functions span a dense subspace of $L^2(\R_\lambda)$
since $2\beta\lambda-\alpha$ vanishes at most at one point. The conjugated projections
are contractions, which proves \eqref{ProjectionLimit}.

\step{3} Composing on the right in \eqref{ProjectionLimit} with the compact operator $\K_w^{>}$
gives convergence in operator norm by finite-rank approximation. It remains to invert
$\Id+\sigma\chi\K_w^{>}$. Multiplication by $\chi$ preserves the order of integration in
the Volterra kernel. More precisely, for any measurable $0\le\chi\le1$ and $n\ge1$,
the absolute value of the kernel of
$(\chi\K_w^{>})^n$ does not exceed
\[
 \ind_{\{\lambda<s\}}|w(\lambda)w(s)|
 \frac1{(n-1)!}\left(\int_\lambda^s|w(r)|^2\dd r\right)^{n-1}.
\]
Indeed, the $n-1$ intermediate variables are ordered between $\lambda$ and $s$. By \eqref{HSDiff}, the
Hilbert--Schmidt norm is at most $\norm w_{L^2(\Rp;\C)}^{2n}/(\sqrt2(n-1)!)$. Hence $\Id+\sigma\chi\K_w^{>}$ has an
inverse given by a norm-convergent series. The inverse norms along the selected subsequence
are therefore bounded, contrary to Step~{\romannumeral 1}.
\end{proof}

We record a consequence of Lemma~\ref{EndpointInverse} for the reconstruction formula.
Fix $\sigma\in\{-1,1\}$ and $w\in L^2(\Rp)$ with $\norm w_{L^2(\Rp;\C)}^2=2\pi$.
For $j=1,2$, take $w_j\in L^2(\Rp)$ satisfying
\[
 \norm{w_j}_{L^2(\Rp;\C)}^2\le2\pi,\qquad
 \norm{w_j-w}_{L^2(\Rp;\C)}<\frac1{4\sqrt\pi\,N_\sigma(w)} .
\]
Put $b_j(t)=e^{-it\lambda^2}w_j$ and $b(t)=e^{-it\lambda^2}w$. By \eqref{HSDiff}, we obtain
\[
 \sup_{x,t\in\R}\norm{\Pi_\sigma\big(\K_{b_j(t),x}^{>}-\K_{b(t),x}^{>}\big)}_{\op}
 \le 2\sqrt\pi\,\norm{w_j-w}_{L^2(\Rp;\C)}<\frac1{2N_\sigma(w)} .
\]
For $j=1,2$, the Neumann series bounds the norm of the inverse of
$\Id+\sigma\Pi_\sigma\K_{b_j(t),x}^{>}$ on $L^2(\R_\lambda)$ by $2N_\sigma(w)$.
By Step~{\romannumeral 1} of the proof of Lemma~\ref{EndpointInverse}, its restriction
to $\Ran\Pi_\sigma$ is the inverse in \eqref{Defhreal}, with the same bound.
Applying \eqref{GeneralLip} of Proposition~\ref{InverseProp}
with $m=2\pi$ and $N=2N_\sigma(w)$, we obtain
\begin{equation}\label{LocalInverseLip}
 \sup_{t\in\R}\norm{\mathcal I_\sigma(b_1(t))-\mathcal I_\sigma(b_2(t))}_{L^2(\R;\C)}
 \le L(2\pi,2N_\sigma(w))\norm{w_1-w_2}_{L^2(\Rp;\C)} .
\end{equation}

With estimate~\eqref{LocalInverseLip} at hand, we can now prove Theorem~\ref{MainThmCritical}.

\begin{proof}[\normalfont\bfseries\proofanchor{MainThmCritical}Proof of Theorem~\ref{MainThmCritical}]
At mass $2\pi$, we shall use \eqref{LocalInverseLip} in two ways. We first take
$w=w_\sigma(q)$ to construct the solution with initial datum $q$ when $\Lax_q$
has no eigenvalues. We then take $w=\F_0 v$ to recover the initial datum from
a prescribed scattering state $v$. We postpone the proof of the last assertion on
real analytic extensions to Proposition~\ref{RealAnalyticMaps}.

\step{1} \textit{The two alternatives at mass $2\pi$.}
Let $q\in L^2_+$ satisfy $M(q)=2\pi$.

\smallskip
$(\mathbf a).$ Suppose first that $\sigma_{\pp}(\Lax_q)=\varnothing$.
Choose $q_j\in\Sch_{\ge0}$ with $M(q_j)<2\pi$ and $q_j\to q$ in $L^2_+$. For each
$\sigma\in\{-1,1\}$ put $w_j=w_\sigma(q_j)$, $w=w_\sigma(q)$ and $v_\sigma=\F_0^{-1}(w)$.
By \eqref{DistDiag} and Proposition~\ref{DirectContinuous}, $\norm w_{L^2(\Rp;\C)}^2=2\pi$ and
$w_j\to w$ in $L^2(\Rp)$. Formulas \eqref{BoundarySolution} and \eqref{LocalInverseLip} give
\[
 \sup_{t\in\R}\norm{u_{q_j}(t)-\mathcal I_\sigma(e^{-it\lambda^2}w)}_{L^2(\R;\C)}\longrightarrow0 .
\]
The limit is a continuous $L^2_+$-valued function independent of the sign and of
the approximating sequence. Denote it by $u_q$. Taking $t=0$ gives $u_q(0)=q$.
Thus \eqref{BoundarySolution} holds also for this datum. For this fixed $w$,
we deduce from \eqref{InverseFormula} and \eqref{EndpointInv} the estimate
\eqref{DifferenceFree} with $N_\sigma(w)$ in place of $C_m$.
By \eqref{TailIdentity}, the integrand in \eqref{dbProjection} tends to zero
for almost every $r>0$ and is bounded by $\norm{F_r[w]}_{L^2(\R_\lambda;\C)}^2$,
which is integrable by \eqref{dbNorm}. The dominated convergence theorem
therefore gives \eqref{BothLimits}. Formulas \eqref{JostToStatesIntro} and
\eqref{ScatOperatorMain} follow from \eqref{DistDiag} and Corollary~\ref{PhaseCor}.

\smallskip
$(\mathbf b).$ Suppose now that $\Lax_q$ has an eigenvalue $\nu\in\R$ with
eigenvector $\varphi\in H^1_+$. By \eqref{EigenMass} we have equality in the Cauchy--Schwarz
inequality. Thus $q\in\C\varphi\subset H^1_+$ and $\Lax_q q=\nu q$. Since every eigenvector
is proportional to $q$, $\nu$ is the only eigenvalue and it is simple.
Put $g(x)=e^{-i\nu x}q(x)$. Then $g\in H^1(\R;\C)\setminus\{0\}$. The eigenvalue equation gives
\begin{equation}\label{GroundStateEquation}
 Dg-g\Pi(|g|^2)=e^{-i\nu x}(\Lax_q q-\nu q)=0 .
\end{equation}
The uniqueness theorem of G\'erard and Lenzmann~\cite[Lemma~4.1]{GerLenz22CPAM}
applies to $g$ without any assumption on its Fourier support. Thus
$g(x)=e^{i\theta}\sqrt{2b}/(x-a+ib)$ for some $a,\theta\in\R$ and $b>0$.
Since $\operatorname{supp}\widehat g=\R_+$, we have
$\operatorname{supp}\widehat q=[\nu,+\infty)$, whence $\nu\ge0$.

\smallskip
Conversely, for $q$ as in \eqref{TravellingCritical}, write $q(x)=e^{i\nu x}g(x)$ with
$g(x)=e^{i\theta}b^{-1/2}Q((x-a)/b)$. Since $\Pi(|g|^2)=i/(x-a+ib)$, we have
$Dg=g\Pi(|g|^2)$ and hence
\[
 \Lax_q q=e^{i\nu x}\bigl(\nu g+Dg-g\Pi(|g|^2)\bigr)=\nu q .
\]
Scaling, translation and phase rotation of the stationary solution $Q$ give the
stationary solution $g$. Since $\nu\ge0$, the Galilean transform
$e^{i\nu x-it\nu^2}g(x-2\nu t)$ remains in $H^1_+$ and gives the classical solution
\eqref{TravellingCritical} of \eqref{CMdNLSfocu} with initial datum $q$
(see~\cite[Subsection~1.1]{GerLenz22CPAM}). We identify this solution with the limit
of subthreshold trajectories in Step~{\romannumeral 2}.

\smallskip
The mass of this wave on $[a+2\nu t-b,a+2\nu t+b]$ equals $\pi$ for every $t$.
On the other hand, for $v\in L^2$ and $f\in L^1\cap L^2$, the
free Schr\"odinger kernel gives
\begin{equation}\label{LocalFree}
 \sup_{c\in\R}\norm{e^{it \partial_x^2}(v)}_{L^2((c-b,c+b);\C)}
 \le\norm{v-f}_{L^2(\R;\C)}+\frac{\sqrt{2b}}{\sqrt{4\pi|t|}}\norm f_{L^1(\R;\C)},\quad t\ne0 .
\end{equation}
Letting $|t|\to\infty$ and then $f\to v$ in $L^2$ rules out scattering in either time direction.

\step{2} \textit{Continuous extension of the flow of \eqref{CMdNLSfocu}.}
We first consider convergence to a solitary wave on compact time intervals.
Let $q$ be as in \eqref{TravellingCritical} and denote its explicit solution by $u_q$.
Take $q_j\in\Sch_{\ge0}$ with $M(q_j)<2\pi$ and $q_j\to q$ in $L^2$. Although $q\in H^k_+$
for every $k\ge0$, the sequence $(q_j)$ need not be bounded in $H^1$. We shall use the second
estimate in \eqref{BoundTraceHt}, whose constant is independent of the potential.

\smallskip
Fix $t_j\to t$ and $z\in\C_+$. For every $\phi\in\mathcal D^{(1)}$, estimate~\eqref{LaxDiffEstimate}
gives $\Lax_{q_j}\phi\to\Lax_q\phi$ in $L^2_+$. Since
$\boldsymbol{\Theta}_{t_j}^{q_j}\phi=\G\phi+2t_j\Lax_{q_j}\phi$ on this common core,
we have $f_j=(\boldsymbol{\Theta}_{t_j}^{q_j}-z)\phi\to f=(\boldsymbol{\Theta}_t^q-z)\phi$ in $L^2_+$.
Write $\mathcal T_j=\Iplus
R_{t_j}(q_j,z)$ and $\mathcal T=\Iplus R_t(q,z)$. Since $\mathcal T_j(f_j)=\mathcal T(f)=\Iplus(\phi)$, formula~\eqref{BoundTraceHt} gives
\[
 |\mathcal T_j(f)-\mathcal T(f)|\le\sqrt{\pi/\operatorname{Im}z}\,\norm{f_j-f}_{L^2(\R;\C)} .
\]
Such $f$ form a dense subset of $L^2_+$ by the core property of $\mathcal D^{(1)}$ and
Lemma~\ref{TraceHt}. The uniform bound in \eqref{BoundTraceHt} thus gives
$\mathcal T_j(f)\to\mathcal T(f)$ for every $f\in L^2_+$, whence $\mathcal T_j(q_j)\to\mathcal T(q)$.

\smallskip
The solitary wave $u_q$ and the smooth solutions $u_{q_j}$ all belong to
$\mathcal C(\R;H^3_+)$. Applying \eqref{PhysicalEF} to these solutions, we obtain
\[
 2\pi i\,\Pz(u_q(t))=\mathcal T(q),\qquad
 2\pi i\,\Pz(u_{q_j}(t_j))=\mathcal T_j(q_j).
\]
It follows from the convergence just proved that
\begin{equation}\label{WeakEnd}
 \Pz(u_{q_j}(t_j))\longrightarrow\Pz(u_q(t)),\qquad z\in\C_+ .
\end{equation}
These functionals separate the elements of $L^2_+$ by \eqref{BdryPoisson}. Their Riesz representatives
therefore span a dense subspace. Mass conservation gives boundedness and convergence of the norms to
$\norm q_{L^2(\R;\C)}$. Thus \eqref{WeakEnd} first implies weak convergence, and then strong convergence, of
$u_{q_j}(t_j)$ to $u_q(t)$. This proves convergence in $\mathcal C([-T,T];L^2_+)$ for every $T>0$.
Otherwise, after passing to a subsequence, we could find $t_j\to t$ in $[-T,T]$
such that $\norm{u_{q_j}(t_j)-u_q(t_j)}_{L^2(\R;\C)}\ge\varepsilon>0$.
But $u_{q_j}(t_j)\to u_q(t)$ by the preceding argument and $u_q(t_j)\to u_q(t)$ by continuity.

\smallskip
Fix $T>0$. We have shown that at each $p\in\mathcal B_{\sqrt{2\pi}}^+$, every
sequence of data in $\Sch_{\ge0}$ of mass less than $2\pi$ converging to $p$ in $L^2_+$ gives the same
limit $u_p$ in $\mathcal C([-T,T];L^2_+)$. To prove continuity, let $p_j\to p$
in this ball. For each fixed $j$, apply this assertion at $p_j$ and choose one
term $q_j\in\Sch_{\ge0}$ of an approximating sequence with $M(q_j)<2\pi$ such that
\[
 \norm{q_j-p_j}_{L^2(\R;\C)}+\sup_{|s|\le T}\norm{u_{q_j}(s)-u_{p_j}(s)}_{L^2(\R;\C)}<1/j .
\]
Now $q_j\to p$, so the same assertion at $p$ gives $u_{q_j}\to u_p$ in
$\mathcal C([-T,T];L^2_+)$. The triangle inequality yields $u_{p_j}\to u_p$ in
this space. Density gives uniqueness of the extension.
Mass conservation passes to the limit, so $u_p(s)\in\mathcal B_{\sqrt{2\pi}}^+$
for every $s\in\R$. For fixed $s,t\in\R$, the continuous maps
$p\mapsto u_p(t+s)$ and $p\mapsto u_{u_p(s)}(t)$ agree on the open ball
by the group property below mass $2\pi$. Hence they agree on its closure.

\smallskip
If $p\in H^1_+\cap\mathcal B_{\sqrt{2\pi}}^+$, take $r_n\in\Sch_{\ge0}$ with
$M(r_n)<2\pi$ and $r_n\to p$ in $H^1_+$. Let $v$ be the global $H^1_+$ solution
with initial datum $p$ constructed by G\'erard and
Lenzmann~\cite[Theorems~1.1, 2.1 and Proposition~2.1]{GerLenz22CPAM}.
For any fixed $t$, iterating their local continuous dependence result on the
compact interval joining $0$ to $t$ gives $u_{r_n}(t)\to v(t)$ in $H^1_+$.
By continuity of the extended flow, $u_{r_n}(t)\to u_p(t)$ in $L^2_+$.
Hence the two trajectories coincide.

\smallskip
Finally, for any $q\in\mathcal B_{\sqrt{2\pi}}^+$, choose $q_j\in\Sch_{\ge0}$ of mass less than
$2\pi$ converging to $q$ in $L^2_+$. Since $u_{q_j}\to u_q$ in $\mathcal C([-T,T];L^2_+)$ for
every $T>0$, we can pass to the limit in the integral identity following
Definition~\ref{WeakSolution} by \eqref{HardyTrilinearEstimate}, as at the beginning of
Section~\ref{PrelimSect2}. Thus $u_q\in\mathcal C^1(\R;H^{-2}_+)$ is a global weak solution
of \eqref{CMdNLSfocu}.

\step{3} \textit{Asymptotic completeness at the threshold.}
Fix $\sigma\in\{-1,1\}$. By Theorem~\ref{MainThmScat} and Step~{\romannumeral 1}~$(\mathbf a)$,
for every $q\in\mathcal B_{\sqrt{2\pi}}^+\setminus\mathcal Q$ we have
\[
 \F_0\bigl(\mathcal S_\sigma(q)\bigr)=w_\sigma(q),\qquad
 u_q(t)=\mathcal I_\sigma(e^{-it\lambda^2}w_\sigma(q)),\qquad t\in\R .
\]
In particular, $M(\mathcal S_\sigma(q))=M(q)$ by unitarity of $\F_q^{-\sigma}$.
Taking $t=0$ in the second identity proves injectivity of $\mathcal S_\sigma$.

\smallskip
Let $v\in L^2_+$ have mass $2\pi$ and put $w=\F_0 v$. For $n\ge2$ set
\[
 v_n=(1-1/n)v,\qquad w_n=\F_0 v_n,\qquad q_n=\mathcal S_\sigma^{-1}(v_n).
\]
By Theorem~\ref{MainThmScat}, $q_n$ is well defined and $M(q_n)=M(v_n)<2\pi$.
Put $\widetilde u(t)=\mathcal I_\sigma(e^{-it\lambda^2}w)$. Since
$\norm w_{L^2(\Rp;\C)}^2=2\pi$, we can apply \eqref{LocalInverseLip} to the pair $(w_n,w)$
before knowing whether $v$ belongs to the range of $\mathcal S_\sigma$. By
\eqref{BoundarySolution}, for all sufficiently large $n$ we have
\[
 \sup_{t\in\R}\norm{u_{q_n}(t)-\widetilde u(t)}_{L^2(\R;\C)}
 \le L(2\pi,2N_\sigma(w))\norm{w_n-w}_{L^2(\Rp;\C)}\longrightarrow0 .
\]
Taking $t=0$ yields $q_n\to q:=\widetilde u(0)$ in $L^2$. Thus $q\in L^2_+$ and
$M(q)=2\pi$. By Step~{\romannumeral 2}, $u_{q_n}(t)\to u_q(t)$ for each fixed $t$,
so that $\widetilde u(t)=u_q(t)$. Returning to the preceding estimate, we obtain
$u_{q_n}\to u_q$ in $\mathcal C_b(\R;L^2_+)$.

\smallskip
For each fixed $n$, the solution $u_{q_n}$ scatters to $v_n$ as $\sigma t\to+\infty$.
By the triangle inequality and the unitarity of the free Schr\"odinger group, we obtain
\[
 \limsup_{\sigma t\to+\infty}\norm{u_q(t)-e^{it \partial_x^2}(v)}_{L^2(\R;\C)}
 \le \sup_{t\in\R}\norm{u_q(t)-u_{q_n}(t)}_{L^2(\R;\C)}
 +\norm{v_n-v}_{L^2(\R;\C)} .
\]
Letting $n\to\infty$ gives scattering in this direction. Hence $q\notin\mathcal Q$ by
\eqref{LocalFree} and $\mathcal S_\sigma(q)=v$. Together with Theorem~\ref{MainThmScat}
this proves surjectivity and gives
\begin{equation}\label{ClosedWaveOp}
 \mathcal S_\sigma^{-1}(v)=\mathcal I_\sigma(\F_0 v),\qquad
 v\in\mathcal B_{\sqrt{2\pi}}^+ .
\end{equation}
By \eqref{ClosedWaveOp}, the local Lipschitz continuity of $\mathcal S_\sigma^{-1}$ follows
from \eqref{InverseLip} if $M(v)<2\pi$ and from \eqref{LocalInverseLip} at $t=0$ if $M(v)=2\pi$.

\step{4} \textit{Local Lipschitz continuity of $\mathcal S_\sigma$.}
The continuity of $\mathcal S_\sigma$ follows from Proposition~\ref{DirectContinuous}.
To prove the local Lipschitz estimate, it remains to consider $q\in L^2_+\setminus\mathcal Q$ with
$M(q)=2\pi$. We first bound the inverses in \eqref{JostFred} uniformly in $\lambda$.
We use the operators $\mathsf{B}_\lambda^\kappa(q)$ introduced before Lemma~\ref{JostKernel}.
At $\lambda=0$ the two operators coincide on all of $L^2$. Indeed,
$\Pi\bar q=0$ since $q\in L^2_+$, so for every $h\in L^2$ we have
\[
 \bigl(\mathsf{B}_0^{>}(q)-\mathsf{B}_0^{<}(q)\bigr)h
 =\Pi(\K_q^{>}+\K_q^{<})h
 =i(\Pi\bar q)\int_\R q(x)h(x)\dd x=0 .
\]
Since $\sigma_{\pp}(\Lax_q)=\varnothing$, the restrictions of $\mathsf{B}_\lambda^\kappa(q)$
to $L^2_+$ are invertible for every $\lambda\ge0$ by Lemma~\ref{JostKernel}.
By \eqref{HSDiff} they depend continuously on $\lambda$ in operator norm.
Their inverses are therefore uniformly bounded on each interval $[0,R]$.

\smallskip
For $\lambda>0$, multiplication by $e_\lambda$ defines a unitary operator $\mathbf U_\lambda$
on $L^2$ whose restriction to $L^2_+$ is the right shift $\mathbf S(\lambda)$. On $L^2$ we have
\[
 \mathbf U_\lambda^* \mathsf{B}_\lambda^\kappa(q) \mathbf U_\lambda
 =\Id+\varsigma_\kappa(\mathbf U_\lambda^*\Pi \mathbf U_\lambda)\K_q^\kappa
 \longrightarrow\Id+\varsigma_\kappa\K_q^\kappa
 \quad\text{in operator norm as }\lambda\to+\infty .
\]
Indeed, $\mathbf U_\lambda^*\Pi \mathbf U_\lambda=\Pi^{(\lambda)}$ has symbol $\ind_{[-\lambda,+\infty)}$, so it converges
strongly to $\Id$, and $\K_q^\kappa$ is compact by \eqref{HSDiff}.
The operator $\Id+\K_q^{>}$ is invertible by Step~{\romannumeral 3} of the proof of
Lemma~\ref{EndpointInverse} with $\chi=1$ and $w$ replaced by $q$. The kernel estimate
there uses only the ordering of the integration variables and holds for every $q\in L^2$.
Taking adjoints gives the invertibility of $\Id-\K_q^{<}=(\Id+\K_q^{>})^*$.
Thus for large $\lambda$ the inverses on $L^2$ are uniformly bounded. They preserve
$L^2_+$ since $(\Id-\Pi)\mathsf{B}_\lambda^\kappa(q)=\Id-\Pi$.

\smallskip
Let $N_{\rm J}$ be a common bound for the two inverse norms on $L^2_+$ for $\lambda\ge0$.
For $p\in\mathcal B_{\sqrt{2\pi}}^+$ such that $\norm{p-q}_{L^2(\R;\C)}<(4\sqrt\pi\,N_{\rm J})^{-1}$,
formula~\eqref{HSDiff} gives
\[
 \sup_{\lambda\ge0}\norm{\mathsf{B}_\lambda^\kappa(p)-\mathsf{B}_\lambda^\kappa(q)}_{\op}
 \le 2\sqrt\pi\,\norm{p-q}_{L^2(\R;\C)}<\frac1{2N_{\rm J}}.
\]
Restricting to $L^2_+$ and applying the Neumann series, we obtain
\[
 \sup_{\lambda\ge0,\ \kappa\in\{<,>\}}
 \norm{\left(\mathsf{B}_\lambda^\kappa(p)\big|_{L^2_+}\right)^{-1}}_{\op}\le 2N_{\rm J} .
\]
If such a $p$ belonged to $\mathcal Q$, Step~{\romannumeral 1}~$(\mathbf b)$ would
give $\Lax_p p=\nu p$ for some $\nu\ge0$. By Lemma~\ref{JostKernel},
$\mathsf{B}_\nu^\kappa(p)$ would then fail to be invertible on $L^2_+$, a contradiction.
For any two data $p_1,p_2$ in the neighborhood, Step~{\romannumeral 2} of the proof of
Proposition~\ref{DirectContinuous} now gives
\[
 \norm{\mathcal S_\sigma(p_1)-\mathcal S_\sigma(p_2)}_{L^2(\R;\C)}
 \le L(2\pi,2N_{\rm J})\norm{p_1-p_2}_{L^2(\R;\C)} .
\]
Indeed, for $p_1,p_2\in\Sch_{\ge0}$ of mass less than $2\pi$, one uses $m=2\pi$ and the
common bound $2N_{\rm J}$ in place of $C_m$ in \eqref{JostBounds}--\eqref{JostDiff} and
\eqref{DirectDiff}--\eqref{bqLip}. Approximation within the same neighborhood and
Proposition~\ref{DirectContinuous} give the stated estimate. This proves the local
Lipschitz assertion. We prove the remaining assertion on real analytic extensions
in Proposition~\ref{RealAnalyticMaps} below.
\end{proof}

\smallskip
We next examine what happens to the two scattering states as the initial datum
approaches a solitary wave. For $q$ as in \eqref{TravellingCritical},
the eigenvalue $\nu$ of $\Lax_q$ is the left endpoint of $\operatorname{supp}\widehat q$.
We show that the Fourier mass of each scattering state concentrates at this frequency.

\begin{cor}\label{Concentration}
Let $q\in\mathcal Q$ and $\Lax_q q=\nu q$. For each $\sigma\in\{-1,1\}$, as
$p\to q$ in $L^2_+$ with $p\in\mathcal B_{\sqrt{2\pi}}^+\setminus\mathcal Q$, we have
\[
 \frac1{2\pi}\big|\widehat{\mathcal S_\sigma(p)}(\lambda)\big|^2\dd\lambda
 \rightharpoonup 2\pi\delta_\nu,\qquad
 \mathcal S_\sigma(p)\rightharpoonup0\quad\text{in }L^2_+ .
\]
Here the first limit is taken against bounded continuous functions on $[0,+\infty)$,
and $\delta_\nu$ denotes the Dirac mass at $\nu$.
Neither $\mathcal S_\sigma$ nor $\mathcal S_\sigma^{-1}$ is uniformly continuous on
$\{f\in L^2_+:M(f)<2\pi\}$.
\end{cor}
\begin{proof}
Since $\sigma_{\pp}(\Lax_p)=\varnothing$ and $q\in H^1_+=\Dom(\Lax_p)$, we can apply
\eqref{DistDiag} with potential $p$ to obtain $\F_p^{-\sigma}(\Lax_p-\nu)q
=(\lambda-\nu)\F_p^{-\sigma}q$. By unitarity of $\F_p^{-\sigma}$ and $\Lax_q q=\nu q$,
for every $\eta>0$ we have
\begin{align*}
 \norm{\ind_{\{|\lambda-\nu|\ge\eta\}}w_\sigma(p)}_{L^2(\Rp;\C)}
 &\le \norm{p-q}_{L^2(\R;\C)}
    +\eta^{-1}\norm{(\lambda-\nu)\F_p^{-\sigma}q}_{L^2(\Rp;\C)}\\
 &=\norm{p-q}_{L^2(\R;\C)}
    +\eta^{-1}\norm{(\Lax_p-\Lax_q)q}_{L^2(\R;\C)}\\
 &\le\left(1+\frac{2\sqrt{2\pi}}{\pi\eta}\norm{Dq}_{L^2(\R;\C)}\right)
       \norm{p-q}_{L^2(\R;\C)} .
\end{align*}
In the last inequality we used \eqref{LaxDiffEstimate} with $f=q$ and $M(p)\le 2\pi$.
On $\R_+$ put $\dd\mu_p^{\rm sp}(\lambda)=|w_\sigma(p)(\lambda)|^2\dd\lambda$ and
$I_\eta(\nu)=\{\lambda\in\R_+:|\lambda-\nu|<\eta\}$. Thus $\mu_p^{\rm sp}(I_\eta(\nu)^{\rm c})\to0$ for every $\eta>0$.
For $\varphi\in\mathcal C_b(\R_+;\C)$ we have
\[
 \left|\int_{\R_+}(\varphi-\varphi(\nu))\dd\mu_p^{\rm sp}\right|
 \le M(p)\sup_{\lambda\in I_\eta(\nu)}|\varphi(\lambda)-\varphi(\nu)|
     +2\norm{\varphi}_{L^\infty(\R_+;\C)}\mu_p^{\rm sp}(I_\eta(\nu)^{\rm c}) .
\]
Since $w_\sigma(p)=\F_0(\mathcal S_\sigma(p))$ and $\mu_p^{\rm sp}(\R_+)=M(p)\to2\pi$,
letting first $p\to q$ and then $\eta\to0^+$ proves the first limit, including the case $\nu=0$.
For $g\in L^2(\Rp)$, split the scalar product of $w_\sigma(p)$ with $g$ over $I_\eta(\nu)$
and its complement. The second limit follows in the same order from Cauchy--Schwarz and
$\norm{\ind_{I_\eta(\nu)}g}_{L^2(\Rp;\C)}\to0$ as $\eta\to0^+$.

\smallskip
In particular, for $p_n=(1-1/n)q$, no subsequence of $\mathcal S_\sigma(p_n)$ converges
strongly, although $(p_n)$ is Cauchy. Thus $\mathcal S_\sigma$ is not uniformly
continuous on the open ball and has no continuous extension at $q$.
To treat the inverse, take $q=Q$ and let $\tau_a f(x)=f(x-a)$
for some fixed $a\ne0$. For this choice of $q$ the Fourier multiplier $e^{-ia\lambda}$
of $\tau_a$ equals $1$ at the concentration point $\nu=0$. By translation invariance
and uniqueness of the scattering state, $\mathcal S_\sigma(\tau_a p_n)=\tau_a\mathcal S_\sigma(p_n)$.
Testing the first limit against the bounded continuous function $\lambda\mapsto|e^{-ia\lambda}-1|^2$ gives
\[
 \norm{\mathcal S_\sigma(\tau_a p_n)-\mathcal S_\sigma(p_n)}_{L^2(\R;\C)}
 \longrightarrow0,\qquad
 \norm{\tau_a p_n-p_n}_{L^2(\R;\C)}\longrightarrow\norm{\tau_a Q-Q}_{L^2(\R;\C)}>0 .
\]
Thus $\mathcal S_\sigma^{-1}$ is not uniformly continuous on the open ball.
Neither sequence of scattering states has a strongly convergent subsequence,
since both converge weakly to zero while their masses tend to $2\pi$.
\end{proof}

\smallskip
The same family of initial data gives a lower bound for the Lipschitz constant
of either wave operator on each closed subcritical ball of positive radius.
Fix $\sigma\in\{-1,1\}$ and $0<m<2\pi$, and put
$c=\sqrt{m/(2\pi)}$, $p=cQ$ and $v=\mathcal S_\sigma(p)$. Since
$\Lax_Q Q=0$, we have $\Lax_p p=c(1-c^2)DQ$. By \eqref{JostToStatesIntro}
and \eqref{DistDiag}, we obtain $v\in H^1_+$ and
\[
 \norm{Dv}_{L^2(\R;\C)}=\norm{\Lax_p p}_{L^2(\R;\C)}
 =c(1-c^2)\norm{DQ}_{L^2(\R;\C)} .
\]
Let $K$ be any Lipschitz constant of $\mathcal S_\sigma^{-1}$ on
$\mathcal B_{\sqrt m}^+$. By translation invariance, we have
$\norm{\tau_a p-p}_{L^2(\R;\C)}\le K\norm{\tau_a v-v}_{L^2(\R;\C)}$
for every $a\in\R$. Dividing by $|a|$ and letting $a\to0$, we obtain
\[
 K\ge\frac{\norm{Dp}_{L^2(\R;\C)}}{\norm{Dv}_{L^2(\R;\C)}}
 =\frac1{1-c^2}=\frac{2\pi}{2\pi-m}.
\]

At a solitary wave, the flow of \eqref{CMdNLSfocu} is continuous on compact time
intervals by Theorem~\ref{MainThmCritical}. This continuity fails in the uniform
topology on the whole time axis.

\begin{cor}\label{OrbitCont}
$\mathbf{(i)}$ The mapping $q\mapsto u_q$ from $\mathcal B_{\sqrt{2\pi}}^+$ to $\mathcal C_b(\R;L^2_+)$
is locally Lipschitz on $\mathcal B_{\sqrt{2\pi}}^+\setminus\mathcal Q$ and discontinuous at each
$q\in\mathcal Q$. More precisely, for $q\in\mathcal Q$ we have
\begin{equation}\label{OrbitJump}
 \lim_{\substack{p\to q\\ M(p)<2\pi}}\ \lim_{|t|\to\infty}
 \norm{u_p(t)-u_q(t)}_{L^2(\R;\C)}^2=4\pi,\qquad
 \lim_{|t|\to\infty}\ \lim_{\substack{p\to q\\ M(p)<2\pi}}
 \norm{u_p(t)-u_q(t)}_{L^2(\R;\C)}^2=0 .
\end{equation}
$\mathbf{(ii)}$ For every $p\in\mathcal B_{\sqrt{2\pi}}^+\setminus\mathcal Q$, we have
\begin{equation}\label{DistanceToSolitaryWaves}
 \lim_{|t|\to\infty}\inf_{g\in\mathcal Q}\norm{u_p(t)-g}_{L^2(\R;\C)}^2=M(p)+2\pi .
\end{equation}
\end{cor}
\begin{proof}
$\mathbf{(i)}$ For $M(q)<2\pi$ the local Lipschitz estimate follows from \eqref{UniformFlowIntro}.
Suppose $M(q)=2\pi$ and $q\notin\mathcal Q$. Fix $\sigma$ and put $w=w_\sigma(q)$.
By Step~{\romannumeral 4} of the proof of Theorem~\ref{MainThmCritical}, we may choose a
neighborhood of $q$ in $\mathcal B_{\sqrt{2\pi}}^+$ disjoint from $\mathcal Q$ on which
$w_\sigma$ is Lipschitz and takes values in the ball about $w$ used in \eqref{LocalInverseLip}.
For any two data $p_1,p_2$ in this neighborhood, formula~\eqref{BoundarySolution} holds also at mass
$2\pi$ by Step~{\romannumeral 1}~$(\mathbf a)$ of the same proof. Thus \eqref{LocalInverseLip} gives
\[
 \sup_{t\in\R}\norm{u_{p_1}(t)-u_{p_2}(t)}_{L^2(\R;\C)}
 \le L(2\pi,2N_\sigma(w))\norm{w_\sigma(p_1)-w_\sigma(p_2)}_{L^2(\Rp;\C)} ,
\]
which proves the local Lipschitz estimate.

\smallskip
Let $q$ be as in \eqref{TravellingCritical} and $M(p)<2\pi$. For $R>0$, let $I_R(t)$
be the interval of radius $R$ about $a+2\nu t$. By \eqref{BothLimits} and \eqref{LocalFree},
$\norm{u_p(t)}_{L^2(I_R(t);\C)}\to0$ as $|t|\to\infty$ for every fixed $R$.
By \eqref{TravellingCritical}, $\norm{u_q(t)}_{L^2(\R\setminus I_R(t);\C)}$ tends to zero
uniformly in $t$ as $R\to\infty$. Thus $\ip{u_p(t)}{u_q(t)}_{L^2}\to0$, and
$\norm{u_p(t)-u_q(t)}_{L^2(\R;\C)}^2\to M(p)+2\pi$ as $|t|\to\infty$.
This proves the first limit in \eqref{OrbitJump}. The second follows from
Theorem~\ref{MainThmCritical} at each fixed $t$.

\smallskip
$\mathbf{(ii)}$ In \eqref{OrbitJump} we compared $u_p$ with one fixed solitary wave trajectory $u_q$.
We now fix $p\in\mathcal B_{\sqrt{2\pi}}^+\setminus\mathcal Q$, allowing $M(p)=2\pi$.
To compute the limiting distance from $u_p(t)$ to $\mathcal Q$, we give a direct
proof of a free evolution estimate uniform in all four solitary wave parameters.
Let $\widehat f\in\mathcal C_c^\infty((0,+\infty))$ and take $g\in\mathcal Q$ with
parameters $a,b,\theta,\nu$ as in \eqref{TravellingCritical}. By Plancherel's identity,
for $t\ne0$ we have
\begin{align*}
 \left|\ip{e^{it\partial_x^2}(f)}{g}_{L^2}\right|
 &=\sqrt{2b}\left|\int_\nu^\infty
 e^{i(a\xi-t\xi^2)}e^{-b(\xi-\nu)}\widehat f(\xi)\dd\xi\right|\\
 &\le C_f\min\{b^{-1/2},b^{1/2}|t|^{-1/2}\}
 \le C_f|t|^{-1/4}.
\end{align*}
The first bound follows by integrating the exponential weight. For the second we apply
the van der Corput lemma to the phase $a\xi-t\xi^2$, whose second derivative is $-2t$.
Indeed, the amplitude $A_{b,\nu}(\xi):=e^{-b(\xi-\nu)}\widehat f(\xi)$ on $[\nu,+\infty)$
is bounded by $\norm{\widehat f}_{L^\infty(\R;\C)}$ and satisfies
\[
 \norm{A_{b,\nu}'}_{L^1((\nu,+\infty);\C)}
 \le \norm{(\widehat f)'}_{L^1(\R;\C)}
 +\norm{\widehat f}_{L^\infty(\R;\C)}\int_\nu^\infty b e^{-b(\xi-\nu)}\dd\xi
 =\norm{(\widehat f)'}_{L^1(\R;\C)}+\norm{\widehat f}_{L^\infty(\R;\C)} .
\]
Since $\norm g_{L^2(\R;\C)}=\sqrt{2\pi}$, density gives
$\sup_{g\in\mathcal Q}|\ip{e^{it\partial_x^2}(f)}{g}_{L^2}|\to0$
as $|t|\to\infty$ for every $f\in L^2_+$.
Compare the argument following the proof of Proposition~6.6 in~\cite{SunTraveling2026}.

\smallskip
Applying this uniform estimate to the two scattering states
in \eqref{BothLimits}, we obtain $\sup_{g\in\mathcal Q}|\ip{u_p(t)}g_{L^2}|\to0$.
Since $M(u_p(t))=M(p)$ and $M(g)=2\pi$ for every $g\in\mathcal Q$, expanding the
squared norm gives \eqref{DistanceToSolitaryWaves}.
\end{proof}

\smallskip
It remains to extend the scattering maps and their inverses across the sphere
of mass $2\pi$ near each pair of corresponding points. We shall use the real
analyticity proved below the threshold to show that the extensions are still
mutually inverse.

\begin{prop}\label{RealAnalyticMaps}
Let $q\in L^2_+\setminus\mathcal Q$ satisfy $M(q)=2\pi$. For each $\sigma\in\{-1,1\}$,
the mappings $\mathcal S_\sigma$ and $\mathcal S_\sigma^{-1}$ admit mutually inverse
real analytic extensions to open neighborhoods of $q$ and $\mathcal S_\sigma(q)$
in $L^2_+$, respectively.
\end{prop}
\begin{proof}[\normalfont\bfseries Completion of the proof of Theorem~\ref{MainThmCritical}]
Put $X=L^2_+$, $Y=L^2(\Rp)$ and $w=w_\sigma(q)$. By Step~{\romannumeral 4} of the
proof of Theorem~\ref{MainThmCritical} and \eqref{EndpointInv} at $t=0$, the inverse
norms of $\mathsf{B}_\lambda^\kappa(q)$ on $L^2_+$ and of $\Id+\sigma\Pi_\sigma\K_{w,x}^{>}$
on $\Ran\Pi_\sigma$ have a common bound $N$, uniformly in $\lambda\ge0$ and $x\in\R$,
respectively.
Choose $r>0$ such that $N(2\sqrt{2\pi}+r)r/\sqrt2<1$.
For $p\in X$ and $b\in Y$ with $\norm{p-q}_{L^2(\R;\C)}<r$ and
$\norm{b-w}_{L^2(\Rp;\C)}<r$, formula~\eqref{HSDiff} gives
\[
 \max\left\{\sup_{\lambda\ge0}\norm{\mathsf{B}_\lambda^\kappa(p)-\mathsf{B}_\lambda^\kappa(q)}_{\op},\,
 \sup_{x\in\R}\norm{\Pi_\sigma(\K_{b,x}^{>}-\K_{w,x}^{>})}_{\op}\right\}
 \le\frac{(2\sqrt{2\pi}+r)r}{\sqrt2}
\]
for both $\kappa\in\{<,>\}$, with the norms taken on the respective spaces.

\smallskip
By the choice of $r$, the Neumann series gives uniform bounds for both families
of inverses. For $p$ in the first ball, let $h^{-\sigma}_{p,\lambda}\in L^2_+$ solve
the corresponding equation in \eqref{JostFred} with $q=p$. For a.e. $\lambda>0$, set
\[
 (\widetilde w_\sigma(p))(\lambda):=(\F_0 p)(\lambda)
 +\frac{i\sigma}{\sqrt{2\pi}}\ip{\Pi b_{p,\sigma}(\lambda,\cdot)}{h^{-\sigma}_{p,\lambda}}_{L^2}.
\]
As in Step~{\romannumeral 3} of the proof of Theorem~\ref{MainThmScat}, $\widetilde w_\sigma$ is real
analytic with values in $Y$. By \eqref{DirectDiff}, $\widetilde w_\sigma(p)=w_\sigma(p)$ if $M(p)<2\pi$.
Approximation from smaller masses and Proposition~\ref{DirectContinuous} give the same
identity if $M(p)=2\pi$ and $p\notin\mathcal Q$. On the second ball, the argument of
the same step gives a real analytic map $\mathcal I_\sigma$ into $L^2$ by \eqref{InverseFormula}.

\smallskip
By \eqref{ClosedWaveOp}, $(\Id-\Pi)\mathcal I_\sigma$ vanishes on the nonempty open part
of this ball where $\norm b_{L^2(\Rp;\C)}^2<2\pi$. Join a point of this open subset
to any point of the ball by a line segment. Composing $(\Id-\Pi)\mathcal I_\sigma$
with any continuous real linear functional, we obtain a real analytic function of
one variable which vanishes on an initial interval. By the identity theorem it
vanishes on the whole segment.
Such functionals separate points, so $\mathcal I_\sigma$ takes values in $X$
throughout the ball. Since $\widetilde w_\sigma(q)=w$ and $\mathcal I_\sigma(w)=q$,
we may choose open balls $U_0\subset X$ about $q$ and $V_0\subset Y$ about $w$ on which
$\mathcal I_\sigma\circ \widetilde w_\sigma$ and $\widetilde w_\sigma\circ\mathcal I_\sigma$, respectively, are defined.
By Theorem~\ref{MainThmScat} and \eqref{ClosedWaveOp}, these compositions are the identity
on the nonempty open subsets given by $M(p)<2\pi$ and $\norm b_{L^2(\Rp;\C)}^2<2\pi$,
respectively. The same identity theorem on line segments, applied to the differences
from the identity, extends the two equalities to $U_0$ and $V_0$.
Put
\[
 U=\{p\in U_0: \widetilde w_\sigma(p)\in V_0\},\qquad
 V=\{b\in V_0:\mathcal I_\sigma(b)\in U_0\}.
\]
Then $\widetilde w_\sigma(U)=V$ and the mutually inverse real analytic extensions are
\[
 \F_0^{-1}\circ \widetilde w_\sigma:U\longrightarrow\F_0^{-1}(V),\qquad
 \mathcal I_\sigma\circ\F_0:\F_0^{-1}(V)\longrightarrow U .
\]
This completes the \hyperlink{proof.MainThmCritical}{proof} of Theorem~\ref{MainThmCritical}.
\end{proof}

The extensions in Proposition~\ref{RealAnalyticMaps} concern the scattering maps
and their inverses. We make no assertion here on the global dynamics of general
initial data above mass $2\pi$.

\subsection{Further Properties of the Scattering States}\label{SubFurther}

To prove \eqref{DispersiveIntro} and \eqref{RateIntro}, we first consider
$q\in\Sch_{\ge0}$ with $M(q)<2\pi$ and apply the following lemma to
$f=e^{-ix^2/(4t)}u_q(t)$ for $t\ne0$. Since multiplication by $e^{-ix^2/(4t)}$
need not preserve $L^2_+$, we establish the estimates on $H^1(\R;\C)$.
Qualitative coercivity below mass $2\pi$ follows by scaling from
G\'erard and Lenzmann~\cite[Appendix~B, Lemma~B.1]{GerLenz22CPAM}.
We use Remark~\ref{AveragedVol} to obtain explicit constants.

\begin{lem}\label{CoerciveLem}
Let $f\in H^1$, $\norm f_{L^2(\R;\C)}^2\le m<2\pi$, and put $r=Df-f\Pi(|f|^2)$. For $A_m,B_m$ defined in
Corollary~\ref{CorRateIntro}, we have
\begin{equation}\label{Coercive}
 \norm f_{L^\infty(\R;\C)}^2\le A_m^2\norm f_{L^2(\R;\C)}\norm r_{L^2(\R;\C)},\qquad
 \norm{Df}_{L^2(\R;\C)}\le B_m\norm r_{L^2(\R;\C)} .
\end{equation}
\end{lem}
\begin{proof}
Fix $\tau>0$ and put $h=\Pi(|f|^2)\in L^2_+$ and $g=r-i\tau f$. For the resolvent
$R_\tau^{\rm free}=(D-i\tau)^{-1}$ on $L^2$ we have
\[
 (R_\tau^{\rm free} g)(x)=i\int_{-\infty}^x e^{-\tau(x-y)}g(y)\dd y,\qquad
 \norm{R_\tau^{\rm free} g}_{L^\infty(\R;\C)}\le\frac{\norm g_{L^2(\R;\C)}}{\sqrt{2\tau}}=:H_\tau .
\]
Multiplying the identity $f=R_\tau^{\rm free} g+R_\tau^{\rm free}(fh)$ by $\bar f$ and applying $\Pi$,
we obtain
\begin{equation}\label{ReducedCoercive}
 h-\Pi(\bar f R_\tau^{\rm free}(fh))=\Pi(\bar f R_\tau^{\rm free} g).
\end{equation}
Let $\dd\mu_\tau(\eta)=\frac{\tau}{\pi(\tau^2+\eta^2)}\dd\eta$. For $y<x$ we have
$e^{-\tau(x-y)}=\int_\R e^{i\eta(x-y)}\dd\mu_\tau(\eta)$. It follows from \eqref{TwoK} that
\[
 \bar f R_\tau^{\rm free}(fh)=\int_\R\K_{e^{-i\eta\cdot}f}^{<}h\dd\mu_\tau(\eta).
\]
As $\mu_\tau$ is a probability measure, Remark~\ref{AveragedVol} applies to \eqref{ReducedCoercive}
with $a=f$, $\VolP=\Pi$, $\varsigma=-1$ and $\kappa={<}$. We obtain
\[
 \norm h_{L^2(\R;\C)}\le C_m\norm f_{L^2(\R;\C)} H_\tau,\qquad
 \norm f_{L^\infty(\R;\C)}\le H_\tau+\norm{fh}_{L^1(\R;\C)}\le A_m H_\tau .
\]
It follows that
\[
 \norm{Df}_{L^2(\R;\C)}\le\norm r_{L^2(\R;\C)}+\norm f_{L^\infty(\R;\C)}\norm h_{L^2(\R;\C)}
 \le\norm r_{L^2(\R;\C)}+A_m C_m\norm f_{L^2(\R;\C)}H_\tau^2 .
\]
Since $\ip r f=\ip{Df}f-\norm h_{L^2(\R;\C)}^2$ is real, we have
\[
 H_\tau^2=\frac{\norm r_{L^2(\R;\C)}^2+\tau^2\norm f_{L^2(\R;\C)}^2}{2\tau},\qquad
 \inf_{\tau>0}H_\tau^2=\norm f_{L^2(\R;\C)}\norm r_{L^2(\R;\C)} .
\]
Taking the infimum over $\tau>0$ in both estimates gives \eqref{Coercive},
including the case $r=0$.
\end{proof}

We now prove Corollary~\ref{CorRateIntro}.

\begin{proof}[\normalfont\bfseries\proofanchor{CorRateIntro}Proof of Corollary~\ref{CorRateIntro}]
We prove the first assertion in Step~{\romannumeral 1} and the second one in
Steps~{\romannumeral 2} and~{\romannumeral 3}.

\step{1} \textit{Convergence in $H^1_+$.}
Let $q=u_0\in H^1_+\cap\mathcal B_{\sqrt{2\pi}}^+$ with $\sigma_{\pp}(\Lax_q)=\varnothing$.
Fix $\sigma\in\{-1,1\}$ and let $v_\sigma$ be the scattering state of $u=u_q$ as $\sigma t\to+\infty$.
Since $q\in\Dom(\Lax_q)$, formulas \eqref{JostToStatesIntro} and \eqref{DistDiag} give
\[
 \F_0v_\sigma=\F_q^{-\sigma}q,\qquad
 \lambda\F_0v_\sigma=\F_q^{-\sigma}(\Lax_q q)\in L^2(\Rp).
\]
Thus $v_\sigma\in H^1_+$. By unitarity and the conservation law of
G\'erard and Lenzmann~\cite[Lemma~2.4 with $n=2$]{GerLenz22CPAM}, we have
\begin{equation}\label{Energy}
 \norm{Dv_\sigma}_{L^2(\R;\C)}=\norm{\Lax_q q}_{L^2(\R;\C)}
 =\norm{\Lax_{u(t)}u(t)}_{L^2(\R;\C)}=:E_0 .
\end{equation}
For completeness, the last equality follows for smooth subcritical data from
\eqref{UnitLax} and the unitarity of $U(t)$. Approximate $q$ in $H^1_+$ by such data.
As in Step~{\romannumeral 2} of the proof of Theorem~\ref{MainThmCritical},
the corresponding solutions converge in $H^1_+$ at each fixed $t$.
The equality passes to the limit since $p\mapsto\Lax_p p$ is continuous from $H^1_+$
to $L^2_+$ by \eqref{ProdGeneralH1} and \eqref{LaxDiffEstimate}.

\smallskip
Write $v(t)=e^{it \partial_x^2}(v_\sigma)$, $\delta(t)=\norm{u(t)-v(t)}_{L^2(\R;\C)}$ and $a=\norm q_{L^2(\R;\C)}$. By \eqref{BothLimits},
$\delta(t)\to0$ as $\sigma t\to+\infty$. Also $\norm{v(t)}_{L^\infty(\R;\C)}\to0$ by approximation of $v_\sigma$ in
$H^1$ by Schwartz functions, since $\norm{e^{it \partial_x^2}(g)}_{L^\infty(\R;\C)}\le(4\pi|t|)^{-1/2}\norm g_{L^1(\R;\C)}$ and $\norm
f_{L^\infty(\R;\C)}^2\le2\norm f_{L^2(\R;\C)}\norm{Df}_{L^2(\R;\C)}$ for $f\in H^1$. We have
\[
 \begin{aligned}
 \big|\norm{Du(t)}_{L^2(\R;\C)}-E_0\big|&\le a\norm{u(t)}_{L^\infty(\R;\C)}^2,\\
 \norm{u(t)}_{L^\infty(\R;\C)}^2&\le2\norm{v(t)}_{L^\infty(\R;\C)}^2+
 4\delta(t)(\norm{Du(t)}_{L^2(\R;\C)}+E_0).
 \end{aligned}
\]
For the first bound use $\norm{\Pi(|u(t)|^2)}_{L^2(\R;\C)}\le a\norm{u(t)}_{L^\infty(\R;\C)}$. When $4a\delta(t)\le1/2$,
substitution gives $\norm{u(t)}_{L^\infty(\R;\C)}^2\le4\norm{v(t)}_{L^\infty(\R;\C)}^2+16E_0\delta(t)$. Hence
$\norm{Du(t)}_{L^2(\R;\C)}\to E_0$. The family $e^{-it \partial_x^2}\bigl(u(t)\bigr)$ converges weakly in $H^1$ to $v_\sigma$ by boundedness
in $H^1$ and convergence in $L^2$. Convergence of its $H^1$ norm gives the first assertion of
Corollary~\ref{CorRateIntro}.

\step{2} \textit{Finite second moment below mass $2\pi$.}
Fix $0\le m<2\pi$. We first prove \eqref{DispersiveIntro} and \eqref{RateIntro}
for $q\in\Sch_{\ge0}\cap\mathcal B_{\sqrt m}^+$. Write $u=u_q$.
By persistence of regularity~\cite[Theorem~2.1]{GerLenz22CPAM}, we have
$u\in\mathcal C(\R;H^3_+)$. Since $q\in\mathcal D^{(2)}$ and $\Iplus(q)=0$,
formulas~\eqref{UnitLax}--\eqref{UnitG} and the trace identity proved before \eqref{PhysicalEF}
give $u(t)=U(t)q\in\mathcal D^{(2)}$ and $\Iplus(u(t))=0$. Thus the zero extension of
$\widehat{u(t)}|_{\Rp}$ belongs to $H^1(\R)$ and $\G u(t)=xu(t)\in L^2$
by the observation following \eqref{GTrace} (see also~\cite[Lemma~C.1]{GerLenz22CPAM}).
For these data we recover the Galilean identity of Killip, Laurens, Murphy and
Vi\c{s}an~\cite[Proposition~2.7 and (3.3)]{KLMV2609DisDecay}.
Applying \eqref{UnitG} to $q\in\mathcal D^{(2)}$ and using \eqref{UnitLax}, we obtain
\begin{equation}\label{GalileanConservation}
 (x-2t\Lax_{u(t)})u(t)=U(t)(xq),\qquad
 \norm{(x-2t\Lax_{u(t)})u(t)}_{L^2(\R;\C)}=\norm{xq}_{L^2(\R;\C)} .
\end{equation}
For $t\ne0$ set $f(x)=e^{-ix^2/(4t)}u(t,x)$. Then $f\in H^1$, $|f|=|u(t)|$, and direct differentiation gives
\[
 Df-f\Pi(|f|^2)=-\frac{e^{-ix^2/(4t)}}{2t}(x-2t\Lax_{u(t)})u(t) .
\]
By Lemma~\ref{CoerciveLem} and \eqref{GalileanConservation}, we obtain
\[
 \norm{u(t)}_{L^\infty(\R;\C)}^2\le\frac{A_m^2}{2|t|}\norm q_{L^2(\R;\C)}\norm{xq}_{L^2(\R;\C)},\qquad
 \norm{Df}_{L^2(\R;\C)}\le\frac{B_m}{2|t|}\norm{xq}_{L^2(\R;\C)} .
\]
Since $\partial_x(|u(t)|^2)=2\operatorname{Re}(\bar f f')$, it follows from \eqref{CMdNLSProj} that
\[
 \begin{aligned}
 \norm{\partial_t\Bigl(e^{-it \partial_x^2}\bigl(u(t)\bigr)\Bigr)}_{L^2(\R;\C)}
 &= 2\norm{u(t)\Pi\partial_x(|f|^2)}_{L^2(\R;\C)}
 \le4\norm f_{L^\infty(\R;\C)}^2\norm{Df}_{L^2(\R;\C)}\\
 &\le\frac{A_m^2B_m}{t^2}\norm q_{L^2(\R;\C)}\norm{xq}_{L^2(\R;\C)}^2 .
 \end{aligned}
\]
Fix $\sigma\in\{-1,1\}$ and $t$ with $\sigma t>0$. Integrating between $t$ and $T$,
then letting $\sigma T\to+\infty$ and using \eqref{BothLimits}, we obtain \eqref{RateIntro}.

\smallskip
We now assume only that $q\in\mathcal B_{\sqrt m}^+$ and $xq\in L^2$. Since $q$ need not belong to
$\Dom(\Lax_q)$, we pass to the limit in \eqref{DispersiveIntro} and \eqref{RateIntro}
without invoking \eqref{GalileanConservation} for $q$ itself. We have $\widehat q\in H^1(\R)$ and $\widehat q(0^+)=0$.
We may thus approximate $\widehat q|_{\Rp}$ in $H^1(\Rp)$ by functions in
$\mathcal C_c^\infty(\Rp)$. We rescale them to have the same $L^2(\Rp)$ norm as
$\widehat q|_{\Rp}$, taking the zero sequence if $q=0$. Extending them by zero and
taking the inverse Fourier transform, we obtain $q_j\in\Sch_{\ge0}$ with
$M(q_j)=M(q)$, $q_j\to q$ and $xq_j\to xq$
in $L^2$. By \eqref{UniformFlowIntro} and \eqref{BilipStates}, formula~\eqref{RateIntro} passes to the limit.
For each fixed $t\ne0$, take an almost everywhere converging subsequence of $u_{q_j}(t)$ to pass to the
limit in \eqref{DispersiveIntro}.

\step{3} \textit{Finite second moment at mass $2\pi$.}
Let $q\in L^2_+$ with $M(q)=2\pi$ and $xq\in L^2$. By \eqref{TravellingCritical}, $q\notin\mathcal Q$.
The preceding constants $A_m$ and $B_m$ tend to infinity as $m\to2\pi^-$.
By Corollary~\ref{OrbitCont}, there exist a relative neighborhood $U$ of $q$
in $\mathcal B_{\sqrt{2\pi}}^+\setminus\mathcal Q$ and a constant $K_q>0$ such that
\[
 \sup_{t\in\R}\norm{u_p(t)-u_r(t)}_{L^2(\R;\C)}
 \le K_q\norm{p-r}_{L^2(\R;\C)},\qquad p,r\in U .
\]
As in Step~{\romannumeral 2}, take $q_j\in\Sch_{\ge0}$ with $q_j\to q$ and $xq_j\to xq$ in $L^2$,
rescaling the approximants so that $M(q_j)<2\pi$. For $\eta>0$ put
$q_{j,\eta}(x)=e^{i\eta x}q_j(x)$. Then $q_{j,\eta}\in\Sch_{\ge0}$
since the Fourier support is shifted to the right, and $M(q_{j,\eta})=M(q_j)$.
As $\norm{q_{j,\eta}-q_j}_{L^2(\R;\C)}\le\eta\norm{xq_j}_{L^2(\R;\C)}$
and $xq_j\to xq$ in $L^2$, there exist $j_0$ and $\eta_0>0$ such that
$q_j,q_{j,\eta}\in U$ for all $j\ge j_0$ and $0<\eta<\eta_0$.

\smallskip
Put $u_j=u_{q_j}$. By Galilean invariance and uniqueness for regular solutions
\cite[Subsection~1.1 and Proposition~2.1]{GerLenz22CPAM}, we have
\[
 u_{q_{j,\eta}}(t,x)=e^{i\eta x-it\eta^2}u_j(t,x-2\eta t).
\]
Fix $t\ne0$ and put $f_j(x)=e^{-ix^2/(4t)}u_j(t,x)$. Then $f_j\in H^1$
by Step~{\romannumeral 2}. Completing the square gives
$e^{-ix^2/(4t)}u_{q_{j,\eta}}(t,x)=f_j(x-2\eta t)$. It follows that
\[
 \norm{f_j(\cdot-2\eta t)-f_j}_{L^2(\R;\C)}
 =\norm{u_{q_{j,\eta}}(t)-u_j(t)}_{L^2(\R;\C)}
 \le K_q\eta\norm{xq_j}_{L^2(\R;\C)} .
\]
Since $f_j\in H^1$, for either sign of $t$ we have
\[
 \frac{f_j(\cdot-2\eta t)-f_j}{2|t|\eta}
 \longrightarrow -\mathrm{sgn}(t)f_j'\quad\text{in }L^2(\R;\C)
 \quad\text{as }\eta\downarrow0.
\]
Taking norms in this limit and using the translation estimate above, followed
by the one-dimensional Sobolev inequality, we obtain
\[
 Y_j:=\norm{Df_j}_{L^2(\R;\C)}\le\frac{K_q}{2|t|}\norm{xq_j}_{L^2(\R;\C)},\qquad
 X_j:=\norm{f_j}_{L^\infty(\R;\C)}^2\le 2\norm{f_j}_{L^2(\R;\C)}Y_j
 \le 2\sqrt{2\pi}\,Y_j .
\]
As in Step~{\romannumeral 2}, it follows that
\[
 \norm{\partial_t\bigl(e^{-it\partial_x^2}(u_j(t))\bigr)}_{L^2(\R;\C)}
 \le 4X_jY_j\le\frac{2\sqrt{2\pi}\,K_q^2}{t^2}\norm{xq_j}_{L^2(\R;\C)}^2 .
\]
Since $K_q$ and $j_0$ are independent of $t$, this estimate holds for all
$t\ne0$ and $j\ge j_0$. For $\sigma t>0$, we integrate between $t$ and $T$
and let $\sigma T\to+\infty$.
Combining the resulting estimate with the bound for $X_j$, we obtain
\[
 \norm{u_j(t)}_{L^\infty(\R;\C)}^2+
 \norm{u_j(t)-e^{it\partial_x^2}\bigl(\mathcal S_\sigma(q_j)\bigr)}_{L^2(\R;\C)}
 \le\frac{\sqrt{2\pi}}{|t|}
 \left(K_q\norm{xq_j}_{L^2(\R;\C)}+2K_q^2\norm{xq_j}_{L^2(\R;\C)}^2\right).
\]
Since $xq_j\to xq$, $u_j(t)\to u_q(t)$ and $\mathcal S_\sigma(q_j)\to\mathcal S_\sigma(q)$
in $L^2$, we may pass to the limit as in Step~{\romannumeral 2}. This completes the
\hyperlink{proof.CorRateIntro}{proof} of Corollary~\ref{CorRateIntro}.
\end{proof}

\smallskip
We now keep the mass strictly below $2\pi$ and remove the restriction on the
Fourier support of the initial datum. For $R\ge0$, let $\mathcal B_R:=\{q\in L^2:M(q)\le R^2\}$ and put
\[
 \mathcal E:=\{q\in L^2:\operatorname{supp}\widehat q\subset[-\eta,+\infty)
                       \text{ for some } \eta\ge0\}.
\]
Fix $0\le m<2\pi$. We first use Galilean invariance to prescribe the trajectories
on $\mathcal E\cap\mathcal B_{\sqrt m}$. For $q$ in this set choose $\eta$ as above and
put $q_\eta(x)=e^{i\eta x}q(x)$.
Then $q_\eta\in\mathcal B_{\sqrt m}^+$ since $M(q_\eta)=M(q)\le m$.
For each fixed $t\in\R$, we define $\mathcal U_q(t)$ in $L^2(\R;\C)$ by
\begin{equation}\label{GalileanExtension}
 \mathcal U_q(t,x)=e^{-i\eta x-it\eta^2}u_{q_\eta}(t,x+2\eta t).
\end{equation}
To see that \eqref{GalileanExtension} is independent of $\eta$, let $\eta'\ge \eta$ and
put $\eta_*=\eta'-\eta$. Choose $p_j\in\Sch_{\ge0}\cap\mathcal B_{\sqrt m}^+$ tending to $q_\eta$
in $L^2$. Then $e^{i\eta_* x}p_j\to q_{\eta'}$ in the same ball.
By Galilean invariance and uniqueness for regular solutions
\cite[Subsection~1.1 and Proposition~2.1]{GerLenz22CPAM}, we have
$u_{e^{i\eta_*\cdot}p_j}(t,x)=e^{i\eta_* x-it\eta_*^2}u_{p_j}(t,x-2\eta_* t)$.
Since translations and modulations are unitary on $L^2$, we may pass to the limit
in $L^2(\R;\C)$ by \eqref{UniformFlowIntro}. Thus for each $t\in\R$ we have
\[
 u_{q_{\eta'}}(t,x)=e^{i\eta_* x-it\eta_*^2}u_{q_\eta}(t,x-2\eta_* t).
\]
Substituting this identity into \eqref{GalileanExtension} with $\eta'$ in place of $\eta$
gives the translation $2(\eta'-\eta_*)t=2\eta t$ and the phase $-\eta x-t\eta^2$, as claimed.

\begin{prop}\label{FullLineProp}
Let $0\le m<2\pi$. The mapping $q\mapsto\mathcal U_q$ defined by
\eqref{GalileanExtension} on $\mathcal E\cap\mathcal B_{\sqrt m}$ admits a unique
continuous extension to $\mathcal B_{\sqrt m}$ with values in $\mathcal C_b(\R;L^2)$.
This extension defines a mass-preserving group on $\mathcal B_{\sqrt m}$.
If $q\in H^1\cap\mathcal B_{\sqrt m}$, then $\mathcal U_q$ solves \eqref{CMdNLSfocu}
in distributions, $\mathcal U_q(t)\in H^1$ for every $t\in\R$ and
\[
 \sup_{t\in\R}\norm{D\mathcal U_q(t)}_{L^2(\R;\C)}
 \le L_m^2\norm{Dq}_{L^2(\R;\C)} .
\]

\smallskip
Every trajectory $\mathcal U_q$ scatters in both time directions. For $\sigma\in\{-1,1\}$, denote by $\mathcal S^{\mathrm{full}}_\sigma(q)$ the
scattering state of $\mathcal U_q$ as $\sigma t\to+\infty$. Then
$\mathcal S^{\mathrm{full}}_\sigma:\mathcal B_{\sqrt m}\to\mathcal B_{\sqrt m}$ is a mass-preserving bi-Lipschitz
homeomorphism onto $\mathcal B_{\sqrt m}$, and \eqref{BilipStates} holds with $\mathcal S^{\mathrm{full}}_\sigma$ in
place of $\mathcal S_\sigma$ for all $f,g\in\mathcal B_{\sqrt m}$.
For every $q\in\mathcal B_{\sqrt m}$ we have
\begin{equation}\label{FullPhase}
 \widehat{\mathcal S^{\mathrm{full}}_+(q)}(\xi)=
 \exp\left(\frac i{2\pi}\int_{-\infty}^\xi|\widehat{\mathcal S^{\mathrm{full}}_-(q)}(s)|^2\dd s\right)
 \widehat{\mathcal S^{\mathrm{full}}_-(q)}(\xi)\qquad\text{for a.e. }\xi\in\R .
\end{equation}
If $xq\in L^2$, the estimates \eqref{DispersiveIntro} and \eqref{RateIntro} hold with
$(u_0,u,v_\sigma)$ replaced by $(q,\mathcal U_q,\mathcal S^{\mathrm{full}}_\sigma(q))$.
\end{prop}
\begin{proof}
For $p,q\in\mathcal E\cap\mathcal B_{\sqrt m}$ choose a common $\eta$. Unitarity of translations and modulations
and \eqref{UniformFlowIntro} give
\[
 \sup_{t\in\R}\norm{\mathcal U_q(t)-\mathcal U_p(t)}_{L^2(\R;\C)}\le L_m^2\norm{q-p}_{L^2(\R;\C)} .
\]
By \eqref{GalileanExtension}, strong continuity of translations and mass conservation,
$\mathcal U_q\in\mathcal C_b(\R;L^2)$ for each such $q$.
Since truncating the Fourier transform to $[-\eta,+\infty)$ does not increase the
$L^2$ norm, $\mathcal E\cap\mathcal B_{\sqrt m}$ is dense in $\mathcal B_{\sqrt m}$.
This proves the existence and uniqueness of the continuous extension.

\smallskip
For $q\in\mathcal E\cap\mathcal B_{\sqrt m}$ choose $\eta$ as in \eqref{GalileanExtension}.
Fix $s\in\R$ and put $p=\mathcal U_q(s)$. Then we have
\[
 p_\eta(x)=e^{i\eta x}p(x)=e^{-is\eta^2}u_{q_\eta}(s,x+2\eta s)\in L^2_+ .
\]
Indeed, translations and constant phase rotations preserve $L^2_+$ and
$M(p)=M(u_{q_\eta}(s))=M(q)$. Thus $p\in\mathcal E\cap\mathcal B_{\sqrt m}$ and we
may use the same $\eta$ for $p$. By \eqref{UniformFlowIntro}, the translation and phase
symmetries of the smooth flow of \eqref{CMdNLSfocu} extend to $\mathcal B_{\sqrt m}^+$
by density. Hence the group property gives
$u_{p_\eta}(t,x)=e^{-is\eta^2}u_{q_\eta}(t+s,x+2\eta s)$. Substitution in \eqref{GalileanExtension}
gives $\mathcal U_p(t)=\mathcal U_q(t+s)$. By the uniform estimate above, the group
property and mass conservation extend to $\mathcal B_{\sqrt m}$.

\smallskip
Fix $\sigma\in\{-1,1\}$. The same change of variables for $e^{it\partial_x^2}$ gives
$\mathcal S^{\mathrm{full}}_\sigma(q)=e^{-i\eta x}\mathcal S_\sigma(q_\eta)$ on this dense set. Taking the same $\eta$ for $p$ and $q$,
we obtain from \eqref{BilipStates}
\[
 L_m^{-1}\norm{q-p}_{L^2(\R;\C)}
 \le\norm{\mathcal S^{\mathrm{full}}_\sigma(q)-\mathcal S^{\mathrm{full}}_\sigma(p)}_{L^2(\R;\C)}
 \le L_m\norm{q-p}_{L^2(\R;\C)} .
\]
Both inequalities pass to the continuous extension to $\mathcal B_{\sqrt m}$,
as does $M(\mathcal S^{\mathrm{full}}_\sigma(q))=M(q)$. The lower bound implies that the range is closed.
For $v\in\mathcal E\cap\mathcal B_{\sqrt m}$, take $\eta\ge0$ with $e^{i\eta x}v\in L^2_+$.
By Theorem~\ref{MainThmScat}, we have
\[
 q:=e^{-i\eta x}\mathcal S_\sigma^{-1}(e^{i\eta x}v)\in\mathcal E\cap\mathcal B_{\sqrt m},
 \qquad \mathcal S^{\mathrm{full}}_\sigma(q)=v .
\]
Thus the range contains a dense subset of $\mathcal B_{\sqrt m}$ and equals the whole ball.

\smallskip
Fix now $q\in\mathcal B_{\sqrt m}$. For any approximant $p\in\mathcal E\cap\mathcal B_{\sqrt m}$ we have
\[
 \limsup_{\sigma t\to+\infty}\norm{\mathcal U_q(t)-e^{it \partial_x^2}\bigl(\mathcal S^{\mathrm{full}}_\sigma(q)\bigr)}_{L^2(\R;\C)}
 \le(L_m^2+L_m)\norm{q-p}_{L^2(\R;\C)} .
\]
This proves scattering. For $q\in\mathcal E\cap\mathcal B_{\sqrt m}$, take $\eta$ as in
\eqref{GalileanExtension}. The change of frequency in \eqref{ScatOperatorMain} replaces
the lower limit of integration by $-\eta$. Since $\widehat{\mathcal S^{\mathrm{full}}_-(q)}$ vanishes below $-\eta$,
we obtain \eqref{FullPhase}. For arbitrary $q\in\mathcal B_{\sqrt m}$ the formula
follows by density and \eqref{ModSq}.

\smallskip
If $q\in\mathcal E\cap\mathcal B_{\sqrt m}$ and $xq\in L^2$, apply
\eqref{DispersiveIntro} and \eqref{RateIntro} to $q_\eta$. Since $|xq_\eta|=|xq|$
and \eqref{GalileanExtension} acts on the free solution in the same way, the
estimates for $q$ follow with the same constants. For general $q\in\mathcal B_{\sqrt m}$
with $xq\in L^2$, approximate $\widehat q$ in $H^1(\R;\C)$ by functions in
$\mathcal C_c^\infty(\R)$. We rescale them to have the same $L^2(\R;\C)$ norm as
$\widehat q$, taking the zero sequence if $q=0$. Their inverse Fourier transforms
belong to $\mathcal E\cap\mathcal B_{\sqrt m}$, and the bounds pass to the limit as in
the proof of Corollary~\ref{CorRateIntro}.

\smallskip
Finally, let $q\in H^1\cap\mathcal B_{\sqrt m}$, define $p_j$ by
$\widehat{p_j}=\ind_{[-j,j]}\widehat q$ and put $u_j=\mathcal U_{p_j}$.
Then $p_j\to q$ in $H^1$. Since the Fourier transform of $e^{ijx}p_j$ is supported
in $[0,2j]$, we have $e^{ijx}p_j\in H^k_+$ for every integer $k\ge0$.
By Theorem~\ref{MainThmCritical}, the flow on $L^2_+$ with initial datum $e^{ijx}p_j$
agrees with the $H^1_+$ flow. Persistence of regularity in~\cite[Theorem~2.1]{GerLenz22CPAM}
and \eqref{GalileanExtension} therefore show that $u_j$ is a smooth solution of \eqref{CMdNLSfocu}.
By \eqref{GalileanExtension} and the translation and phase invariance of the smooth flow of
\eqref{CMdNLSfocu},
$\mathcal U_{\tau_yp_j}(t)=\tau_yu_j(t)$, where $\tau_y f(x)=f(x-y)$.
Applying the uniform estimate to $\tau_yp_j$ and $p_j$, both in
$\mathcal E\cap\mathcal B_{\sqrt m}$, we have
\[
 \sup_{t\in\R}\norm{\tau_yu_j(t)-u_j(t)}_{L^2(\R;\C)}
 \le L_m^2\norm{\tau_yp_j-p_j}_{L^2(\R;\C)} .
\]
Dividing by $|y|$ and letting $y\to0$ for fixed $t$, we obtain
$\norm{Du_j(t)}_{L^2(\R;\C)}\le L_m^2\norm{Dp_j}_{L^2(\R;\C)}
\le L_m^2\norm{Dq}_{L^2(\R;\C)}=:K_{m,q}$. The Sobolev inequality and the product rule give
\[
 \sup_t\norm{u_j(t)}_{L^\infty(\R;\C)}^2\le2\sqrt m\,K_{m,q},\quad
 \sup_t\norm{\partial_x(|u_j(t)|^2)}_{L^2(\R;\C)}\le2(2\sqrt m\,K_{m,q})^{1/2}K_{m,q} .
\]
For each fixed $t$, the convergence of $u_j(t)$ to $\mathcal U_q(t)$ in $L^2$
and lower semicontinuity give $\mathcal U_q(t)\in H^1$ and
$\norm{D\mathcal U_q(t)}_{L^2(\R;\C)}\le K_{m,q}$.
For $R>0$, the frequency cutoff $\ind_{[-R,R]}(D)$ maps $L^2$ continuously into
$H^1$. Thus $t\mapsto\ind_{[-R,R]}(D)\mathcal U_q(t)$ is continuous in $H^1$
and converges in $H^1$ at each $t$ to $\mathcal U_q(t)$ as $R\to+\infty$.
Hence $\mathcal U_q$ is strongly measurable in $H^1$. For every bounded open
time interval $I$, the uniform $H^1$ bound, the embedding $H^1\hookrightarrow L^\infty$
and the boundedness of $\Pi$ on $L^2$ give
\[
 \mathcal U_q\Pi\partial_x(|\mathcal U_q|^2)\in L^\infty(I;L^2(\R;\C)).
\]
To identify the limit of the nonlinear terms, observe that $u_j\to\mathcal U_q$
in $L^2(I\times\R)$, whence $|u_j|^2\to|\mathcal U_q|^2$ in $L^1(I\times\R)$.
Consequently $\partial_x(|u_j|^2)$ converges to $\partial_x(|\mathcal U_q|^2)$
in distributions and, by the uniform bound above, weakly in $L^2(I\times\R)$.
Applying the bounded projection $\Pi$ in the space variable gives
\[
 \Pi\partial_x(|u_j|^2)\rightharpoonup\Pi\partial_x(|\mathcal U_q|^2)
 \qquad\text{in }L^2(I\times\R).
\]
For every $\varphi\in\mathcal C_c^\infty(I\times\R)$, we have
$\overline{\varphi u_j}\to\overline{\varphi\mathcal U_q}$ strongly in $L^2(I\times\R)$.
Taking the scalar product of $\Pi\partial_x(|u_j|^2)$ with $\overline{\varphi u_j}$, we obtain
$u_j\Pi\partial_x(|u_j|^2)\to\mathcal U_q\Pi\partial_x(|\mathcal U_q|^2)$ in distributions.
Passing to the limit in \eqref{CMdNLSProj} proves that $\mathcal U_q$ solves \eqref{CMdNLSfocu}.
\end{proof}

\begin{rem}\label{FullLineObstruction}
The restriction $0<\eta<\xi$ in the proof of Lemma~\ref{HardyTrilinear} uses
the nonnegative Fourier support of the factors. Without this restriction, the map
$p\mapsto 2p\Pi\partial_x(|p|^2)$ on $\Sch$ has no continuous extension from $L^2$ to $H^{-2}$.
Indeed, take $0\ne\phi\in\Sch$ with $\operatorname{supp}\widehat\phi\subset[-1,1]$
and put $p_n(x)=n^{-1/3}(1+e^{-inx})\phi(x)$. Then $p_n\to0$ in $L^2$.
Writing $g=|\phi|^2$, we have $\operatorname{supp}\widehat g\subset[-2,2]$.
For $n>2$, the Fourier supports of $e^{inx}g$ and $e^{-inx}g$ lie in $(0,+\infty)$
and $(-\infty,0)$, respectively. Thus we obtain
\[
 \begin{aligned}
  {}[\Pi\partial_x(|p_n|^2)](x)&=n^{-2/3}\bigl(2(\Pi g')(x)+e^{inx}(g'(x)+in g(x))\bigr),\\
  {}[2p_n\Pi\partial_x(|p_n|^2)](x)&=2i(1+e^{inx})\phi(x)g(x)+R_n(x),
 \end{aligned}
\]
where $\norm{R_n}_{L^2(\R;\C)}\le \frac{12}{n}\norm\phi_{L^\infty(\R;\C)}\norm{g'}_{L^2(\R;\C)}$.
Since $\phi g$ has compact Fourier support, $e^{inx}\phi g\to0$ in $H^{-2}$.
Thus $2p_n\Pi\partial_x(|p_n|^2)\to2i\phi|\phi|^2\ne0$ in $H^{-2}$.
This obstruction concerns the nonlinearity at a fixed time. It does not rule out
a distributional formulation in space and time for the trajectories of
Proposition~\ref{FullLineProp}. The classification in Theorem~\ref{MainThmCritical}
concerns the Hardy space $L^2_+$.
\end{rem}

\section{Global Solutions of Prescribed Mass above the Threshold}\label{SectAbove}

We first give a momentum obstruction to scattering. We then construct the two global
solutions of Theorem~\ref{MainThmAbove} independently of this criterion.

\smallskip
On $L^2_+$ we denote by $D^{1/2}$ the Fourier multiplier with symbol $\sqrt\xi$ and domain
$H^{1/2}_+$. For $q\in H^1_+$ the momentum is given by
\begin{equation}\label{MomAbove}
 P(q)=\ip{Dq}q_{L^2}-\tfrac12\norm q_{L^4(\R;\C)}^4
     =\norm{D^{1/2}q}_{L^2(\R;\C)}^2-\norm{\Pi(|q|^2)}_{L^2(\R;\C)}^2 .
\end{equation}
Both $M$ and $P$ are conserved along the $H^1_+$ flow of \eqref{CMdNLSfocu}
by G\'erard and Lenzmann~\cite[Lemma~2.4 with $n=2$]{GerLenz22CPAM}.
To see this directly, write $P(q)=\ip{\Lax_q q}q_{L^2}$. For smooth solutions
both conservation laws follow from \eqref{UnitLax} and the unitarity of $U(t)$.
Fix $t$ in the lifespan of the $H^1_+$ solution and take $q_n\in\Sch_{\ge0}$ tending
to $q$ in $H^1_+$, with no restriction on the masses $M(q_n)$. By iterating
\cite[Theorem~2.1]{GerLenz22CPAM} on the compact interval joining $0$ to $t$,
we see that for all sufficiently large $n$ the smooth solution with initial datum
$q_n$ exists on this interval. At time $t$ these solutions converge in $H^1_+$ to $u(t)$.
The conclusion follows by continuity of $M$ and $P$.

\begin{prop}\label{NegativeMomProp}
Given $q\in H^1_+\setminus\{0\}$, let $u$ be the solution of \eqref{CMdNLSfocu}
with $u(0)=q$ furnished by G\'erard and Lenzmann~\cite[Theorem~2.1]{GerLenz22CPAM}.
Denote by $(T_-,T_+)$ its maximal interval of existence in $H^1_+$.
If $u$ scatters in $L^2$ in at least one time direction, then $P(q)>0$.
In particular, for any $m>2\pi$, let $Q$ be defined by \eqref{StationaryQ} and put
\begin{equation}\label{MultipleOfQ}
 a=\sqrt{m/(2\pi)},\qquad q_m=aQ .
\end{equation}
Then $q_m$ has mass $m$ and cannot give rise to scattering in either time direction.
\end{prop}
\begin{proof}
For every $f\in L^2_+$ and $h\in H^{1/2}_+$, we recall from G\'erard and
Lenzmann~\cite[Appendix~A, Lemma~A.1, p.~4056]{GerLenz22CPAM} that
\begin{equation}\label{SharpProdAbove}
 \norm{\Pi(\bar f h)}_{L^2(\R;\C)}^2\le\frac1{2\pi}\norm f_{L^2(\R;\C)}^2\norm{D^{1/2}h}_{L^2(\R;\C)}^2 .
\end{equation}
Here $\T_{\bar f}h:=\Pi(\bar f h)$ denotes the continuous extension of
$(f,h)\mapsto\Pi(\bar f h)$ from $\Sch_{\ge0}\times\Sch_{\ge0}$ to
$L^2_+\times H^{1/2}_+$ with values in $L^2_+$ given by \eqref{SharpProdAbove}.
For $h\in H^1_+$, the product $\bar f h$ belongs to $L^2$, and by density
$\T_{\bar f}h$ agrees with its orthogonal projection onto $L^2_+$.

\smallskip
Suppose that $T_+=+\infty$ and that $u(t)-e^{it \partial_x^2}(v_+)\to0$ in $L^2$
as $t\to+\infty$.
Since $L^2_+$ is closed and invariant under the free group, $v_+\in L^2_+$.
By mass conservation $M(v_+)=M(q)>0$, so we can fix $0<\xi_1<\xi_2$ such that
$\int_{\xi_1}^{\xi_2} |(\F_0 v_+)(\xi)|^2\dd\xi>0$.
To prove that $P(q)>0$, we shall use only this frequency interval to bound
the kinetic term in \eqref{MomAbove} from below. This requires only $L^2$
convergence, with no $H^{1/2}$ assumption on $v_+$.

\smallskip
We first estimate the nonlinear term in \eqref{MomAbove}. Choose $g\in\Sch_{\ge0}$ with
$\norm{g-v_+}_{L^2(\R;\C)}<\sqrt{2\pi}/4$ and put $z(t)=e^{it \partial_x^2}(g)$.
For all sufficiently large $t$ we have $\norm{u(t)-z(t)}_{L^2(\R;\C)}\le\sqrt{2\pi}/2$.
Writing $X(t)=\norm{D^{1/2}u(t)}_{L^2(\R;\C)}$, we obtain from \eqref{SharpProdAbove}
\[
 \norm{\Pi(|u|^2)}_{L^2(\R;\C)}
 \le\norm{\Pi(\overline{u-z}\,u)}_{L^2(\R;\C)}+\norm{\bar z u}_{L^2(\R;\C)}
 \le\tfrac12 X(t)+\norm q_{L^2(\R;\C)}\norm{z(t)}_{L^\infty(\R;\C)} .
\]
It follows from \eqref{MomAbove} that
$P(q)\ge X(t)^2/2-2M(q)\norm{z(t)}_{L^\infty(\R;\C)}^2$.
The last term tends to zero by the free dispersive estimate.
It remains to bound $X(t)$ from below. By scattering and Plancherel's identity,
$e^{it\xi^2}\F_0(u(t))\to\F_0v_+$ in $L^2(\Rp)$ as $t\to+\infty$.
Since this phase preserves the $L^2$ norm on $[\xi_1,\xi_2]$ and $\xi\ge\xi_1$ there, we have
\[
 \liminf_{t\to+\infty} X(t)^2
 \ge\xi_1\lim_{t\to+\infty}\int_{\xi_1}^{\xi_2} \left|\F_0\bigl(u(t)\bigr)(\xi)\right|^2\dd\xi
 =\xi_1\int_{\xi_1}^{\xi_2} |(\F_0 v_+)(\xi)|^2\dd\xi>0.
\]
Hence $P(q)>0$. The same argument applies as $t\to-\infty$. Finally,
$\ip{DQ}Q_{L^2}=\pi$ and $\norm Q_{L^4(\R;\C)}^4=2\pi$, so $P(q_m)=\pi a^2(1-a^2)<0$ in \eqref{MultipleOfQ}.
\end{proof}

For general initial data, a finite forward lifespan precludes forward scattering
but does not settle the question of backward scattering. For the datum $q_m$
in \eqref{MultipleOfQ}, Proposition~\ref{NegativeMomProp} rules out scattering in
either direction. Let $u$ be the solution with $u(0)=q_m$. Since
$-\overline{q_m(-x)}=q_m(x)$, the reflected solution $-\overline{u(-t,-x)}$ of
\eqref{CMdNLSfocu} has the same initial datum as $u$. As $q_m\in H^2_+$,
persistence of regularity and uniqueness in $\mathcal C(I;H^2_+)$
\cite[Theorem~2.1 and Proposition~2.1]{GerLenz22CPAM} show that the two solutions
coincide on their common interval $I$. Hence $T_+=-T_-$ by maximality.
This argument does not determine whether $T_+$ is finite.

\begin{remstar}[On the estimate \eqref{SharpProdAbove}]
G\'erard and Lenzmann~\cite[Appendix~A, Lemma~A.1]{GerLenz22CPAM} use
\eqref{SharpProdAbove} to define the quadratic form of $\Lax_f$ on $H^{1/2}_+$.
In the proof of Proposition~\ref{NegativeMomProp} we use \eqref{SharpProdAbove}
only with $f=u(t)-z(t)$ and $h=u(t)\in H^1_+$. At the endpoint $h\in H^{1/2}_+$,
the projection in \eqref{SharpProdAbove} is essential.

\smallskip
Indeed, for $f\in L^2_+$ and $h\in H^{1/2}_+$, we have $\bar f h\in L^1$ and
Fourier convolution gives
\[
 \widehat{\bar f h}(\xi)=\frac1{2\pi}\int_{\max\{0,-\xi\}}^\infty
 \overline{\widehat f(s)}\,\widehat h(s+\xi)\dd s,\qquad \xi\in\R .
\]
Restricting to $\xi>0$ and applying the Cauchy--Schwarz inequality and Plancherel's identity, we obtain
\[
 \frac1{2\pi}\int_0^\infty|\widehat{\bar f h}(\xi)|^2\dd\xi
 \le\frac{\norm f_{L^2(\R;\C)}^2}{(2\pi)^2}\int_0^\infty s|\widehat h(s)|^2\dd s
 =\frac1{2\pi}\norm f_{L^2(\R;\C)}^2\norm{D^{1/2}h}_{L^2(\R;\C)}^2 .
\]
By density, $\widehat{\T_{\bar f}h}=\ind_{\R_+}\widehat{\bar f h}$ in $L^2$.

\smallskip
The product $\bar f h$ itself need not belong to $L^2$. For instance, let
$\widehat f$ and $\widehat h$ vanish on $(-\infty,e)$ and set
\[
 \widehat f(s)=\frac1{\sqrt{s}(\log s)^{3/4}},\qquad
 \widehat h(s)=\frac1{s(\log s)^{3/4}},\qquad s\ge e .
\]
Since $\int_e^\infty\frac{\dd s}{s(\log s)^{3/2}}<\infty$, we have $f\in L^2_+$ and
$h\in H^{1/2}_+$. On the other hand, for $r>e$, we have
\[
 2\pi\,\widehat{\bar f h}(-r)
 =\int_e^\infty\widehat f(s+r)\widehat h(s)\dd s
 \ge\frac{4\big((\log r)^{1/4}-1\big)}{\sqrt{2r}\,(\log(2r))^{3/4}},
\]
where we have restricted the integral to $e\le s\le r$.
The square of the last expression is asymptotic to $8/(r\log r)$ as $r\to+\infty$.
Hence $\bar f h\notin L^2$.
\end{remstar}

\smallskip
We now turn to the construction of the two solutions in Theorem~\ref{MainThmAbove}.
Guided by \eqref{ActGFormula} for $\sigma=1$, we prescribe a profile $\zeta$ in place of
$w_+(q)$ and recover a solution from a semigroup on a bounded interval. We verify
\eqref{CMdNLSfocu} directly, without assuming the existence of an inverse scattering
transform above the threshold.

\smallskip
Fix $A>1$ and $\zeta\in\mathcal C_c^\infty(0,A)$. We denote the variable in $(0,A)$ by
$\lambda$. In the \emph{model with a scalar component}, we endow
$\mathcal H=L^2(0,A)\oplus\C$ with the inner product
$\ip{(f,c)}{(g,d)}=\int_0^A f\bar g\dd\lambda+c\bar d$ and set
\begin{equation}\label{AboveDomain}
 \begin{aligned}
 \mathcal D_A&=\{(f,c)\in H^1(0,A)\oplus\C:f(A)=0\},&
 \Lambda(f,c)&=(\lambda f,0),\\
 \modelv&=(\zeta,\sqrt{2\pi}),&J(f,c)&=f(0)+\sqrt2\,c .
 \end{aligned}
\end{equation}
Here $\Lambda$ acts on $\mathcal H$ and $J$ is defined on $\mathcal D_A$.
The coefficient $\sqrt2$ in $J$ completes the square in the dissipation
identity \eqref{AboveTrace}. The choice of $\sqrt{2\pi}$ for the scalar component
of $\modelv$ makes the scalar diagonal entry on the right-hand side of
\eqref{AboveCom} vanish.
In the \emph{continuous model} we take $\mathcal H=L^2(0,A)$ and $\modelv=\zeta$, so that
$\mathcal D_A=\{f\in H^1(0,A):f(A)=0\}$, $\Lambda f=\lambda f$ and $Jf=f(0)$.
We shall obtain $M(u^{(j)}(t))=\norm \modelv_{\mathcal H}^2$. Thus, for a given $m>2\pi$,
we choose $A$ and $\zeta$ separately for the two solutions according to Table~\ref{TabSpectralData}.

\begin{table}[!htbp]
 \centering
 \caption{Spectral data for the two solutions of mass $m$}\label{TabSpectralData}
 \renewcommand{\arraystretch}{1.35}
 \begin{tabular}{@{}cccc@{}}
 $j$ & $\mathcal H$ & $\modelv$ & $\norm \zeta_{L^2((0,A);\C)}^2$\\
 \hline
 $0$ & $L^2(0,A)$ & $\zeta$ & $m$\\
 $1$ & $L^2(0,A)\oplus\C$ & $(\zeta,\sqrt{2\pi})$ & $m-2\pi$
 \end{tabular}
\end{table}

For $f\in L^2(0,A)$ put $\mathbf M_{\lambda,A} f=\lambda f$ and $\mathsf{V}f=\zeta\Pi_+(\bar \zeta f)$,
extending $\bar \zeta f$ by zero to $\R$ before applying $\Pi_+$ and restricting the result to $(0,A)$ as in \eqref{ActGFormula}.
In the model with a scalar component, define $\mathsf{R}:\C\to L^2(0,A)$ by $\mathsf{R}c=c\gamma$,
where $\gamma$ and the adjoint $\mathsf{R}^*$ are given by
\[
 \gamma(\lambda)=\frac{i\zeta(\lambda)}{\sqrt{2\pi}\lambda},\qquad \mathsf{R}^*f=\ip f\gamma_{L^2(0,A)}=\int_0^A f(\lambda)\overline{\gamma(\lambda)}\dd\lambda .
\]
Since $\zeta$ is supported away from $0$, $\gamma$ belongs to $\mathcal C_c^\infty(0,A)$.
The identity $-\lambda\gamma=-i\zeta/\sqrt{2\pi}$ allows us to combine the two
off-diagonal terms with $[\mathsf{V},\mathbf M_{\lambda,A}]$ to obtain the rank-one term in
\eqref{AboveCom}. For every $t\in\R$, define $\Xi_t$ on $\mathcal D_A$ by
\begin{equation}\label{AboveModel}
 \Xi_t(f,c)=\big(if'+2t\lambda f+\mathsf{V}f+\mathsf{R}c,\ \mathsf{R}^*f-i\sqrt2 f(0)-ic\big).
\end{equation}
In the continuous model, $\Xi_t f=if'+2t\lambda f+\mathsf{V}f$. Throughout the proof
we omit the scalar component and the terms involving $\mathsf{R}$ and $\mathsf{R}^*$ in this case.

\smallskip
The commutator formula in the following lemma is the counterpart of
\cite[Lemma~5.3]{GerLenz22CPAM} for the two models. For $h\in\mathcal H$ we write
$(\modelv\otimes\modelv)h:=\ip h{\modelv}\modelv$, so that
$(\modelv\otimes\modelv)^2=\norm{\modelv}_{\mathcal H}^2(\modelv\otimes\modelv)$.
\begin{lem}\label{AboveGeneration}
For each fixed time $t\in\R$, the operator $-i\Xi_t$ generates a strongly continuous
contraction semigroup $T_t(s)=e^{-is\Xi_t}$, $s\ge0$, in either model.
For $h\in\mathcal D_A$ we have
\begin{align}
 2\operatorname{Im}\ip{\Xi_t h}h&=-|Jh|^2,&
 \frac{\dd}{\dd s}\norm{T_t(s)h}_{\mathcal H}^2&=-|JT_t(s)h|^2,\label{AboveTrace}\\
 [\Xi_t,\Lambda]h&=i\left(\Id-\frac{\modelv\otimes\modelv}{2\pi}\right)h,&
 J\Lambda h&=0.\label{AboveCom}
\end{align}
\end{lem}
\begin{proof}
First omit $2t\Lambda$ and the bounded self-adjoint block
$\left(\begin{smallmatrix}\mathsf{V}&\mathsf{R}\\ \mathsf{R}^*&0\end{smallmatrix}\right)$ from $\Xi_t$.
Extending $f$ by zero to the right of $A$, we consider the family
\[
 (f,c)\longmapsto
 \left(f(\cdot+s),\ e^{-s}c-\sqrt2\int_0^s e^{r-s}f(r)\dd r\right),\qquad s\ge0 .
\]
The first component is the left shift $\mathbf S_A(s)^*f$ on $(0,A)$, adjoint
to the right shift $\mathbf S_A(s)$ with zero extension. Splitting the integral
at the intermediate time gives the semigroup law. Since
\[
 \sqrt2\left|\int_0^s e^{r-s}f(r)\dd r\right|
 \le (1-e^{-2s})^{1/2}\norm f_{L^2((0,A);\C)},
\]
strong continuity follows from that of the left shift.

\smallskip
If $(\mathbf S_A(s)^*f-f)/s$
converges in $L^2(0,A)$ as $s\downarrow0$, its limit is the distributional
derivative of $f$ on $(0,A)$, so $f\in H^1(0,A)$. If $f(A)\ne0$, continuity gives
\[
 \norm{\frac{\mathbf S_A(s)^* f-f}{s}}_{L^2((0,A);\C)}^2
 \ge \frac1{s^2}\int_{A-s}^A|f(\lambda)|^2\dd\lambda
 \sim\frac{|f(A)|^2}{s}\qquad(s\downarrow0),
\]
a contradiction. Conversely, if $f\in H^1(0,A)$ and $f(A)=0$, its zero extension
to $(0,+\infty)$ belongs to $H^1(0,+\infty)$, so the difference quotients converge
to $f'$ in $L^2(0,A)$. No condition is imposed on $f(0)$.
For every such $f$ and every $c\in\C$, the derivative of the pair at $s=0$ is
$(f',-c-\sqrt2 f(0))$. The generator therefore has domain
$\mathcal D_A$. By the bounded perturbation theorem, restoring the omitted terms
gives the generator $-i\Xi_t$ without changing its domain.
For $h=(f,c)\in\mathcal D_A$, integration by parts gives
$2\operatorname{Im}\ip{\Xi_t h}h=-|f(0)|^2-2\sqrt2\operatorname{Re}(f(0)\bar c)-2|c|^2$.
This proves \eqref{AboveTrace} and contractivity, by density.

\smallskip
The operator $\Lambda$ preserves $\mathcal D_A$. Since
$\Pi_+=(\Id+i\mathbb H)/2$ in the variable $\lambda$, cancellation of the factor
$\mu-\lambda$ against the Hilbert kernel gives
\[
 [\mathsf{V},\mathbf M_{\lambda,A}]f=-\frac{i}{2\pi}\ip f\zeta\zeta,\qquad
 -\lambda\gamma=-\frac{i\zeta}{\sqrt{2\pi}},\qquad
 \mathsf{R}^*(\lambda f)=-\frac{i}{\sqrt{2\pi}}\ip f\zeta .
\]
Since $[\partial_\lambda,\mathbf M_{\lambda,A}]f=f$ and $(\lambda f)(0)=0$,
these identities give \eqref{AboveCom}.
\end{proof}

\smallskip
In order to recover $\norm h_{\mathcal H}^2$ by integrating \eqref{AboveTrace} over
$\R_+$, it suffices to prove that $T_t(s)h$ tends to zero as $s\to+\infty$.
We now choose $A$ and $\zeta$ so as to obtain exponential decay uniformly in $t$.

\begin{lem}\label{AboveWeightLem}
For every $r>0$ there exist $A>1$, $\zeta\in\mathcal C_c^\infty(0,A)$ with $\norm \zeta_{L^2((0,A);\C)}^2=r$,
and constants $C_{\rm dec},\omega>0$ such that in both models
\begin{equation}\label{AboveDecay}
 \norm{T_t(s)}_{\op}\le C_{\rm dec} e^{-\omega s},\qquad s\ge0,\quad t\in\R .
\end{equation}
\end{lem}
\begin{proof}
Fix $\psi_0\in\mathcal C_c^\infty(0,1)$ with $\norm{\psi_0}_{L^2((0,1);\C)}=1$ and extend it by zero to $\R$.
For an integer $n\ge1$ and $b,d>0$, let
$b_j=b+(j-1)(1+d)$, $I_j=(b_j,b_j+1)$, $S=\bigcup_{j=1}^n I_j$ and $A=b_n+2$. We set
\[
 \zeta(\lambda)=\sqrt{r/n}\sum_{j=1}^n\psi_0(\lambda-b_j),\qquad
 \varrho(\lambda)=2\exp\left(\frac{\lambda}{A}+\int_0^\lambda\ind_S(y)\dd y\right).
\]
Then $\norm \zeta_{L^2((0,A);\C)}^2=r$ and $2\le\varrho\le C_\varrho:=2e^{n+1}$ on $(0,A)$.
For $h\in\mathcal D_A$, write $(f,c)=T_t(s)h$ and put
\[
 Y_\varrho=\int_0^A\varrho|f|^2\dd\lambda,\qquad X_\varrho=\left(\int_S\varrho|f|^2\dd\lambda\right)^{1/2},\qquad E_\varrho=Y_\varrho+|c|^2 .
\]
Since $\varrho'=(A^{-1}+\ind_S)\varrho$ almost everywhere, integration by parts yields
\begin{align}
 \frac{\dd E_\varrho}{\dd s}={}&-\frac{Y_\varrho}{A}-X_\varrho^2-2|f(0)+c/\sqrt2|^2-|c|^2\notag\\
 &+2\operatorname{Im}\left(\int_0^A\varrho(\mathsf{V}f)\bar f\dd\lambda
              +c\int_0^A(\varrho-1)\gamma\bar f\dd\lambda\right).\label{AboveEnergy}
\end{align}
The factor $\varrho-1$ comes from combining the two off-diagonal terms. Indeed, since
$\mathsf{R}^*f=\int_0^A\bar\gamma f\dd\lambda$, we have
\[
 \operatorname{Im}\left(c\int_0^A\varrho \gamma\bar f\dd\lambda+(\mathsf{R}^*f)\bar c\right)
 =\operatorname{Im}\left(c\int_0^A(\varrho-1)\gamma\bar f\dd\lambda\right).
\]
In the continuous model we take $c=0$. The term $2t\lambda f$ makes no contribution
to \eqref{AboveEnergy}. Since $\mathsf{V}=\ind_S \mathsf{V}\ind_S$ and $\gamma=\ind_S\gamma$, only $\ind_S f$
enters the two integrals. We can therefore estimate their contributions in terms of
$X_\varrho^2$ and $X_\varrho|c|$, respectively, and absorb them using $-X_\varrho^2-|c|^2$.
We first choose $n$, then $d$ and finally $b$. The bound $C_\varrho=2e^{n+1}$ is
independent of $d$ and $b$, whereas the decay rate in \eqref{AboveDecay} will be
fixed only after $A$ has been determined.

\step{1} For each $I_j$ the ratio of the maximum of $\varrho$ on $\overline{I_j}$ to its
minimum there is at most $e^2$. Consequently, we have
\[
 \norm{\varrho^{1/2}\ind_{I_j}\mathsf{V}\ind_{I_j}\varrho^{-1/2}}_{\op}
 \le e\norm \zeta_{L^\infty((0,A);\C)}^2=\frac{er}{n}\norm{\psi_0}_{L^\infty((0,1);\C)}^2 .
\]
Choose $n$ so that the right-hand side is at most $1/8$. Summing over the disjoint
intervals $I_j$, we find that the diagonal terms in \eqref{AboveEnergy} contribute
at most $X_\varrho^2/4$.

\step{2} For $j\ne k$, the identity term in $\Pi_+=(\Id+i\mathbb H)/2$
does not contribute to $\ind_{I_j}\mathsf{V}\ind_{I_k}$. Since the intervals are separated,
no principal value is needed and the kernel on $I_j\times I_k$ is given by
\[
 b_{\rm off}(\lambda,\mu)=\frac{i\,\zeta(\lambda)\overline{\zeta(\mu)}}{2\pi(\lambda-\mu)},
 \qquad |\lambda-\mu|\ge d .
\]
Using $2\le\varrho\le C_\varrho$ and integrating the squared modulus of the weighted kernel, we obtain
\[
 \left\|\varrho^{1/2}\Big(\sum_{j\ne k}\ind_{I_j}\mathsf{V}\ind_{I_k}\Big)\varrho^{-1/2}\right\|_{\HS(L^2((0,A);\C))}
 \le\sqrt{C_\varrho/2}\,\frac{r}{2\pi d}.
\]
Choose $d$ so that this bound is at most $1/8$. The corresponding contribution is at most $X_\varrho^2/4$.

\step{3} Finally, $\norm\gamma_{L^2((0,A);\C)}\le\sqrt r/(\sqrt{2\pi}\,b)$. Choose $b$ so large that
$\sqrt{C_\varrho}\norm\gamma_{L^2((0,A);\C)}\le1/4$. The remaining term is bounded by
$2\sqrt{C_\varrho}\norm\gamma_{L^2((0,A);\C)} X_\varrho|c|\le(X_\varrho^2+|c|^2)/4$. It follows that
\[
 \frac{\dd E_\varrho}{\dd s}\le-\frac{Y_\varrho}{A}-\frac{X_\varrho^2}4-\frac34|c|^2
 \le-\min(A^{-1},3/4)E_\varrho .
\]
Since $\norm{(f,c)}_{\mathcal H}^2\le E_\varrho\le C_\varrho\norm{(f,c)}_{\mathcal H}^2$, integration and density give \eqref{AboveDecay} with
\[
 C_{\rm dec}=\sqrt{C_\varrho},\qquad \omega=\tfrac12\min\{A^{-1},3/4\}.
\]
Both constants are independent of $t$ and work for the two models with this choice of $\zeta$.
\end{proof}

\smallskip
We now recover a global solution from the boundary trace of the semigroup.
In what follows, we choose $A$ and $\zeta$ as in Lemma~\ref{AboveWeightLem}
so that the uniform decay estimate \eqref{AboveDecay} holds in the model under
consideration. Here $\lambda\in(0,A)$ is the spectral variable of the model
and $t\in\R$ is the time in \eqref{CMdNLSfocu}. In taking the
trace we denote the semigroup parameter $s\ge0$ by $\xi$. By \eqref{AboveSolution},
$\xi$ is the Fourier variable dual to $x$ and ranges over the whole positive half-line.
For each $t$ we define $\mathcal J_t$ on $\mathcal D_A$ by the first equality below.
The second follows from \eqref{AboveTrace} and \eqref{AboveDecay}.
\begin{equation}\label{AboveIso}
 (\mathcal J_t h)(\xi):=JT_t(\xi)h,\qquad
 \int_0^\infty|JT_t(\xi)h|^2\dd\xi=\norm h_{\mathcal H}^2,\qquad h\in\mathcal D_A .
\end{equation}
For $h\in\mathcal D_A$ we use the continuous representative
$\xi\mapsto JT_t(\xi)h$ on $[0,+\infty)$, with right trace $Jh$ at zero.
Indeed, $J$ is continuous in the graph norm of $\Xi_t$ by \eqref{AboveTrace},
and $T_t$ is strongly continuous in this norm.
By density, $\mathcal J_t$ extends to an isometry from $\mathcal H$ into $L^2(\Rp)$,
where for general $h\in\mathcal H$ we understand $\mathcal J_t h$ as an $L^2$ equivalence class.
For $s\ge0$ the semigroup property gives
\[
 (\mathcal J_t T_t(s)h)(\xi)=(\mathcal J_t h)(\xi+s)
\]
for $h\in\mathcal D_A$. Since the left shift is a contraction on $L^2(\Rp)$,
the equality holds in $L^2(\Rp)$ for every $h\in\mathcal H$.
If $h\in\mathcal D_A$, taking the difference quotient at $s=0^+$ gives
\[
 \frac{(\mathcal J_t h)(\cdot+s)-\mathcal J_t h}{s}
 =\mathcal J_t\left(\frac{T_t(s)h-h}{s}\right)
 \longrightarrow\mathcal J_t(-i\Xi_t h)\quad\text{in }L^2(\Rp).
\]
Hence $\mathcal J_t h\in H^1(\Rp)$ and
$\partial_\xi(\mathcal J_t h)=\mathcal J_t(-i\Xi_t h)$.
For arbitrary $h\in\mathcal H$, we deduce from \eqref{AboveDecay} that
\[
 \int_s^\infty|(\mathcal J_t h)(\xi)|^2\dd\xi
 =\norm{T_t(s)h}_{\mathcal H}^2\le C_{\rm dec}^2e^{-2\omega s}\norm h_{\mathcal H}^2 .
\]
For $k\ge0$ and $n=0,1,\ldots$, the integral of
$(1+\xi)^{2k}|(\mathcal J_t h)(\xi)|^2$ over $[n,n+1]$ is bounded by
$(n+2)^{2k}$ times the preceding tail integral with $s=n$.
Summing over $n$, we obtain
\begin{equation*}\tag{\theequation a}\label{AboveWeightedTrace}
 \norm{(1+\xi)^k(\mathcal J_t h)(\xi)}_{L^2(\Rp;\C)}
 \le C^{(k)}\norm h_{\mathcal H},\qquad h\in\mathcal H,\quad t\in\R .
\end{equation*}
Here and below, the constants $C$ and $C^{(k)}$ may depend on $A$ and $\zeta$
and may vary from line to line. They are independent of $t$.

\begin{prop}\label{AbovePDEProp}
In either model the function $u$ defined by
\begin{equation}\label{AboveSolution}
 \mathsf{F}(t,\cdot)=\mathcal J_t \modelv,\qquad u(t)=\F_0^{-1}\bigl(\mathsf{F}(t,\cdot)\bigr)
\end{equation}
belongs to $\mathcal C^1(\R;H^k_+)$ for every $k\ge0$, solves \eqref{CMdNLSfocu}
and satisfies $M(u(t))=\norm \modelv_{\mathcal H}^2$ for all $t\in\R$.
\end{prop}
\begin{proof}
\step{1} The mass identity follows from \eqref{AboveIso}. Since
$\mathsf{F}(t,\cdot)=\F_0(u(t))=(2\pi)^{-1/2}\widehat{u(t)}$, for each $\eta\ge0$ we deduce
from the translation identity following \eqref{AboveIso} and Plancherel's identity
\eqref{InProdPlancherel} that
\begin{equation}\label{AboveCorr}
 \ip{T_t(\eta)\modelv}\modelv
 =\int_0^\infty \mathsf{F}(t,\xi+\eta)\overline{\mathsf{F}(t,\xi)}\dd\xi
 =\widehat{|u(t)|^2}(\eta).
\end{equation}
Here the Fourier transform of $|u(t)|^2$ is unnormalized.

\step{2} Equip $\mathcal D_A$ with the norm $\norm{(f,c)}_{\mathcal D_A}=\norm f_{H^1(0,A)}+|c|$.
It is equivalent to the graph norm of $\Xi_t$, uniformly for $t$ in compact intervals.
Indeed, the upper bound for the graph norm follows from the trace inequality and the other
bound follows by solving for $f'$ in the first component of \eqref{AboveModel}. In this norm
$J$ is continuous and $\Lambda$ is a bounded endomorphism of $\mathcal D_A$.
For fixed $t$ and $h\in\mathcal D_A$, strong continuity of $T_t(s)$ on $h$ and
$\Xi_t h$, together with $\Xi_t T_t(s)h=T_t(s)\Xi_t h$, gives continuity of
$s\mapsto T_t(s)h$ in the graph norm. By the same commutation identity,
estimate~\eqref{AboveDecay} holds on $\mathcal D_A$ as well, with the same
$\omega$ and a constant locally uniform in $t$.

\smallskip
As $\Xi_{t+\tau}-\Xi_t=2\tau\Lambda$, for every $h\in\mathcal D_A$ we obtain
\[
 (T_{t+\tau}(\xi)-T_t(\xi))h
 =-2i\tau\int_0^\xi T_{t+\tau}(\xi-y)\Lambda T_t(y)h\dd y .
\]
This identity first holds in $\mathcal H$. The preceding properties of $T_t$
and $\Lambda$ give continuity of the integrand in $y$ with values in $\mathcal D_A$.
The integral thus converges in $\mathcal D_A$ as well.
For $t,t+\tau$ in a compact interval $K$, the preceding bounds give
\[
 \norm{T_{t+\tau}(\xi)-T_t(\xi)}_{\mathcal D_A\to\mathcal D_A}
 \le C_K|\tau|\,\xi e^{-\omega\xi},\qquad \xi\ge0 .
\]
We divide the integral identity by $\tau\ne0$ and replace $T_{t+\tau}(\xi-y)$
by $T_t(\xi-y)$ in the integral. By the last estimate, for $h\in\mathcal D_A$ we have
\[
 \begin{aligned}
 &\norm{\frac{T_{t+\tau}(\xi)-T_t(\xi)}{\tau}h
  +2i\int_0^\xi T_t(\xi-y)\Lambda T_t(y)h\dd y}_{\mathcal D_A}\\
 &\qquad\le C_K|\tau|e^{-\omega\xi}\norm h_{\mathcal D_A}\int_0^\xi(\xi-y)\dd y
 \le C_K|\tau|\xi^2e^{-\omega\xi}\norm h_{\mathcal D_A}.
 \end{aligned}
\]
Taking the supremum over the unit ball of $\mathcal D_A$ gives convergence of
the difference quotient in $\mathcal L(\mathcal D_A)$. Applying the Lipschitz
bound to each semigroup factor in turn gives continuity of the derivative in
this norm. Since $J$ is continuous in the graph norm, we may now take $h=\modelv$
and apply $J$ to obtain
\begin{equation}\label{AboveTime}
 i\partial_t \mathsf{F}(t,\xi)=2\int_0^\xi JT_t(\xi-y)\Lambda T_t(y)\modelv\dd y .
\end{equation}
Both $\mathsf{F}$ and $\partial_t \mathsf{F}$ are continuous in $t$ and their absolute values are bounded by
$C_{K,\modelv}(1+\xi)e^{-\omega\xi}$ on $K$. By dominated convergence, this proves
the asserted regularity for any $k\ge0$.

\step{3} To compute the right-hand side of \eqref{AboveTime}, we first commute
$T_t(a)$ with $\Lambda$.
Since $\Lambda$ preserves $\mathcal D_A$, for $a>0$, $0<s<a$ and
$h\in\mathcal D_A$, differentiation in $\mathcal H$ gives
\[
 \frac{\dd}{\dd s}\bigl[T_t(a-s)\Lambda T_t(s)h\bigr]
 =iT_t(a-s)[\Xi_t,\Lambda]T_t(s)h .
\]
The difference of the endpoint values is
$\Lambda T_t(a)h-T_t(a)\Lambda h=-[T_t(a),\Lambda]h$.
Integrating from $0$ to $a$ and using \eqref{AboveCom}, we obtain for every $a\ge0$
\begin{equation*}\tag{\theequation a}\label{AboveSemigroupCom}
 [T_t(a),\Lambda]h=aT_t(a)h-\frac1{2\pi}\int_0^a T_t(a-s)(\modelv\otimes\modelv)T_t(s)h\dd s .
\end{equation*}
Since $\modelv\in\mathcal D_A$, the integrand
$\ip{T_t(s)h}\modelv\,T_t(a-s)\modelv$ is continuous in $s$ with values in $\mathcal D_A$
equipped with the graph norm. We may therefore apply $J$ to \eqref{AboveSemigroupCom}.
For $0\le y\le\xi$, we take $a=\xi-y$ and $h=T_t(y)\modelv$. Since $J\Lambda=0$,
we deduce from \eqref{AboveCorr} that
\[
 JT_t(\xi-y)\Lambda T_t(y)\modelv
 =(\xi-y)\mathsf{F}(t,\xi)-\frac1{2\pi}\int_0^{\xi-y}
 \mathsf{F}(t,\xi-y-s) \widehat{|u(t)|^2}(y+s)\dd s .
\]
Substituting into \eqref{AboveTime}, we set $\eta=y+s$ in the double integral.
For fixed $\eta\in[0,\xi]$, the integrand $\mathsf{F}(t,\xi-\eta)\widehat{|u(t)|^2}(\eta)$ is independent
of $y\in[0,\eta]$. Integration in $y$ gives the factor $\eta$, with coefficient
\mbox{$2\cdot(-1/(2\pi))=-1/\pi$}. We thus obtain
\begin{equation}\label{AboveFourier}
 i\partial_t \mathsf{F}(t,\xi)
 =\xi^2\mathsf{F}(t,\xi)-\frac1\pi\int_0^\xi \eta \mathsf{F}(t,\xi-\eta) \widehat{|u(t)|^2}(\eta)\dd\eta,\qquad \xi\ge0 .
\end{equation}
With the normalization of $\F_0$, the right-hand side is
$\F_0\bigl(D^2u-2u\Pi D(|u|^2)\bigr)(\xi)$. Both $i\partial_tu$ and
$D^2u-2u\Pi D(|u|^2)$ belong to $L^2_+$. Thus equality of their Fourier transforms
on $\Rp$ proves \eqref{CMdNLSfocu}. Since the regularity in
Step~{\romannumeral 2} holds for every $k\ge0$, successive differentiation of
\eqref{CMdNLSProj} also gives smoothness in time.
\end{proof}

\smallskip
The scalar component of the model has two consequences for the solution.
We first show that it gives rise to a simple eigenvalue at zero. We shall then
identify its contribution to the solution as $|t|\to+\infty$.

\begin{prop}\label{AboveIntertwining}
For $t\in\R$, put $\mathcal V_t=\F_0^{-1}\mathcal J_t$ and $u(t)=\mathcal V_t \modelv$
as in \eqref{AboveSolution}. In both models we have
\[
 \Lax_{u(t)}\mathcal V_t h=\mathcal V_t\Lambda h,\qquad h\in\mathcal H .
\]
In the continuous model $\Lax_{u(t)}$ has no eigenvalues. In the model
\eqref{AboveModel} it has precisely one eigenvalue, namely $0$, with eigenspace
$\C\mathcal V_t(0,1)$.
\end{prop}
\begin{proof}
Fix $t\in\R$ and write $u=u(t)$. By \eqref{AboveWeightedTrace} with $k=1$,
we have $\Ran\mathcal V_t\subset H^1_+\subsetneq L^2_+$. Thus $\mathcal V_t$ is
not onto $L^2_+$. To determine the entire point spectrum of $\Lax_u$, we shall
first prove the intertwining identity and then use \eqref{EigenMass} to show that
$\mathcal V_t^*\varphi\ne0$ for every eigenvector $\varphi$ of $\Lax_u$.

\smallskip
For $h\in\mathcal D_A$ and $s\ge0$, the same calculation as in \eqref{AboveCorr} yields
\[
 \ip{T_t(s)h}\modelv
 =\int_0^\infty(\mathcal J_t h)(\xi+s)\overline{\mathsf{F}(t,\xi)}\dd\xi
 =\widehat{\bar u\,\mathcal V_t h}(s).
\]
Applying $J$ to \eqref{AboveSemigroupCom} with $a=\xi$ and using $J\Lambda=0$, we obtain
\[
 (\mathcal J_t\Lambda h)(\xi)=\xi(\mathcal J_t h)(\xi)
 -\frac1{2\pi}\int_0^\xi \mathsf{F}(t,\xi-s)\widehat{\bar u\,\mathcal V_t h}(s)\dd s .
\]
Since $\mathcal V_t h\in H^1_+$, the right-hand side is
$\F_0\bigl(\Lax_u\mathcal V_t h\bigr)(\xi)$ by \eqref{LaxGen}. The identity extends
to all $h\in\mathcal H$ by the boundedness of $\Lambda$ and the closedness of $\Lax_u$.

\smallskip
Suppose that $\Lax_u\varphi=\nu\varphi$ with $\varphi\ne0$. By self-adjointness
and the preceding identity, $\Lambda\mathcal V_t^*\varphi=\nu\mathcal V_t^*\varphi$.
Moreover, formula~\eqref{EigenMass} gives
\[
 |\ip{\mathcal V_t^*\varphi}\modelv|^2=|\ip{\varphi}u_{L^2}|^2
 =2\pi\norm{\varphi}_{L^2(\R;\C)}^2>0 .
\]
Thus $\mathcal V_t^*$ maps each eigenspace of $\Lax_u$ injectively into the
corresponding eigenspace of $\Lambda$. In the continuous model, multiplication by
$\lambda$ has no eigenvalues. In the model with a scalar component, $\Lambda$ has
only the eigenvalue $0$, with $\ker\Lambda=\C(0,1)$. Conversely, the intertwining
identity gives $\Lax_u\mathcal V_t(0,1)=0$. Since $\mathcal V_t(0,1)$ is a unit
vector, the eigenvalue $0$ is simple.
\end{proof}

\smallskip
In the model with a scalar component, put $\modele=(0,1)$ and $\modelv_{\rm c}=(\zeta,0)$, so that
$\modelv=\modelv_{\rm c}+\sqrt{2\pi}\,\modele$. Let $\VolP_0(t)$ be the orthogonal projection onto
$\ker\Lax_{u(t)}$. By Proposition~\ref{AboveIntertwining}
and the isometry of $\mathcal V_t$, for every $t\in\R$ we have
\[
 \VolP_0(t)u(t)=\sqrt{2\pi}\,\mathcal V_t \modele,\qquad
 (\Id-\VolP_0(t))u(t)=\mathcal V_t \modelv_{\rm c}.
\]
We first determine the behavior of $\mathcal V_t \modele$ as $|t|\to+\infty$.
Let $h=(\gamma,0)$ and $E(s)=e^{-s}$ for $s\ge0$. We write
$(E*z)(s)=\int_0^s e^{y-s}z(y)\dd y$ and put $\mathfrak A_t=-i\Xi_t$.
Since $\mathfrak A_t\modele=-\modele-ih$, we have
\[
 (\partial_s+1)T_t(s)\modele=-iT_t(s)h .
\]
Integrating this identity and applying $J$, we obtain
\begin{equation}\label{AboveScalar}
 \mathcal J_t \modele=\sqrt2 E-i E*(\mathcal J_t h).
\end{equation}
Here $h\in\mathcal D_A$, so we may apply $J$ to the integral in the graph norm.
For $g=(\gamma/\lambda,0)$ we have $Jg=0$, $\Lambda g=h$ and $\mathfrak A_0g\in\mathcal D_A$.
Indeed, $\zeta$ is smooth and supported away from $0$ and $A$, and $\Pi_+$ preserves $H^1(\R)$.
Hence $g\in\Dom(\mathfrak A_t^2)$, and $Y(s)=(\mathcal J_t g)(s)$ satisfies
$Y'(s)=(\mathcal J_t\mathfrak A_t g)(s)$.
Using $\mathfrak A_t=\mathfrak A_0-2it\Lambda$ and integrating by parts, we find
\[
 -2it E*(\mathcal J_t h)=E*Y'-E*(\mathcal J_t \mathfrak A_0g)
 =Y-E*Y-E*(\mathcal J_t \mathfrak A_0g).
\]
By the isometry \eqref{AboveIso}, formula~\eqref{AboveScalar} and the identity $\norm E_{L^1(\Rp;\C)}=1$, this gives
\begin{equation}\label{AboveSol}
 \norm{\mathcal J_t \modele-\sqrt2 E}_{L^2(\Rp;\C)}\le
 \frac{2\norm g_{\mathcal H}+\norm{\mathfrak A_0g}_{\mathcal H}}{2|t|},\qquad t\ne0 .
\end{equation}
For $0\le y\le s$ and $k\ge0$ we have $(1+s)^k\le(1+s-y)^k(1+y)^k$.
Since $(1+s)^k E(s)$ is integrable, Young's inequality and \eqref{AboveWeightedTrace}
applied to $g$ and $\mathfrak A_0g$ give in the same way
\[
 \norm{(1+\xi)^k\big((\mathcal J_t \modele)(\xi)-\sqrt2 E(\xi)\big)}_{L^2(\Rp;\C)}
 \le C^{(k)}/|t|,\qquad t\ne0 .
\]
Recall that $Q$ is given by \eqref{StationaryQ} and that
$\F_0(iQ)(\xi)=\sqrt{2\pi}\sqrt2\,e^{-\xi}$ for $\xi>0$. Thus we obtain
\begin{equation*}\tag{\theequation a}\label{AboveSolPhysical}
 \norm{\sqrt{2\pi}\,\mathcal V_t \modele-iQ}_{H^k}\le\frac{C^{(k)}}{|t|},\qquad k\ge0,\quad t\ne0 .
\end{equation*}
In the proof of Theorem~\ref{MainThmAbove} we shall multiply the solution in this
model by $-i$ to recover $Q$. This rotates both radiation states by the same factor
and preserves \eqref{ScatOperatorMain}, since the phase depends only on the modulus
of the Fourier transform of the incoming state.

\smallskip
It remains to study $\mathcal V_t \modelv_{\rm c}$ in both time directions.
In the continuous model we simply set $\modelv_{\rm c}=\modelv=\zeta$.

\begin{lem}\label{AboveRadiation}
Extend $\zeta$ by zero outside $(0,A)$ and define $\zeta_-$ and $\zeta_+$ by
\begin{equation}\label{AbovePhase}
 \vartheta_{\zeta}(\lambda)=\int_0^\lambda |\zeta(y)|^2\dd y,\qquad
 \zeta_+(\lambda)=\zeta(\lambda),\qquad
 \zeta_-(\lambda)=e^{-i\vartheta_{\zeta}(\lambda)}\zeta(\lambda).
\end{equation}
Here $\zeta_\pm$ are the radiation profiles prescribed by the model. We define them
directly from $\zeta$, without using the distorted Fourier transforms in \eqref{DistDiag}
or assuming that the Lax operator has empty point spectrum.
In either model, for every $k\ge0$ and $\sigma\in\{-1,1\}$, we have
\begin{equation}\label{AboveFreeLimit}
 \norm{(1+\xi)^k\bigl((\mathcal J_t \modelv_{\rm c})(\xi)-e^{-it\xi^2}\zeta_\sigma(\xi)\bigr)}_{L^2(\Rp;\C)}
 \le C^{(k)}/|t|,\qquad \sigma t>0 .
\end{equation}
\end{lem}
\begin{proof}
As in \eqref{TailIdentity}, we need $\Pi_\sigma$ to select a Fourier tail when
$\sigma t>0$. For $t>0$ the model already contains $\Pi_+$. For $t<0$ we obtain
$\Pi_-$ by conjugating with the phase factor in \eqref{AbovePhase}.

\step{1} In the outgoing case set $\Xi_t^+=\Xi_t$. In the incoming case let
$\mathcal G_\zeta(f,c)=(e^{-i\vartheta_{\zeta}}f,c)$ in the model with a scalar component and $\mathcal G_\zeta f=e^{-i\vartheta_{\zeta}}f$ in the continuous model. Put $\Xi_t^-=\mathcal G_\zeta\Xi_t\mathcal G_\zeta^*$. The unitary operator $\mathcal G_\zeta$ preserves
$\mathcal D_A$ and $J\mathcal G_\zeta=J$. Conjugating $i\partial_\lambda$ by $\mathcal G_\zeta$ gives
$i\partial_\lambda-|\zeta|^2$. Since $\Pi_++\Pi_-=\Id$, for $f\in L^2(0,A)$ we have
\[
 e^{-i\vartheta_{\zeta}}\mathsf{V}(e^{i\vartheta_{\zeta}}f)-|\zeta|^2f=-\zeta_-\Pi_-(\overline{\zeta_-}f).
\]
Thus $\Xi_t^\sigma$ is given by \eqref{AboveModel} with $\mathsf{V},\mathsf{R},\mathsf{R}^*$ replaced by $\mathsf{V}_\sigma,\mathsf{R}_\sigma,\mathsf{R}_\sigma^*$, where
\[
 \mathsf{V}_\sigma f=\sigma\zeta_\sigma\Pi_\sigma(\overline{\zeta_\sigma}f),\qquad
 \mathsf{R}_\sigma c=c\gamma_\sigma,\qquad \gamma_\sigma(\lambda)=\frac{i\zeta_\sigma(\lambda)}{\sqrt{2\pi}\lambda}.
\]
As for $\mathsf{V}$, we extend the product by zero before applying $\Pi_\sigma$.
Denote the corresponding semigroup by $T_t^\sigma$ and the isometry in \eqref{AboveIso}
by $\mathcal J_t^\sigma$. Since $T_t^-(s)=\mathcal G_\zeta T_t(s)\mathcal G_\zeta^*$ and $J\mathcal G_\zeta=J$, we have
$\mathcal J_t^-=\mathcal J_t \mathcal G_\zeta^*$ first on $\mathcal D_A$ and then on $\mathcal H$
by density. Thus $\mathcal J_t \modelv_{\rm c}$ equals $\mathcal J_t^\sigma(\zeta_\sigma,0)$
in the model with a scalar component and $\mathcal J_t^\sigma \zeta_\sigma$ in the
continuous model. In both cases \eqref{AboveWeightedTrace} holds for
$\mathcal J_t^\sigma$ with the same constant $C^{(k)}$.

\step{2} Fix $\sigma$ and $t$. We first consider the model with a scalar component.
Omit the block
$K_\sigma=\left(\begin{smallmatrix}\mathsf{V}_\sigma&\mathsf{R}_\sigma\\ \mathsf{R}_\sigma^*&0\end{smallmatrix}\right)$
from $\Xi_t^\sigma$, keeping the boundary term $-i\sqrt2 f(0)$ in the scalar component.
The orbit of $(\zeta_\sigma,0)$ under the resulting semigroup is $H_s=(a_s,c_s)$, where
\begin{equation}\label{AboveRef}
 \zeta_{t,\sigma}(\lambda)=e^{-it\lambda^2}\zeta_\sigma(\lambda),\qquad
 a_s(\lambda)=e^{it\lambda^2}\zeta_{t,\sigma}(\lambda+s),\qquad
 c_s=-\sqrt2(E*\zeta_{t,\sigma})(s).
\end{equation}
The formula for $a_s$ is the restriction of~\cite[Lemma~4.7, (4.15)]{KillLV2311}
to $(0,A)$ with $\zeta_\sigma$ extended by zero. Thus $a_s(A)=0$, and
direct differentiation yields
$\partial_s a_s=(\partial_\lambda-2it\lambda)a_s$ with $a_0=\zeta_\sigma$.
Since $a_s(0)=\zeta_{t,\sigma}(s)$, the scalar component satisfies
$c_s'=-c_s-\sqrt2 a_s(0)$ with $c_0=0$.
In the continuous model we omit this equation and take $K_\sigma=\mathsf{V}_\sigma$.
The corresponding orbit of $\zeta_\sigma$ is $H_s=a_s$, with $a_s$ as in \eqref{AboveRef}.
We set $c_s=0$ only in the estimates common to both models.
In either case Duhamel's formula yields
\[
 (\mathcal J_t \modelv_{\rm c})(\xi)-JH_\xi
 =-i\int_0^\xi JT_t^\sigma(\xi-s)K_\sigma H_s\dd s .
\]
Indeed, for fixed $t$, the block $K_\sigma$ is bounded on $\mathcal D_A$ in
the graph norm. To see this, extend $\overline{\zeta_\sigma}f$ by zero in $H^1(\R)$,
apply $\Pi_\sigma$ and multiply by $\zeta_\sigma$. The assertion for $\mathsf{R}_\sigma$ and
$\mathsf{R}_\sigma^*$ is immediate. Thus the integrand before applying $J$ is continuous in
$s\in[0,\xi]$ in the graph norm.

\smallskip
We used the graph norm only to pass $J$ through the integral at fixed $t$.
For the uniform estimate we apply \eqref{AboveWeightedTrace} to $K_\sigma H_s$
before translating the resulting function by $s$. Indeed, for fixed $s$, the integrand
extended by zero to $\xi<s$ is the translate by $s$ of $\mathcal J_t^\sigma(K_\sigma H_s)$.
Since $1+\xi\le(1+s)(1+\xi-s)$ for $\xi\ge s$, its $L^2$ norm with weight
$(1+\xi)^k$ is bounded by $C^{(k)}(1+s)^k\norm{K_\sigma H_s}_{\mathcal H}$.
Using $JH_\xi=\zeta_{t,\sigma}(\xi)+\sqrt2 c_\xi$ and Minkowski's inequality, we obtain
\begin{equation}\label{AboveDuhamel}
 \begin{aligned}
 &\norm{(1+\xi)^k\big((\mathcal J_t \modelv_{\rm c})(\xi)-\zeta_{t,\sigma}(\xi)\big)}_{L^2(\Rp;\C)}\\
 &\quad\le\sqrt2\norm{(1+s)^k c_s}_{L^2(\Rp;\C)}
       +C^{(k)}\int_0^\infty(1+s)^k\norm{K_\sigma H_s}_{\mathcal H}\dd s .
 \end{aligned}
\end{equation}

\step{3} Assume $\sigma t>0$. In the model \eqref{AboveModel} we have
\[
 \norm{K_\sigma H_s}_{\mathcal H}\le \norm{\mathsf{V}_\sigma a_s}_{L^2((0,A);\C)}
   +\norm{\gamma_\sigma}_{L^2((0,A);\C)}|c_s|+|\mathsf{R}_\sigma^*a_s| .
\]
Only the first term occurs in the continuous model. As in the proof of Theorem~\ref{MainThmScat}, put
$F_s[\zeta_\sigma](\lambda)=\overline{\zeta_\sigma(\lambda)}\zeta_\sigma(\lambda+s)$.
The functions $F_s[\zeta_\sigma]$ and $F_s[\zeta_\sigma]/\lambda$ are supported in a fixed compact subinterval
of $(0,A)$ and their derivatives up to order two are uniformly bounded for $s\ge0$.
Both vanish for $s>A$. For $s\ge0$, formula~\eqref{AboveRef} gives
\[
 \overline{\zeta_\sigma(\lambda)}a_s(\lambda)=e^{-its^2-2its\lambda}F_s[\zeta_\sigma](\lambda).
\]
Thus $\Pi_\sigma$ selects the frequencies $\eta$ of $F_s[\zeta_\sigma]$ for which
$\sigma(\eta-2ts)>0$. Since $\sigma t>0$, these satisfy $|\eta|\ge2|t|s$.
Plancherel's identity gives
\[
 \norm{\mathsf{V}_\sigma a_s}_{L^2((0,A);\C)}^2
 \le\norm{\zeta_\sigma}_{L^\infty(\R;\C)}^2
       \int_{|\eta|\ge2|t|s}|(\F_0(F_s[\zeta_\sigma]))(\eta)|^2\dd\eta
 \le\frac{C}{(1+|t|s)^4} .
\]
Thus the uniform $H^2$ bound for $F_s[\zeta_\sigma]$ gives
$\norm{\mathsf{V}_\sigma a_s}_{L^2((0,A);\C)}\le C(1+|t|s)^{-2}$ after taking square roots.
Since $a_s=0$ for $s>A$, the weight $(1+s)^k$ in \eqref{AboveDuhamel} is at most
$(1+A)^k$ on the support of this term.
In the model \eqref{AboveModel} it remains to estimate $\mathsf{R}_\sigma^*a_s$ and $c_s$. We have
\[
 \mathsf{R}_\sigma^*a_s=-\frac{i e^{-its^2}}{\sqrt{2\pi}}
 \int_0^A e^{-2its\lambda}\frac{F_s[\zeta_\sigma](\lambda)}{\lambda}\dd\lambda .
\]
Estimating directly for $|t|s\le1$ and integrating by parts twice for $|t|s>1$
give $|\mathsf{R}_\sigma^*a_s|\le C(1+|t|s)^{-2}$.

\smallskip
To estimate $c_s$, let $g_\sigma(y)=e^y\zeta_\sigma(y)/y$, extended by zero near $0$.
Integrating by parts in \eqref{AboveRef}, we find
\[
 c_s=\frac{\sqrt2\,e^{-s}}{2it}
 \left(e^{-its^2}g_\sigma(s)-\int_0^s e^{-ity^2}g_\sigma'(y)\dd y\right).
\]
Since $g_\sigma\in\mathcal C_c^\infty(0,A)$, we have $|c_s|\le C|t|^{-1}e^{-s}$ for
every $s\ge0$. Although $a_s$ vanishes for $s>A$, the convolution defining $c_s$
may still be nonzero there. Combining the preceding estimates, we obtain in either model
\[
 \norm{K_\sigma H_s}_{\mathcal H}
 \le\frac{C\ind_{[0,A]}(s)}{(1+|t|s)^2}+\frac{C}{|t|}e^{-s},\qquad s\ge0 .
\]
We now use $\int_0^A(1+s)^k(1+|t|s)^{-2}\dd s\le (1+A)^k/|t|$ for the first
term and integrate the exponential with weight $(1+s)^k$ over $\R_+$.
Inequality \eqref{AboveDuhamel} then gives \eqref{AboveFreeLimit}.
\end{proof}

We can now prove Theorem~\ref{MainThmAbove} by applying the preceding results to
the two models.

\begin{proof}[\normalfont\bfseries\proofanchor{MainThmAbove}Proof of Theorem~\ref{MainThmAbove}]
Fix $m>2\pi$. For $j=0,1$ put $r_j=m-2\pi j$ and choose $A_j,\zeta^{(j)}$ by
Lemma~\ref{AboveWeightLem} with $r=r_j$. Denote by $u_{\mathrm{mod}}^{(j)}$ the solution given
by Proposition~\ref{AbovePDEProp} for these data, using the continuous model
for $j=0$ and the model with a scalar component for $j=1$. Set
$u^{(j)}=(-i)^ju_{\mathrm{mod}}^{(j)}$. This constant phase rotation preserves \eqref{CMdNLSfocu}
and transforms the stationary term $iQ$ into $Q$ for $j=1$. By
\eqref{AboveDomain} and \eqref{AboveIso}, $M(u^{(j)}(t))=r_j+2\pi j=m$.
Since $\Lax_{u^{(j)}(t)}=\Lax_{u_{\mathrm{mod}}^{(j)}(t)}$ by \eqref{LaxGen}, the assertions
on the point spectrum follow from Proposition~\ref{AboveIntertwining}.

\smallskip
For $\sigma\in\{-1,1\}$, let $\zeta_\sigma^{(j)}$ be defined by \eqref{AbovePhase}
with $\zeta=\zeta^{(j)}$ and set $v_\sigma^{(j)}=(-i)^j\F_0^{-1}(\zeta_\sigma^{(j)})$.
Then $v_\sigma^{(j)}\in\Sch_{\ge0}$ since $\zeta_\sigma^{(j)}\in\mathcal C_c^\infty(0,A_j)$.
By Plancherel's identity, estimate~\eqref{AboveFreeLimit} for the radiation and,
when $j=1$, estimate~\eqref{AboveSolPhysical} for the stationary wave give
\eqref{AboveIntroLimit} and the stated $H^k$ estimate with a common constant
$C_{\rm rad}^{(k)}$ for both solutions and both time directions.
Moreover, applying \eqref{AboveWeightedTrace} to $\modelv$ in each model gives
$\sup_{t\in\R}\norm{u^{(j)}(t)}_{H^k}<+\infty$ for $j=0,1$ and every $k\ge0$.
We also have
\[
 \widehat{v_\sigma^{(j)}}=(-i)^j\sqrt{2\pi}\,\zeta_\sigma^{(j)},\qquad
 \frac{1}{2\pi}\big|\widehat{v_\sigma^{(j)}}\big|^2=|\zeta^{(j)}|^2 .
\]
It follows that $M(v_\sigma^{(j)})=r_j$ and that \eqref{AbovePhase} yields
\eqref{ScatOperatorMain} for each of these two pairs. Finally, if $u^{(1)}$
scattered in either direction, subtracting its free radiation in that direction
would give scattering of $Q$, contradicting \eqref{LocalFree}.
This completes the \hyperlink{proof.MainThmAbove}{proof} of Theorem~\ref{MainThmAbove}.
\end{proof}

\smallskip
\hypertarget{WeightedComparison}{}%
Let $2\pi<m<4\pi$. Suppose that $u_0\in L^2_+$ has mass $m$ and that, for some
integer $L\ge1$, we have
\[
 \langle x\rangle^\ell u_0\in H^{2L+1-\ell},\qquad
 \ell=0,\ldots,2L+1,\qquad \langle x\rangle=(1+x^2)^{1/2}.
\]
If the corresponding solution is global forward in time and fails to scatter
as $t\to+\infty$, Jeong, Kim, Kim and Kwon~\cite[Corollary~1.5(2)]{JKKK2026}
prove that it admits a one-soliton decomposition whose scale tends to zero as
$t\to+\infty$.

\smallskip
The solitary wave $Q$ in \eqref{AboveIntroLimit} has fixed scale. In fact,
$u^{(1)}$ cannot admit a second decomposition of the above type. By the uniform
$H^1$ bound in Theorem~\ref{MainThmAbove} and Sobolev embedding, for every
$b(t)\to0^+$ as $t\to+\infty$ we have
\[
 \sup_{y\in\R}\int_{|x-y|\le b(t)}|u^{(1)}(t,x)|^2\dd x
 \le 2b(t)\sup_{s\in\R}\norm{u^{(1)}(s)}_{L^\infty(\R;\C)}^2\longrightarrow0 .
\]
In a decomposition as in~\cite[Corollary~1.5(2)]{JKKK2026}, take $b(t)$ to be the
soliton scale and center the interval at the soliton. Since $b(t)\le1$ for large
$t$, the free radiation tends to zero in $L^2$ on this interval by
\eqref{LocalFree} with radius one. The remainder tends to zero in $L^2(\R;\C)$.
Thus the mass on the interval would tend to $\int_{-1}^1|Q(x)|^2\dd x=\pi$,
a contradiction.

\smallskip
The weighted hypotheses of~\cite[Corollary~1.5(2)]{JKKK2026} imply in particular
that $xu_0\in L^2$. For every $m>2\pi$, the failure of this condition for
$u^{(1)}(0)$ is entirely due to the jump of its Fourier transform at the origin.
Let $\modelv=(\zeta^{(1)},\sqrt{2\pi})\in\mathcal D_{A_1}$.
By \eqref{AboveSolution} and the difference quotient following \eqref{AboveIso},
$\F_0 u^{(1)}(t)=-i\mathcal J_t\modelv$ belongs to $H^1(\Rp)$ upon restriction
to $\Rp$. Since $\zeta^{(1)}$ vanishes near zero, we deduce from
\eqref{AboveDomain} and \eqref{StationaryQ} that
\[
 \bigl(\F_0 u^{(1)}(t)\bigr)(0^+)=-iJ\modelv=-2i\sqrt\pi
 =(\F_0 Q)(0^+),\qquad t\in\R .
\]
Both Fourier transforms vanish on $(-\infty,0)$. Their difference has zero
right trace and hence belongs to $H^1(\R)$, whereas the jump of
$\F_0 u^{(1)}(t)$ at zero precludes both continuity and membership in $H^1(\R)$.
Consequently, for every fixed $t\in\R$, we have
\[
 x\bigl(u^{(1)}(t)-Q\bigr)\in L^2,\qquad
 xu^{(1)}(t)\notin L^2,\qquad u^{(1)}(t)\notin L^1 .
\]

\smallskip
We return to the momentum condition in Proposition~\ref{NegativeMomProp}.
For $j\in\{0,1\}$, let $\modelv$ and $\Lambda$ be as in the corresponding model.
By \eqref{MomAbove}, Proposition~\ref{AboveIntertwining} and the isometry of $\mathcal V_t$, we obtain
\[
 P(u^{(j)}(t))=\ip{\Lax_{u^{(j)}(t)}u^{(j)}(t)}{u^{(j)}(t)}_{L^2}
 =\ip{\Lambda \modelv}\modelv_{\mathcal H}
 =\int_0^{A_j}\lambda|\zeta^{(j)}(\lambda)|^2\dd\lambda>0 .
\]
Indeed, the scalar component contributes zero when $j=1$, and $r_j>0$ in both cases.
As both initial data belong to $H^2_+$, persistence of regularity and uniqueness in
$\mathcal C(I;H^2_+)$~\cite[Theorem~2.1 and Proposition~2.1]{GerLenz22CPAM} again identify $u^{(j)}$ with the solution in
Proposition~\ref{NegativeMomProp} on its maximal interval $I$, which is therefore $\R$.
Thus positive momentum, though necessary for scattering in at least one time direction
along the $H^1_+$ flow of \eqref{CMdNLSfocu} with nonzero initial datum, is not sufficient.
Indeed, $u^{(1)}$ has positive momentum and scatters in neither direction.

\smallskip
We now prove Corollary~\ref{CorAngle}. The same computation applies to the scattering
states in Theorem~\ref{MainThmScat} and in alternative $(\mathbf a)$ of
Theorem~\ref{MainThmCritical}, as well as to the radiation states in Theorem~\ref{MainThmAbove}.

\begin{proof}[\normalfont\bfseries\proofanchor{CorAngle}Proof of Corollary~\ref{CorAngle}]
Taking moduli in \eqref{ScatOperatorMain} gives
$|\widehat{v_+}|=|\widehat{v_-}|$ almost everywhere. In particular,
$r=M(v_-)=M(v_+)$ by Plancherel's identity. Set
\[
 \vartheta(\xi)=\frac{1}{2\pi}\int_0^\xi|\widehat{v_-}(\eta)|^2\dd\eta,\qquad
 \vartheta(0)=0,\qquad \vartheta(+\infty)=r .
\]
Since $\vartheta$ is locally absolutely continuous on $[0,+\infty)$ and $\vartheta'\in L^1(0,+\infty)$,
we may integrate $(e^{i\vartheta})'=ie^{i\vartheta}\vartheta'$ on the positive half-line.
By \eqref{InProdPlancherel} and \eqref{ScatOperatorMain}, we obtain
\[
 \ip{v_+}{v_-}_{L^2}=\int_0^\infty e^{i\vartheta(\xi)}\vartheta'(\xi)\dd\xi
 =\frac{e^{i\vartheta(+\infty)}-e^{i\vartheta(0)}}i=\frac{e^{ir}-1}i .
\]
Since $\operatorname{Re}\ip{v_+}{v_-}_{L^2}=\sin r$, expanding
$\norm{v_+-v_-}_{L^2(\R;\C)}^2$ yields the last identity in \eqref{RadAngle}.

\smallskip
By \eqref{RadAngle}, we have $v_+\perp v_-$ if and only if $r\in2\pi\mathbb Z$.
In alternative $(\mathbf a)$ of Theorem~\ref{MainThmCritical} we have
$r=M(u_0)=2\pi$, which gives the asserted orthogonality. For $u^{(1)}$ in Theorem~\ref{MainThmAbove},
the radiation has mass $r=m-2\pi$ by \eqref{AboveIntroLimit}. Hence $4\pi$ is the
smallest mass $m>2\pi$ for which $v_+^{(1)}\perp v_-^{(1)}$.
\end{proof}

\section*{Statements and Declarations}

\subsection*{Competing Interests}
The author has no relevant financial or non-financial interests to disclose.

\subsection*{Funding}
The author received financial support from Beijing Normal University,
the Ministry of Education of China, and the China Postdoctoral Science
Foundation (Grant Nos.~2025M773094 and 2026T190814).

\subsection*{Data Availability}
Data sharing is not applicable to this article because no datasets were
generated or analyzed in this study.

\subsection*{Disclosure of Generative AI Use}
The author used ChatGPT (OpenAI) to explore proof strategies, check intermediate
calculations, and draft and revise parts of the proofs and exposition.
The author directed the research, independently verified the mathematical
statements, calculations and proofs, and reviewed and revised the manuscript
throughout its preparation. The author takes full responsibility for the
originality, accuracy and integrity of the final manuscript.

\end{document}